\documentclass[11pt]{article}

\usepackage[a4paper,left=2.65cm,right=2.65cm,top=2.6cm,bottom=2.7cm]{geometry}
\usepackage[T1]{fontenc}
\usepackage[activate=false]{microtype}
\usepackage{amsmath,amssymb,amsthm,mathtools}
\usepackage{mathrsfs}
\usepackage{bm}
\usepackage{enumitem}
\usepackage{booktabs}
\usepackage{xcolor}
\usepackage{hyperref}
\usepackage[nameinlink,capitalise,noabbrev]{cleveref}
\crefname{assumption}{assumption}{assumptions}
\Crefname{assumption}{Assumption}{Assumptions}
\crefname{conjecture}{conjecture}{conjectures}
\Crefname{conjecture}{Conjecture}{Conjectures}

\hypersetup{
  colorlinks=true,
  linkcolor=blue!55!black,
  citecolor=blue!55!black,
  urlcolor=blue!55!black,
  pdftitle={Killip--Simon Sum Rules at Infinite Spectral Multiplicity},
  pdfauthor={Badr Missaoui}
}

\allowdisplaybreaks
\newtheorem{theorem}{Theorem}[section]
\newtheorem{proposition}[theorem]{Proposition}
\newtheorem{lemma}[theorem]{Lemma}
\newtheorem{corollary}[theorem]{Corollary}
\newtheorem{assumption}[theorem]{Assumption}

\newtheorem*{theoremA}{Theorem A}
\newtheorem*{corollaryA}{Corollary A}
\newtheorem*{theoremB}{Theorem B}
\crefalias{assumption}{assumption}
\crefalias{conjecture}{conjecture}
\theoremstyle{definition}
\newtheorem{definition}[theorem]{Definition}
\newtheorem{example}[theorem]{Example}
\theoremstyle{remark}
\newtheorem{remark}[theorem]{Remark}
\makeatletter
\@for\KS@env:=proposition,lemma,corollary,assumption,conjecture,definition,example,remark\do{%
  \edef\KS@tmp{\noexpand\AddToHook{env/\KS@env/begin}{\noexpand\crefalias{theorem}{\KS@env}}}\KS@tmp}
\makeatother

\newcommand{\Hh}{\mathcal H}
\newcommand{\B}{\mathcal B}
\newcommand{\Lop}{\mathcal L}
\newcommand{\Sone}{\mathfrak S_1}
\newcommand{\Stwo}{\mathfrak S_2}
\newcommand{\id}{I}
\newcommand{\R}{\mathbb R}
\newcommand{\C}{\mathbb C}
\newcommand{\N}{\mathbb N}
\newcommand{\Z}{\mathbb Z}
\newcommand{\ip}[2]{\left\langle #1,#2\right\rangle}
\newcommand{\IPP}[2]{\left\langle\!\left\langle #1,#2\right\rangle\!\right\rangle}
\newcommand{\norm}[1]{\left\lVert #1\right\rVert}
\newcommand{\tr}{\operatorname{tr}}
\newcommand{\Tr}{\operatorname{Tr}}
\newcommand{\supp}{\operatorname{supp}}
\newcommand{\spec}{\operatorname{spec}}
\newcommand{\dist}{\operatorname{dist}}
\newcommand{\diag}{\operatorname{diag}}

\newcommand{\detF}{\det\nolimits_{\!F}}
\newcommand{\detII}{\det\nolimits_{2}}
\newcommand{\Log}{\operatorname{Log}}

\newcommand{\SCm}{\mathrm{SC}}
\newcommand{\was}{w_{\mathrm{as}}}
\newcommand{\wsc}{w_{\mathrm{sc}}}
\newcommand{\Ent}{\mathcal S}          
\newcommand{\Entc}{\mathcal S_{\mathrm c}} 
\newcommand{\Energy}{\mathfrak E}
\newcommand{\Phiout}{\mathcal F}

\title{\textbf{Killip--Simon Sum Rules at Infinite Spectral Multiplicity}}
\providecommand{\email}[1]{\href{mailto:#1}{\nolinkurl{#1}}}
\author{Badr Missaoui\thanks{Mohammed VI Polytechnic University, Rabat, Morocco (\email{badr.missaoui@um6p.ma}).}}
\date{}

\begin{document}
\maketitle

\begin{abstract}
We prove Killip--Simon sum rules for block Jacobi operators $J$ whose entries act on an infinite-dimensional separable Hilbert space, for the free background and for scalar periodic backgrounds.
For the free background we prove
$
 \Entc(\SCm\mid\mu)+\Tr\Phiout(J)
 =\frac12\sum_{n\ge0}\Tr(B_n^2)+\sum_{n\ge1}\Tr G(A_nA_n^*)
$
in $[0,\infty]$ and in every gauge, where $G(t)=t-1-\log t$.  Here $\mu$ is the spectral measure of $J$, $\Entc$ is a compression entropy relative to the semicircle law $\SCm$, and $\Tr\Phiout(J)$ is the Killip--Simon cost of the eigenvalues outside $[-2,2]$. Both sides are finite exactly when $J$ is a Hilbert--Schmidt perturbation of the free operator in some gauge.
We prove the finite-dimensional case by the step-by-step method of Killip and Simon, and we close the boundary limit by an explicit computation over Joukowski ellipses.
For periodic backgrounds, deleting the first period block of the discriminant reduces the problem to the free case.
\end{abstract}



\section{Introduction}\label{sec:intro}

The Killip--Simon theorem characterizes the Hilbert--Schmidt perturbations of the free Jacobi matrix.  Square-summability of the Jacobi parameters is equivalent to three spectral conditions: the essential spectrum is $[-2,2]$, the eigenvalues outside $[-2,2]$ have a finite $3/2$-moment, and the density satisfies a quasi-Szeg\H{o} condition \cite{KillipSimon2003,Simon2011}.  The same statement holds for $p\times p$ block Jacobi matrices \cite{DamanikKillipSimon2010}, \cite[Theorem~4.6.1]{Simon2011}; see also \cite{DamanikPushnitskiSimon}.  Gamboa, Nagel and Rouault gave a probabilistic proof of the scalar and matrix sum rules, computing the rate function of one large deviation principle in two ways \cite{GamboaNagelRouault2016,GamboaNagelRouault2019}; see Breuer, Simon and Zeitouni \cite{BreuerSimonZeitouni2018} for an exposition in spectral-theoretic language.  In this paper the blocks act on an infinite-dimensional separable Hilbert space $\Hh$.

Two things change at infinite multiplicity.  First, the determinant in the quasi-Szeg\H{o} condition is no longer available.  The coefficient condition is a Hilbert--Schmidt condition, while $\log\detF W$ needs $W-\id$ to be trace class, and the two are incompatible (\Cref{ex:not-trace-class}).  Second, the singular part of the spectral measure can have infinite trace even when everything else is finite.  So the spectral side has to be reformulated before a theorem can be stated.

\subsection{Setting}

Let
\[
 J=\begin{bmatrix}
 B_0&A_1&0&\cdots\\
 A_1^*&B_1&A_2&\ddots\\
 0&A_2^*&B_2&\ddots\\
 \vdots&\ddots&\ddots&\ddots
 \end{bmatrix}
 \quad\text{on }\ell^2(\N_0;\Hh),
\]
where $B_n=B_n^*$ and every $A_n$ is boundedly invertible, and let $J_0$ be the free operator, $A_n=I$, $B_n=0$.  Let $\mu(\Omega)=V_0^*E_J(\Omega)V_0$ be the spectral measure of $J$ at the zeroth block; it is a normalized positive operator-valued measure on $\R$.  The coefficient side of the sum rule is
\begin{equation}\label{eq:intro-energy}
 \Energy(J)
 =
 \frac12\sum_{n\ge0}\Tr(B_n^2)
 +\sum_{n\ge1}\Tr G(A_nA_n^*),
 \qquad G(t)=t-1-\log t,
\end{equation}
which is invariant under the unitary gauge $A_n\mapsto U_{n-1}^*A_nU_n$, $B_n\mapsto U_n^*B_nU_n$ with $U_0=I$.  In the type-$1$ gauge $A_n=A_n^*>0$ it reads $\frac12\sum\norm{B_n}_2^2+\sum\Tr(A_n^2-I-\log A_n^2)$.  The eigenvalue term is $\mathcal B(J)=\Tr\Phiout(J)$, where $\Phiout$ is the Killip--Simon cost \eqref{eq:outlier-cost}, extended by zero on $[-2,2]$.  The entropy term is the \emph{compression entropy}
\begin{equation}\label{eq:intro-compression-entropy}
 \Entc(\SCm\mid\mu)
 :=
 \sup_{\substack{Q=Q^*=Q^2\\0<\operatorname{rank}Q<\infty}}
 \Ent\bigl(\SCm\mid Q\mu Q|_{Q\Hh}\bigr),
\end{equation}
where $\Ent(\SCm\mid\cdot)$ is the finite-dimensional Killip--Simon entropy relative to the semicircle law $\SCm$ (\Cref{sec:real-szego}).

The compression entropy has a precursor on the unit circle.  Gamboa and Rouault \cite{GamboaRouault} proved a large deviation principle for the matrix spectral measure of a Haar unitary $U\in\mathrm U(N)$ with respect to a fixed $p$-dimensional subspace, with the matrix Szeg\H{o} functional as rate function.  By a Dawson--G\"artner projective limit they lifted it to operator-valued spectral measures on a Hilbert space with a fixed orthonormal basis $(e_i)$.  The rate function is then the increasing limit of the Szeg\H{o} functionals of the compressions to $\operatorname{span}\{e_1,\ldots,e_k\}$.  They identify it with $-\int_{\mathbb T}\tr\log\mu_a'$, where $\mu_a'$ is the density of the absolutely continuous part, when $I-\mu_a'$ is trace class and the determinants of the compressions are bounded above and below uniformly.  The compression entropy is the real-line, quasi-Szeg\H{o} counterpart of their rate function, with a supremum over all finite-rank projections in place of the limit along one flag.  Our argument is deterministic, and \Cref{thm:compression-representation} identifies $\Entc$ with a $\detII$ expression whenever the relative density is a Hilbert--Schmidt perturbation of the identity, with no trace-class hypothesis and no bounds on determinants.

\subsection{Main results}

\begin{theoremA}[Operator Killip--Simon sum rule]
Let $J$ be as above, in any gauge.  Then:
\begin{enumerate}[label=\textup{(\roman*)}]
\item $\Entc(\SCm\mid\mu)+\Tr\Phiout(J)=\Energy(J)$ in $[0,\infty]$.
\item Both sides are finite if and only if $\sum_n\norm{B_n}_2^2+\sum_n\bigl\||A_n|-I\bigr\|_2^2<\infty$, if and only if $\mathcal U^*J\,\mathcal U-J_0\in\Stwo$ for some block-diagonal unitary $\mathcal U=\operatorname{diag}(I,U_1,U_2,\dots)$.  In the type-$1$ gauge this means $J-J_0\in\Stwo$.
\item In that case the absolutely continuous part of $\mu$ is $W\,d\SCm$ with $W(x)-I\in\Stwo$ for a.e.\ $x$, and
\[
 \Entc(\SCm\mid\mu)=\int_{-2}^2\bigl[-\log\detII W(x)\bigr]\,d\SCm(x)+\Tr\mu_{\rm sing}(\R).
\]
\end{enumerate}
\end{theoremA}

This combines \Cref{thm:operator-KS}, \Cref{cor:gauge-HS} and \Cref{prop:auto-HS-density}.  The gauge orbit in (ii) cannot be avoided: unitary off-diagonal blocks give $\Energy(J)=0$, while $J-J_0$ need not be compact (\Cref{ex:gauge-HS}).  In equivalence form, Theorem~A becomes a four-condition theorem.

\begin{corollaryA}[Killip--Simon theorem at infinite multiplicity]
For $J$ as above, in any gauge,
\[
 \sum_{n\ge1}\Tr\bigl((|A_n|-I)^2\bigr)+\sum_{n\ge0}\Tr(B_n^2)<\infty
\]
if and only if
\begin{enumerate}[label=\textup{(\alph*)}]
\item $\sigma_{\rm ess}(J)=[-2,2]$;
\item the eigenvalues $E_j$ of $J$ outside $[-2,2]$, counted with multiplicity, satisfy
\[
 \sum_j(|E_j|-2)^{3/2}<\infty;
\]
\item the absolutely continuous part of $\mu$ on $(-2,2)$ is $W\,d\SCm$ with $W-I\in\Stwo$ a.e., and
\[
 \int_{-2}^2(4-x^2)^{1/2}\log\detII W(x)\,dx>-\infty;
\]
\item $\Tr\mu_{\rm sing}(\R)<\infty$.
\end{enumerate}
\end{corollaryA}

This is \Cref{thm:KS-char}.  When $\dim\Hh<\infty$, conditions (c) and (d) together are the classical quasi-Szeg\H{o} condition.  At infinite multiplicity (d) is a new condition: it is independent of (a)--(c) (\Cref{rem:d-independent}).  The density in (c) must be taken relative to the semicircle law, because no other scalar normalization admits a regularized determinant (\Cref{rem:relative-only}).

For the periodic case, let $J_{\rm per}$ be a scalar $p$-periodic Jacobi matrix with discriminant $\Delta$ and isospectral torus $\mathcal T_{\mathfrak e}$.  Every $J^\circ\in\mathcal T_{\mathfrak e}$ satisfies the magic formula $\Delta(J^\circ)=S^p+S^{-p}$ on $\ell^2(\Z)$ \cite{DamanikKillipSimon2010}.  On the half-line, $\Delta(J)$ has a boundary defect.  It has finite rank when $\dim\Hh<\infty$, but after amplification by an infinite-dimensional fibre it is not even compact (\Cref{rem:periodic-boundary-defect}).  We therefore group $p$ consecutive sites and delete the zeroth group.  This defines the \emph{bulk discriminant transform} $\mathbb D_\Delta^\sharp(J)$, an operator on $\ell^2(\N_0;\Hh^p)$ (see \eqref{eq:bulk-transform}).

\begin{theoremB}[Periodic bulk sum rule]
Let $J$ be as above.
\begin{enumerate}[label=\textup{(\roman*)}]
\item $\mathbb D_\Delta^\sharp(J)$ is a bounded block Jacobi operator with boundedly invertible off-diagonal blocks, and $\mathbb D_\Delta^\sharp(J_+^\circ\otimes I_\Hh)=J_{0,\Hh^p}$ for every $J^\circ\in\mathcal T_{\mathfrak e}$.
\item If $\nu^\sharp$ is the spectral measure of $\mathbb D_\Delta^\sharp(J)$ at its zeroth block, then
\[
 \Entc(\SCm\mid\nu^\sharp)+\Tr\Phiout\bigl(\mathbb D_\Delta^\sharp(J)\bigr)=\Energy\bigl(\mathbb D_\Delta^\sharp(J)\bigr)
\]
in $[0,\infty]$, and $\nu^\sharp$ is determined, up to unitary equivalence, by the spectral data of $J$ on its first period.
\item If $J-(J_+^\circ\otimes I_\Hh)\in\Stwo$ for some $J^\circ\in\mathcal T_{\mathfrak e}$, all three terms in (ii) are finite.
\end{enumerate}
\end{theoremB}

This combines \Cref{prop:bulk-block-structure,thm:bulk-magic,prop:bulk-weyl,thm:periodic-bulk-KS,cor:periodic-HS}.  The only input from periodic theory is the magic formula.  We also obtain a bulk Lieb--Thirring bound and, when all gaps are open, a $\detII$ formula for the bulk entropy (\Cref{cor:periodic-LT,cor:periodic-det2}).  The converse of (iii) is open: it requires a description of an operator-valued isospectral torus, which we do not have (\Cref{rem:periodic-scope}).

\subsection{Why Theorem A is not a limit of the matrix theorem}

One half of Theorem~A does follow from the matrix theorem by approximation.  Truncating the coefficients to finite-rank channels and using lower semicontinuity of $\Entc$ and $\mathcal B$ gives $\Entc+\mathcal B\le\Energy$ (\Cref{thm:one-sided-KS}).

The other half does not.  The spectral measure of a coefficient truncation is not a compression of $\mu$, so truncating coefficients gives no lower bound for $\Energy(J)$ in terms of $\Entc(\SCm\mid\mu)$.  We need, for each finite-rank $Q$, a Jacobi operator whose spectral measure is $Q\mu Q$.  The matrix Jacobi operator $J_Q$ of $Q\mu Q$ is unitarily equivalent to the restriction of $J$ to a reducing subspace (\Cref{lem:spectral-channel-reducing}), so $\Energy(J_Q)=\Ent(\SCm\mid Q\mu Q)+\mathcal B(J_Q)\le\Entc+\mathcal B(J)$.  To compare $J_Q$ with $J$ we complete $Q\mu Q$ by the semicircle law on $Q^\perp\Hh$.  The coefficients of the completed measure are recovered from its moments through Hankel Schur complements, which stay uniformly positive as $Q\uparrow I$.  They converge strongly to the coefficients of $J$, and lower semicontinuity of $\Energy$ gives $\Energy(J)\le\Entc+\mathcal B$ (\Cref{thm:reverse-KS}).

Corollary~A also contains facts that a limit argument cannot see: the density in (c) exists automatically (\Cref{prop:auto-HS-density}), and condition (d) is independent of the others.

\subsection{The finite-dimensional theorem}

We do not use the matrix theorem as an input.  \Cref{sec:native-transfer} proves it for every finite fibre dimension, and the matrix theorem of \cite{DamanikKillipSimon2010} is recovered as a special case.

The method is the step-by-step approach of Killip and Simon \cite{KillipSimon2003} to the sum rules of Case \cite{Case1975}; see also \cite[Chapter~3]{Simon2011}.  Coefficient stripping relates two consecutive tails of $J$.  In the Joukowski variable $E(\zeta)=\zeta+\zeta^{-1}$, the Taylor coefficients of the transfer factor give the coefficient terms and its zeros and poles give the eigenvalue terms.  The semicircle weight selects the zeroth and second coefficients, and their combination is Killip and Simon's $P_2$ sum rule.  We write this scheme for determinants of matrix Weyl functions.  For the $n$th tail $J^{\langle n\rangle}$ with Weyl function $M_n$, put $R_n(\zeta)=-\zeta^{-1}M_n(E(\zeta))$ and $g_n=\det R_n$.  In the type-$1$ gauge,
\begin{equation}\label{eq:intro-transfer-coeff}
 [\zeta^2]\log g_n
 =\frac12\tr(B_n^2)+\tr(A_{n+1}^2-I).
\end{equation}

The analytic step is the limit $r\uparrow1$ in a Jensen-type identity on the circles $|\zeta|=r$.  We close it by an explicit computation.  The normalized determinant $D_n(z)=\det(-zM_n(z))$ has bounded phase, $|\Im\log D_n|<p\pi$, so $\log D_n$ is the Cauchy transform of a bounded, compactly supported function.  The semicircle average of the Cauchy kernel over the Joukowski ellipse $E(re^{i\theta})$ is a rational function of the Joukowski preimage (\Cref{lem:native-ellipse-average}), and it converges uniformly up to the band edges.  We have not found this computation in the literature.  It replaces an inner--outer factorization argument.

The finite-dimensional argument cannot be run directly at infinite multiplicity: the phase bound $p\pi$ degenerates and the determinant no longer exists.  This is why the two halves of the paper use different tools.  Function theory proves the local sum rule in finite fibre dimension.  Operator-theoretic recovery transfers it to separable fibres.

\subsection{Organization}

\Cref{sec:povm,sec:hankel,sec:recurrence} set up operator orthogonal polynomials, Schur complements and Favard's theorem.  \Cref{sec:real-szego} fixes the normalization of the sum rule, and \Cref{sec:entropy} introduces the regularized and compression entropies.  \Cref{sec:native-transfer} proves the finite-dimensional theorem.  \Cref{sec:operator-KS} proves Theorem~A and Corollary~A, and \Cref{sec:periodic-bulk} proves Theorem~B.

\subsection*{Notation}
Throughout, $\Hh$ is a separable complex Hilbert space, $\Lop(\Hh)$ the bounded operators, $\Lop(\Hh)^+$ the positive cone, $I$ the identity, and $\Sone\subset\Stwo$ the trace-class and Hilbert--Schmidt ideals.  Monic orthogonal polynomials are $P_n$, their squared norms $\Gamma_n$, and the monic recurrence coefficients $U_n$ and $V_n$.  Orthonormal polynomials are $p_n$, with Jacobi coefficients $A_n$ ($n\ge1$) and $B_n$ ($n\ge0$).  We reserve $\Ent$ for the represented/matrix entropy and $\Entc$ for the intrinsic compression entropy.

\section{Positive operator-valued measures and polynomial modules}\label{sec:povm}

The algebraic background on matrix and operator orthogonal polynomials, block Jacobi operators and the operator moment problem is classical \cite{Akhiezer,Berezanskii,DamanikPushnitskiSimon,DelsarteGeninKamp,DuranVanAssche,Miranian2005}.  On the unit circle, operator orthogonal polynomials were built from Toeplitz Schur complements in \cite{MissaouiBinghamSzego}, which also proves an operator Szeg\H{o} limit theorem for the $\detII$ of the Toeplitz sections when $\mu'-I$ lies in the Wiener algebra over the trace class; this section and \Cref{sec:hankel,sec:recurrence} are the real-line counterpart of that construction.  For Szeg\H{o}'s theorem and its relatives we refer to \cite{Bingham2012,Simon2011}.

\subsection{Positive operator-valued measures}

\begin{definition}
A \emph{positive operator-valued measure} (POVM) on $\R$ is a map
$\mu:\B(\R)\to\Lop(\Hh)^+$
that is weakly countably additive: for pairwise disjoint Borel sets $(\Delta_j)$ and all $h,k\in\Hh$,
\[
 \ip{\mu(\cup_j\Delta_j)h}{k}=\sum_j\ip{\mu(\Delta_j)h}{k}.
\]
It is \emph{normalized} if $\mu(\R)=\id$.
\end{definition}

For $h,k\in\Hh$, polarization gives a complex measure $\mu_{h,k}(\Delta)=\ip{\mu(\Delta)h}{k}$, and integration of bounded scalar Borel functions is defined weakly by
\[
 \ip{\Bigl(\int f\,d\mu\Bigr)h}{k}=\int f\,d\mu_{h,k}.
\]
If $\supp\mu$ is compact, every moment $\mu_j:=\int_\R x^j\,d\mu(x)$, $j\ge0$, is a bounded self-adjoint operator.

\begin{assumption}\label{ass:standing}
Unless stated otherwise, $\mu$ is a normalized POVM with compact support.  In particular $\mu_0=\id$.
\end{assumption}

\Cref{ass:standing} is in force from \Cref{sec:hankel} onwards; it is the operator analogue of working with a probability measure, and it fixes the normalization $\Gamma_0=\id$ of the Jacobi coefficients.  Compactness of the support may be relaxed to existence and boundedness of all moments in \Cref{sec:hankel,sec:recurrence}, but it is used in \Cref{thm:favard} (boundedness of $J$).

\begin{remark}[Densities]
If $\mu$ is absolutely continuous with respect to a scalar measure $\rho$, a density $W$ is understood weakly:
$d\mu(x)=W(x)\,d\rho(x)$ with $W(x)\ge0$ $\rho$-a.e.\ and $x\mapsto\ip{W(x)h}{k}$ measurable for all $h,k$.  Existence of a Bochner-integrable $\Lop(\Hh)$-valued density requires additional hypotheses and is not assumed.  Weak measurability suffices for all polynomial identities below; \Cref{sec:entropy} imposes only that $W(x)-\id\in\Stwo$ for a.e.\ $x$ with $x\mapsto\norm{W(x)-\id}_2$ measurable.
\end{remark}

\subsection{Right and left polynomial inner products}

Let $\mathcal P_R=\Lop(\Hh)[x]$ denote the space of polynomials written with coefficients on the right, $P(x)=\sum_{j=0}^nx^jA_j$, and let $\mathcal P_L$ be the corresponding left module.  Define
\begin{align}
 \IPP{P}{Q}_R&:=\int_\R P(x)^*\,d\mu(x)\,Q(x),\label{eq:right-inner}\\
 \IPP{P}{Q}_L&:=\int_\R P(x)\,d\mu(x)\,Q(x)^*.\label{eq:left-inner}
\end{align}
Then $\IPP{PA}{QB}_R=A^*\IPP{P}{Q}_RB$ and $\IPP{AP}{BQ}_L=A\IPP{P}{Q}_LB^*$.  We drop the subscript $R$ when no confusion is possible.

\begin{definition}\label{def:sqd}
The moment functional is \emph{nondegenerate} if $\IPP{P}{P}_R=0$ implies $P=0$, and \emph{strictly quasi-definite} if every finite block Hankel moment operator $H_n$ of \Cref{sec:hankel} is positive and boundedly invertible.
\end{definition}

Strict quasi-definiteness is deliberately not stated as invertibility of $\IPP{P}{P}_R$ for every nonzero $P$: that would already fail for a constant polynomial whose coefficient is a proper projection.  What is needed, and what \Cref{def:sqd} delivers, is invertibility of the particular Schur complements arising as squared norms of the monic orthogonal polynomials.

\begin{proposition}\label{prop:module-inner}
Under \Cref{ass:standing} and strict quasi-definiteness, \eqref{eq:right-inner} makes $\mathcal P_R$ a pre-Hilbert right $\Lop(\Hh)$-module, and multiplication by the real variable is symmetric:
$\IPP{xP}{Q}_R=\IPP{P}{xQ}_R$.
\end{proposition}

\begin{proof}
Sesquilinearity and the module identity follow from the definition of the weak integral, and positivity from positivity of $\mu$.

For definiteness, let $P(x)=\sum_{j=0}^nx^jA_j$ with $\IPP{P}{P}_R=0$, and fix $h\in\Hh$.  Put $\bm h=(A_0h,\ldots,A_nh)^\top\in\Hh^{n+1}$.  Then
\[
 0=\ip{\IPP{P}{P}_Rh}{h}=\ip{H_n\bm h}{\bm h}.
\]
Since $H_n$ is positive and boundedly invertible, $\bm h=0$.  So $A_jh=0$ for every $j$ and every $h$, that is, $P=0$.

Symmetry holds because $x$ is a real scalar: it commutes with the operator coefficients and passes through the weak integral.
\end{proof}

\section{Hankel moment operators and Schur complements}\label{sec:hankel}

For $n\ge0$ define the block Hankel moment operator on $\Hh^{n+1}$ by $H_n=[\mu_{j+k}]_{j,k=0}^n$.  For $\bm h=(h_0,\ldots,h_n)^\top$,
\[
 \ip{H_n\bm h}{\bm h}_{\Hh^{n+1}}
 =\int_\R\Bigl\langle d\mu(x)\sum_{k=0}^nx^kh_k,\;\sum_{j=0}^nx^jh_j\Bigr\rangle,
\]
so strict quasi-definiteness is exactly $H_n>0$ boundedly for every $n$, while nondegeneracy corresponds only to injectivity of the associated forms.  Set
\[
 X_{n-1}(x)=[\id,x\id,\ldots,x^{n-1}\id],\qquad
 \nu_n=\begin{bmatrix}\mu_n\\ \mu_{n+1}\\ \vdots\\ \mu_{2n-1}\end{bmatrix}\quad(n\ge1),
 \qquad
 H_n=\begin{bmatrix}H_{n-1}&\nu_n\\ \nu_n^*&\mu_{2n}\end{bmatrix}.
\]

\begin{lemma}[Frobenius--Schur factorization]\label{lem:schur}
For $A>0$ boundedly invertible, the block operator $M=\begin{bsmallmatrix}A&B\\B^*&C\end{bsmallmatrix}$ is positive and boundedly invertible if and only if $S:=C-B^*A^{-1}B>0$ boundedly, and then
\[
 M=\begin{bmatrix}\id&0\\B^*A^{-1}&\id\end{bmatrix}
   \begin{bmatrix}A&0\\0&S\end{bmatrix}
   \begin{bmatrix}\id&A^{-1}B\\0&\id\end{bmatrix}.
\]
\end{lemma}

\begin{proof}
The factorization is checked by multiplying out.  The outer factors are boundedly invertible and adjoint to each other, so $M$ is congruent to $\diag(A,S)$.  Hence $M$ is positive and boundedly invertible if and only if $A$ and $S$ are.
\end{proof}

\begin{theorem}[Schur-complement construction]\label{thm:monic-construction}
Assume $H_n>0$ for all $n$.  Set $P_0(x)=\id$ and, for $n\ge1$,
\begin{equation}\label{eq:monic-formula}
 P_n(x)=x^n\id-X_{n-1}(x)H_{n-1}^{-1}\nu_n.
\end{equation}
Then $P_n$ is the unique monic right polynomial of degree $n$ with $\IPP{x^j\id}{P_n}_R=0$ for $0\le j<n$, its squared norm is
\begin{equation}\label{eq:Gamma-schur}
 \Gamma_n:=\IPP{P_n}{P_n}_R=\mu_{2n}-\nu_n^*H_{n-1}^{-1}\nu_n>0,
\end{equation}
the Schur complement of $H_{n-1}$ in $H_n$, and $\IPP{P_m}{P_n}_R=\delta_{mn}\Gamma_n$.  Moreover $\Gamma_0=\id$.
\end{theorem}

\begin{proof}
Put $c_n=H_{n-1}^{-1}\nu_n$, so that $P_n(x)=x^n\id-X_{n-1}(x)c_n$.

\emph{Orthogonality.}  Let $0\le j<n$.  The $j$th block row of $H_{n-1}$ is $[\mu_j,\ldots,\mu_{j+n-1}]$, and the $j$th block entry of $\nu_n$ is $\mu_{j+n}$.  Hence
\[
 \IPP{x^j\id}{P_n}_R=\mu_{j+n}-[\mu_j,\ldots,\mu_{j+n-1}]\,c_n
 =\bigl(\nu_n-H_{n-1}c_n\bigr)_j=0 .
\]

\emph{Uniqueness.}  If $\widetilde P_n$ is another monic solution, then $D=P_n-\widetilde P_n$ has degree at most $n-1$ and is orthogonal to every $x^j\id$ with $j<n$.  In particular $\IPP{D}{D}_R=0$, so $D=0$ by \Cref{prop:module-inner}.

\emph{The squared norm.}  Since $P_n$ is orthogonal to all polynomials of degree less than $n$,
\[
 \Gamma_n=\IPP{P_n}{P_n}_R=\IPP{x^n\id}{P_n}_R
 =\mu_{2n}-\nu_n^*c_n
 =\mu_{2n}-\nu_n^*H_{n-1}^{-1}\nu_n .
\]
This is the Schur complement of $H_{n-1}$ in $H_n$, so it is positive and boundedly invertible by \Cref{lem:schur}.

\emph{The rest.}  For $m<n$, $P_m$ has degree $m<n$, so $\IPP{P_m}{P_n}_R=0$.  Finally $\Gamma_0=\mu_0=\id$ by \Cref{ass:standing}.
\end{proof}

Formula \eqref{eq:Gamma-schur} is a prediction-error covariance: $P_n$ is the residual of the orthogonal projection of $x^n\id$ onto the polynomials of lower degree, and $\Gamma_n$ is the covariance of that residual.  For the prediction theory of Hilbert-space-valued stationary processes see \cite{Bingham2022,MissaouiBingham,MandrekarSalehi,Weron}.

\section{Three-term recurrences and block Jacobi operators}\label{sec:recurrence}

\subsection{Monic recurrence}

\begin{theorem}[Monic three-term recurrence]\label{thm:monic-recurrence}
With $P_{-1}=0$ one has, for $n\ge0$,
\begin{equation}\label{eq:monic-recurrence}
 xP_n(x)=P_{n+1}(x)+P_n(x)U_n+P_{n-1}(x)V_n,
\end{equation}
where $V_0=0$ and
\begin{equation}\label{eq:UV}
 U_n=\Gamma_n^{-1}\IPP{P_n}{xP_n}_R,\qquad
 V_n=\Gamma_{n-1}^{-1}\Gamma_n\ (n\ge1).
\end{equation}
Moreover $\Gamma_nU_n=U_n^*\Gamma_n$.
\end{theorem}

\begin{proof}
Since the $P_k$ are monic, every right polynomial of degree at most $n+1$ has a unique expansion $\sum_{k=0}^{n+1}P_kD_k$.  Pairing with $P_k$ gives $\Gamma_kD_k=\IPP{P_k}{\cdot}_R$.  Apply this to $xP_n$:
\[
 xP_n=\sum_{k=0}^{n+1}P_kD_k,\qquad \Gamma_kD_k=\IPP{P_k}{xP_n}_R .
\]
\begin{itemize}[leftmargin=1.5em]
\item $D_{n+1}=\id$, because $xP_n$ is monic of degree $n+1$.
\item For $k\le n-2$, symmetry (\Cref{prop:module-inner}) gives $\IPP{P_k}{xP_n}_R=\IPP{xP_k}{P_n}_R=0$, since $xP_k$ has degree less than $n$.  So $D_k=0$.
\item $D_n=\Gamma_n^{-1}\IPP{P_n}{xP_n}_R=U_n$.
\item $\Gamma_{n-1}D_{n-1}=\IPP{P_{n-1}}{xP_n}_R=\IPP{xP_{n-1}}{P_n}_R=\IPP{P_n}{P_n}_R=\Gamma_n$, because $xP_{n-1}-P_n$ has degree less than $n$.  So $D_{n-1}=V_n$.
\end{itemize}
Finally $\Gamma_nU_n=\IPP{P_n}{xP_n}_R$ is self-adjoint by symmetry, so $\Gamma_nU_n=U_n^*\Gamma_n$.
\end{proof}

\subsection{Canonical orthonormal system}

Set
\begin{equation}\label{eq:orthonormal}
 p_n(x)=P_n(x)\Gamma_n^{-1/2},
 \qquad
 A_n=\Gamma_{n-1}^{-1/2}\Gamma_n^{1/2}\ (n\ge1),
 \qquad
 B_n=\Gamma_n^{1/2}U_n\Gamma_n^{-1/2}\ (n\ge0).
\end{equation}
Then $\IPP{p_m}{p_n}_R=\delta_{mn}\id$, each $A_n$ is boundedly invertible, and $B_n=B_n^*$ by \Cref{thm:monic-recurrence}.  The associated left system is $p_n^L(z):=p_n(\overline z)^*$, so that $p_n^L(x)=p_n(x)^*$ for real $x$.

\begin{proposition}[Orthonormal recurrences]\label{prop:orth-recurrence}
With $p_{-1}=0$, for $n\ge0$,
\begin{align}
 xp_n(x)&=p_{n+1}(x)A_{n+1}^*+p_n(x)B_n+p_{n-1}(x)A_n,\label{eq:right-rec}\\
 xp_n^L(x)&=A_{n+1}p_{n+1}^L(x)+B_np_n^L(x)+A_n^*p_{n-1}^L(x).\label{eq:left-rec}
\end{align}
\end{proposition}

\begin{proof}
Multiply \eqref{eq:monic-recurrence} on the right by $\Gamma_n^{-1/2}$ and write each $P_k$ as $p_k\Gamma_k^{1/2}$.  The three coefficients are
\begin{align*}
 \Gamma_{n+1}^{1/2}\Gamma_n^{-1/2}&=A_{n+1}^*,\\
 \Gamma_n^{1/2}U_n\Gamma_n^{-1/2}&=B_n,\\
 \Gamma_{n-1}^{1/2}V_n\Gamma_n^{-1/2}=\Gamma_{n-1}^{1/2}\Gamma_{n-1}^{-1}\Gamma_n\Gamma_n^{-1/2}&=A_n,
\end{align*}
by \eqref{eq:UV} and \eqref{eq:orthonormal}.  This is \eqref{eq:right-rec}.  For real $x$, take adjoints in \eqref{eq:right-rec}; both sides of the result are polynomials in $x$, so the identity \eqref{eq:left-rec} holds for all $x$.
\end{proof}

\subsection{The block Jacobi operator and Favard's theorem}

Let $\ell^2(\N_0;\Hh)$ be the Hilbert space of square-summable $\Hh$-valued sequences and define
\begin{equation}\label{eq:Jacobi}
 J=\begin{bmatrix}
 B_0&A_1&0&\cdots\\
 A_1^*&B_1&A_2&\ddots\\
 0&A_2^*&B_2&\ddots\\
 \vdots&\ddots&\ddots&\ddots
 \end{bmatrix},
 \qquad\text{i.e.}\qquad
 (Ju)_n=A_n^*u_{n-1}+B_nu_n+A_{n+1}u_{n+1},\ \ A_0:=0.
\end{equation}
If $\sup_n(\norm{A_n}+\norm{B_n})<\infty$ then $J$ is bounded and self-adjoint.  Let $V_n:\Hh\to\ell^2(\N_0;\Hh)$ be the isometric embedding onto the $n$th coordinate and let $E_J$ be the spectral measure of $J$; define
\begin{equation}\label{eq:spectral-measure-J}
 \mu_J(\Delta)=V_0^*E_J(\Delta)V_0.
\end{equation}

\begin{theorem}[Bounded operator Favard theorem]\label{thm:favard}
Let $(A_n)_{n\ge1}$ be boundedly invertible, $(B_n)_{n\ge0}$ self-adjoint, with $\sup_n(\norm{A_n}+\norm{B_n})<\infty$.  Then \eqref{eq:right-rec} with $p_{-1}=0$, $p_0=\id$ determines a unique sequence of right operator polynomials, and these are orthonormal for the normalized compactly supported POVM $\mu_J$ of \eqref{eq:spectral-measure-J}.  Conversely, every compactly supported strictly quasi-definite normalized POVM produces, after a choice of unitary gauge, a bounded block Jacobi operator of the form \eqref{eq:Jacobi}.
\end{theorem}

\begin{proof}
Since every $A_{n+1}$ is invertible, \eqref{eq:right-rec} can be solved for $p_{n+1}$, so the polynomials are uniquely determined.  Write $p_n(x)=\sum_{k=0}^nx^kC_{n,k}$.

\emph{Step 1: the polynomials evaluated at $J$.}  We claim that
\begin{equation}\label{eq:favard-key}
 V_n=\sum_{k=0}^{n}J^kV_0C_{n,k}\qquad(n\ge0).
\end{equation}
The right-hand side is how we read ``$p_n(J)V_0$'' when the coefficients stand on the right.  From \eqref{eq:Jacobi},
\[
 JV_n=V_{n+1}A_{n+1}^*+V_nB_n+V_{n-1}A_n,\qquad V_{-1}:=0 .
\]
This is the recurrence \eqref{eq:right-rec}, with $V_m$ in place of $p_m$ and left multiplication by $J$ in place of multiplication by $x$.  We argue by induction.  The case $n=0$ is $V_0=V_0C_{0,0}$, since $p_0=\id$.  If \eqref{eq:favard-key} holds up to $n$, then
\[
 V_{n+1}A_{n+1}^*=JV_n-V_nB_n-V_{n-1}A_n
 =\sum_kJ^kV_0\Bigl[C_{n,k-1}-C_{n,k}B_n-C_{n-1,k}A_n\Bigr],
\]
with the convention $C_{m,k}=0$ outside $0\le k\le m$.  By \eqref{eq:right-rec} the bracket is the coefficient of $x^k$ in $p_{n+1}(x)A_{n+1}^*$, that is, $C_{n+1,k}A_{n+1}^*$.  Multiplying on the right by $(A_{n+1}^*)^{-1}$ gives \eqref{eq:favard-key} for $n+1$.

\emph{Step 2: orthonormality.}  By \eqref{eq:spectral-measure-J}, $\int x^j\,d\mu_J=V_0^*J^jV_0$.  Hence, by \eqref{eq:favard-key},
\[
 \IPP{p_m}{p_n}_{\mu_J}
 =\sum_{j,k}C_{m,j}^*\,V_0^*J^{j+k}V_0\,C_{n,k}
 =\Bigl(\sum_jJ^jV_0C_{m,j}\Bigr)^*\Bigl(\sum_kJ^kV_0C_{n,k}\Bigr)
 =V_m^*V_n=\delta_{mn}\id .
\]
Also $\mu_J(\R)=V_0^*V_0=\id$, and $\supp\mu_J\subseteq\spec J$ is compact.

\emph{Step 3: the converse.}  Let $\mu$ be compactly supported, normalized and strictly quasi-definite.  \Cref{prop:orth-recurrence} shows that multiplication by $x$, written in the orthonormal system $(p_n)$, is the block tridiagonal operator \eqref{eq:Jacobi}.  Its coefficients are bounded because $\supp\mu$ is compact.
\end{proof}

\begin{remark}[Gauge freedom]\label{rem:gauge}
If $U_0=\id$ and $U_1,U_2,\ldots$ are unitary and $\widetilde p_n=p_nU_n$, then
$\widetilde A_n=U_{n-1}^*A_nU_n$ and $\widetilde B_n=U_n^*B_nU_n$; the POVM $\mu_J$ is unchanged.  Choosing $U_n$ recursively from the polar decomposition $U_{n-1}^*A_n=\widetilde A_nU_n^*$ makes every $\widetilde A_n$ positive (\emph{type-$1$ gauge}); \eqref{eq:orthonormal} is the operator analogue of the type-$2$ gauge.  The functionals $\Tr(B_n^2)$ and $\Tr G(A_nA_n^*)$ are gauge invariant.
\end{remark}

\subsection{Sign convention}

We use the Herglotz convention $M(z)=\int_\R(x-z)^{-1}\,d\mu(x)$, so that $\Im M(z)\ge0$ for $\Im z>0$.  This agrees with the resolvent $V_0^*(J-z)^{-1}V_0$ and with the coefficient-stripping identities used later.

\section{Real-line Szeg\H{o} theory and the normalization of the sum rule}\label{sec:real-szego}

Normalize the free block Jacobi operator on $\ell^2(\N_0;\Hh)$ by $A_n=\id$, $B_n=0$.  Its scalar spectral measure at the zeroth coordinate is the semicircle law
\begin{equation}\label{eq:semicircle}
 d\SCm(x)=\wsc(x)\,dx,\qquad \wsc(x)=\frac{\sqrt{4-x^2}}{2\pi}\mathbf 1_{[-2,2]}(x),
\end{equation}
whereas the equilibrium measure of $[-2,2]$ is the arcsine law $d\mathrm{AS}=\was\,dx$ with $\was(x)=\pi^{-1}(4-x^2)^{-1/2}\mathbf 1_{[-2,2]}$.

\subsection{Two edge weights}

For a scalar probability measure $d\nu=f\,dx+d\nu_s$, the classical Szeg\H{o} condition is
\begin{equation}\label{eq:classical-szego}
 \int_{-2}^{2}\log f(x)\,\frac{dx}{\sqrt{4-x^2}}>-\infty,
\end{equation}
while the quasi-Szeg\H{o} condition is
\begin{equation}\label{eq:quasi-szego}
 \int_{-2}^{2}\log f(x)\,\sqrt{4-x^2}\,dx>-\infty .
\end{equation}
The second is weaker at the band edges.  Killip and Simon proved that it is exactly the entropy condition attached to Hilbert--Schmidt perturbations, once the discrete spectrum outside $[-2,2]$ is also controlled \cite{KillipSimon2003}.  Define the outlier cost
\begin{equation}\label{eq:outlier-cost}
 \Phiout(E)=\begin{cases}
 \displaystyle\int_2^{|E|}\sqrt{t^2-4}\,dt, & |E|\ge2,\\[1ex]
 0,& |E|<2,
 \end{cases}
\end{equation}
with the closed form
\begin{equation}\label{eq:outlier-closed}
 \Phiout(E)=\frac{|E|}{2}\sqrt{E^2-4}-2\log\frac{|E|+\sqrt{E^2-4}}{2},\qquad|E|\ge2,
\end{equation}
so that $\Phiout(E)=\tfrac43(|E|-2)^{3/2}(1+o(1))$ as $|E|\downarrow2$.  Equivalently, with $E=\gamma+\gamma^{-1}$ and $|\gamma|>1$,
\begin{equation}\label{eq:outlier-beta}
 \Phiout(E)=\tfrac12\bigl(\gamma^2-\gamma^{-2}\bigr)-2\log|\gamma| .
\end{equation}

\begin{theorem}[Scalar Killip--Simon theorem \cite{KillipSimon2003}]\label{thm:scalar-KS}
Let $J$ be a scalar Jacobi matrix on $\ell^2(\N_0)$ with $a_n>0$ $(n\ge1)$, $b_n\in\R$ $(n\ge0)$, and spectral measure $\nu$ at $\delta_0$, with Lebesgue decomposition $d\nu=f\,dx+d\nu_s$ on $[-2,2]$.  Then
\begin{equation}\label{eq:scalar-KS}
 \underbrace{\int_{-2}^{2}\log\frac{\wsc(x)}{f(x)}\,d\SCm(x)}_{=\;\Ent(\SCm\mid\nu)}
 \;+\;\sum_j\Phiout(E_j)
 \;=\;\sum_{n\ge0}\tfrac12 b_n^2+\sum_{n\ge1}G(a_n^2),
 \qquad G(t)=t-1-\log t,
\end{equation}
both sides taking values in $[0,\infty]$, the sum on the left running over the eigenvalues of $J$ outside $[-2,2]$.  Finiteness of either side is equivalent to $J-J_0\in\Stwo$, and then also to the conjunction of
$\sigma_{\mathrm{ess}}(J)=[-2,2]$, $\sum_j(|E_j|-2)^{3/2}<\infty$, and \eqref{eq:quasi-szego}.
\end{theorem}

We quote \Cref{thm:scalar-KS} for orientation and to fix the normalization.  It is not used as an input anywhere below: it is the case $p=1$ of \Cref{thm:matrix-KS}, which is proved in \Cref{sec:native-transfer}.

\subsection{Fixing the constants}

The constants in \eqref{eq:scalar-KS} differ across the literature according to the normalization of $\Phiout$ and of the entropy, and every statement in \Cref{sec:entropy,sec:native-transfer,sec:operator-KS} depends on them.  We therefore record two exactly solvable cases; both are elementary and both confirm \eqref{eq:scalar-KS} as stated.

\begin{proposition}[Normalization check]\label{prop:normalization}
Let $J_0$ be free and let $m_0(z)=\tfrac12(-z+\sqrt{z^2-4})$ be its $m$-function.
\begin{enumerate}[label=\emph{(\roman*)}]
\item \emph{(Diagonal perturbation.)}  Let $J$ agree with $J_0$ except for $b_0=\beta\in\R$.  Then, on $x=2\cos\theta\in(-2,2)$,
$\wsc/f=|\beta-e^{i\theta}|^2$, and
\[
 \Ent(\SCm\mid\nu)=\begin{cases}\tfrac12\beta^2,&|\beta|\le1,\\[2pt]
 2\log|\beta|+\tfrac12\beta^{-2},&|\beta|>1,\end{cases}
\]
while $J$ has an eigenvalue $E=\beta+\beta^{-1}$ precisely when $|\beta|>1$, with $\Phiout(E)=\tfrac12(\beta^2-\beta^{-2})-2\log|\beta|$.  In both cases
$\Ent(\SCm\mid\nu)+\sum_j\Phiout(E_j)=\tfrac12\beta^2$, which is the right-hand side of \eqref{eq:scalar-KS}.
\item \emph{(Off-diagonal perturbation.)}  Let $J$ agree with $J_0$ except for $a_1=\alpha>0$, and set $c=\alpha^2-1$.  Then $\wsc/f=|c-e^{2i\theta}|^2/(1+c)$, and for $0<\alpha^2<2$
\[
 \Ent(\SCm\mid\nu)=c-\log(1+c)=G(\alpha^2),
\]
with no eigenvalues outside $[-2,2]$.  For $\alpha^2>2$ there are exactly two eigenvalues $E_\pm=\pm(\gamma+\gamma^{-1})$ with $\gamma=\sqrt{\alpha^2-1}$, and again
$\Ent(\SCm\mid\nu)+\Phiout(E_+)+\Phiout(E_-)=G(\alpha^2)$.
\end{enumerate}
\end{proposition}

\begin{proof}
Throughout, $x=2\cos\theta$ with $\theta\in(0,\pi)$, and boundary values are taken from the upper half-plane, where $m_0(x+i0)=-e^{-i\theta}$.  In this variable $\wsc(x)=\pi^{-1}\sin\theta$ and $d\SCm=\frac2\pi\sin^2\theta\,d\theta$.  We use the integral
\begin{equation}\label{eq:sin2cos}
 \int_0^\pi\sin^2\theta\,\cos k\theta\,d\theta=\frac\pi2\,\delta_{k0}-\frac\pi4\,\delta_{k2}\qquad(k\ge0).
\end{equation}

(i) \emph{Density.}  Coefficient stripping gives $m(z)=\bigl(\beta-z-m_0(z)\bigr)^{-1}$.  On the band this is $m=(\beta-e^{i\theta})^{-1}$, so
\[
 f=\pi^{-1}\Im m=\pi^{-1}\sin\theta\,|\beta-e^{i\theta}|^{-2},
 \qquad
 \frac{\wsc}{f}=|\beta-e^{i\theta}|^2 .
\]
\emph{Entropy.}  Therefore
\[
 \Ent(\SCm\mid\nu)=\int\log\frac{\wsc}{f}\,d\SCm=\frac4\pi\int_0^\pi\sin^2\theta\,\log|\beta-e^{i\theta}|\,d\theta .
\]
If $|\beta|<1$, write $\log|\beta-e^{i\theta}|=\log|1-\beta e^{-i\theta}|=-\sum_{k\ge1}k^{-1}\beta^k\cos k\theta$.  By \eqref{eq:sin2cos} only $k=2$ contributes, and $\Ent=\frac4\pi\cdot\frac{\beta^2}2\cdot\frac\pi4=\frac12\beta^2$.  If $|\beta|>1$, write $\log|\beta-e^{i\theta}|=\log|\beta|+\log|1-\beta^{-1}e^{i\theta}|$.  The same computation gives $\Ent=2\log|\beta|+\frac12\beta^{-2}$.  The case $|\beta|=1$ follows by continuity.

\emph{Eigenvalue.}  Off the band, $m$ has a pole where $\beta=z+m_0(z)$.  With $z=\gamma+\gamma^{-1}$ and $|\gamma|>1$ we have $m_0(z)=-\gamma^{-1}$, so the condition reads $\gamma=\beta$.  Thus there is one eigenvalue, $E=\beta+\beta^{-1}$, exactly when $|\beta|>1$, and \eqref{eq:outlier-beta} gives its cost.  In both regimes the sum is $\frac12\beta^2$.

(ii) \emph{Density.}  Here $m(z)=\bigl(-z-\alpha^2m_0(z)\bigr)^{-1}$.  On the band the denominator is $-e^{i\theta}+ce^{-i\theta}$ (use $\alpha^2=1+c$), so
\[
 \frac{\wsc}{f}=\frac{|c-e^{2i\theta}|^2}{1+c}.
\]
\emph{Entropy.}  For $|c|<1$, expanding $\log|c-e^{2i\theta}|=-\sum_{k\ge1}k^{-1}c^k\cos2k\theta$ and using \eqref{eq:sin2cos} gives $\int_0^\pi\sin^2\theta\log|c-e^{2i\theta}|\,d\theta=\frac{\pi c}4$.  Hence
\[
 \Ent=\frac2\pi\int_0^\pi\sin^2\theta\bigl[2\log|c-e^{2i\theta}|-\log(1+c)\bigr]d\theta=c-\log(1+c)=G(\alpha^2).
\]
\emph{Eigenvalues.}  Off the band the denominator vanishes where $\gamma^2=c$, with $z=\gamma+\gamma^{-1}$ and $|\gamma|>1$.  Both roots $\gamma=\pm\sqrt{c}$ qualify exactly when $c>1$, that is, $\alpha^2>2$, and they give the two eigenvalues $E_\pm$.  For $c>1$ the same Fourier computation, applied to $\log|c-e^{2i\theta}|=\log c+\log|1-c^{-1}e^{2i\theta}|$, together with \eqref{eq:outlier-beta} for $E_+$ and $E_-$, gives the total $G(\alpha^2)$.
\end{proof}

\subsection{The matrix entropy}

Let $\Sigma$ be a normalized nontrivial $p\times p$ matrix measure and write, on $[-2,2]$,
\begin{equation}\label{eq:matrix-decomp}
 d\Sigma(x)=W(x)\,d\SCm(x)+d\Sigma_s(x),\qquad W(x)\ge0,\quad\Sigma_s\perp\SCm.
\end{equation}
The matrix quasi-Szeg\H{o} functional is
\begin{equation}\label{eq:matrix-entropy}
 \Ent(\SCm\mid\Sigma):=-\int_{-2}^{2}\log\det W(x)\,d\SCm(x)\in[0,+\infty],
\end{equation}
with the value $+\infty$ when the negative part is not integrable.  Normalization makes this functional nonnegative: equivalently,
\[
 \Ent(\SCm\mid\Sigma)=\int\tr G(W)\,d\SCm+\tr\Sigma_s(\R)\ge0,
\]
as follows by cancelling the linear term using $\int(W-I)\,d\SCm=-\Sigma_s(\R)$.  For positive invertible $X$ set
\begin{equation}\label{eq:G-function}
 G(X)=X-\id-\log X\ \ge 0,
\end{equation}
by functional calculus, with $G(\id+Y)=\tfrac12Y^2+O(\norm Y^3)$ near the identity.

\section{A regularized operator entropy}\label{sec:entropy}

We now take $\dim\Hh=\infty$.  The obstruction announced in \Cref{sec:intro} is that $-\log\detF W$ requires $W-\id\in\Sone$, whereas the coefficient side of the sum rule is a Hilbert--Schmidt condition.  The following elementary identity resolves this.  For the regularized determinant $\detII$ and its continuity on $\id+\Stwo$ we refer to \cite{SimonTraceIdeals}.

\begin{lemma}\label{lem:det2}
Let $X\ge0$ with $X-\id\in\Stwo$.  Extend $G(t)=t-1-\log t$ by $G(0)=+\infty$.  Then
\[
 \Tr G(X)=-\log\detII X\in[0,\infty],
\]
where $-\log0:=+\infty$.  If moreover $X>0$ and $X-\id\in\Sone$, then
\begin{equation}\label{eq:det2-detF}
 -\log\detF X=\Tr G(X)-\Tr(X-\id).
\end{equation}
\end{lemma}

\begin{proof}
Write $X=\id+A$ with $A=A^*\in\Stwo$ and eigenvalues $\lambda_j\ge-1$.  If some $\lambda_j=-1$, then $\detII X=0$ and both sides are $+\infty$.  Otherwise
\[
 \detII(\id+A)=\prod_j(1+\lambda_j)e^{-\lambda_j},
\]
so
\[
 -\log\detII X
 =\sum_j[\lambda_j-\log(1+\lambda_j)]
 =\Tr G(X),
\]
all summands being nonnegative.  If $A\in\Sone$ and $X>0$, then
$\detII X=\detF X\,e^{-\Tr A}$, which gives \eqref{eq:det2-detF}.
\end{proof}

\begin{definition}[Regularized operator entropy]\label{def:reg-entropy}
Let $\mu$ be a normalized POVM on $\R$.  Write $\mu=\mu_{\mathrm{ac}}+\mu_{\mathrm{sing}}$, where $d\mu_{\mathrm{ac}}=f(x)\,dx$ is the part of $\mu$ absolutely continuous with respect to Lebesgue measure on $[-2,2]$ and $\mu_{\mathrm{sing}}$ is everything else, i.e.\ the singular part inside the band \emph{together with} all of $\mu(\R\setminus[-2,2])$.  Put
\begin{equation}\label{eq:W-def}
 W(x):=\frac{f(x)}{\wsc(x)},\qquad x\in(-2,2),
\end{equation}
and suppose $W(x)-\id\in\Stwo$ for a.e.\ $x$ with $x\mapsto\norm{W(x)-\id}_2$ measurable.  Set
\begin{equation}\label{eq:reg-entropy}
 \Ent(\SCm\mid\mu):=\int_{-2}^{2}\Tr G\bigl(W(x)\bigr)\,d\SCm(x)
 \;+\;\Tr\,\mu_{\mathrm{sing}}(\R)\ \in[0,\infty].
\end{equation}
\end{definition}

\begin{theorem}[Properties of the regularized entropy]\label{thm:reg-entropy}
Under the hypotheses of \Cref{def:reg-entropy}:
\begin{enumerate}[label=\emph{(\roman*)}]
\item Both summands in \eqref{eq:reg-entropy} are nonnegative, and by \Cref{lem:det2} the first one equals
\[
 \int_{-2}^{2}\bigl[-\log\detII W(x)\bigr]\,d\SCm(x).
\]
Thus $\Ent$ is well defined in $[0,\infty]$, with no trace-class hypothesis on $W-\id$.
\item If in addition $W(x)-\id\in\Sone$ a.e.\ with $\int\norm{W-\id}_1\,d\SCm<\infty$, and $\mu_{\mathrm{sing}}(\R)\in\Sone$, then
\[
 \Ent(\SCm\mid\mu)=-\int_{-2}^{2}\log\detF W(x)\,d\SCm(x).
\]
\item For $\dim\Hh=p<\infty$, $\Ent$ coincides with \eqref{eq:matrix-entropy}.
\item $\Ent$ is additive under orthogonal direct sums: if $\mu=\bigoplus_r\mu^{(r)}$ with respect to $\Hh=\bigoplus_r\Hh_r$, then $\Ent(\SCm\mid\mu)=\sum_r\Ent(\SCm\mid\mu^{(r)})$.
\end{enumerate}
\end{theorem}

\begin{proof}
(i) $G\ge0$ gives $\Tr G(W)\ge0$, and $\mu_{\mathrm{sing}}\ge0$ gives $\Tr\mu_{\mathrm{sing}}(\R)\ge0$.  The identification is \Cref{lem:det2}.

(ii) Since $\mu(\R)=\id$ and $\SCm$ is a probability measure, \eqref{eq:W-def} gives $\int_{-2}^2W\,d\SCm=\mu_{\mathrm{ac}}(\R)$.  Hence
\begin{equation}\label{eq:trace-defect}
 \int_{-2}^2\bigl(W(x)-\id\bigr)\,d\SCm(x)=\mu_{\mathrm{ac}}(\R)-\id=-\,\mu_{\mathrm{sing}}(\R),
\end{equation}
an identity between trace-class operators.  By \eqref{eq:det2-detF}, $-\log\detF W=\Tr G(W)-\Tr(W-\id)$ pointwise.  Integrate and use the trace of \eqref{eq:trace-defect}:
\[
 -\int\log\detF W\,d\SCm=\int\Tr G(W)\,d\SCm+\Tr\mu_{\mathrm{sing}}(\R)=\Ent(\SCm\mid\mu).
\]

(iii) In finite dimension all Schatten classes coincide.  The integrability hypothesis of (ii) also holds: $W\ge0$ gives $\norm{W-\id}_1\le\Tr W+p$, and $\int\Tr W\,d\SCm\le p$.  So (ii) applies, with $\detF=\det$.

(iv) $\Tr G(\bigoplus_rW_r)=\sum_r\Tr G(W_r)$, and the trace of a positive operator is additive over a direct sum.  All terms are nonnegative.
\end{proof}

\subsection{Intrinsic compression entropy and lower semicontinuity}

The represented formula \eqref{eq:reg-entropy} is the natural $\detII$ expression when a Hilbert--Schmidt relative density exists.  For passage to finite-dimensional compressions it is useful to have an equivalent definition that makes sense for an arbitrary normalized POVM.

\begin{definition}[Compression entropy]\label{def:compression-entropy}
For a normalized POVM $\mu$ on $\Hh$, define
\begin{equation}\label{eq:compression-entropy}
 \Entc(\SCm\mid\mu)
 :=
 \sup_{\substack{Q=Q^*=Q^2\\0<\operatorname{rank}Q<\infty}}
 \Ent\bigl(\SCm\mid Q\mu Q|_{Q\Hh}\bigr)\in[0,\infty],
\end{equation}
where the entropy on the right is the finite-dimensional matrix entropy \eqref{eq:matrix-entropy}.  The compression is normalized on $Q\Hh$ because $(Q\mu Q)(\R)=Q=I_{Q\Hh}$.
\end{definition}

\begin{lemma}[Matrix compression monotonicity]\label{lem:entropy-compression}
Let $\Sigma$ be a normalized $p\times p$ matrix measure and let $U:\C^q\to\C^p$ be an isometry.  Then
\begin{equation}\label{eq:entropy-compression-monotone}
 \Ent(\SCm\mid U^*\Sigma U)\le \Ent(\SCm\mid\Sigma).
\end{equation}
\end{lemma}

\begin{proof}
Write $d\Sigma=W\,d\SCm+d\Sigma_s$.  Since $\Sigma(\R)=I$, we have $\int(W-I)\,d\SCm=-\Sigma_s(\R)$.  Taking traces and adding $-\int\log\det W\,d\SCm$ gives the identity
\begin{equation}\label{eq:matrix-G-entropy}
 \Ent(\SCm\mid\Sigma)
 =
 \int\tr G(W)\,d\SCm+\tr\Sigma_s(\R).
\end{equation}
The compressed measure $U^*\Sigma U$ has density $U^*WU$ and singular part $U^*\Sigma_sU$.  We compare the two terms of \eqref{eq:matrix-G-entropy} separately.

\emph{The density term.}  Assume first $W>0$.  The function $G(t)=t-1-\log t$ is operator convex on $(0,\infty)$, and $X\mapsto U^*XU$ is a unital positive map from $M_p$ to $M_q$.  Jensen's operator inequality therefore gives
\[
 G(U^*WU)\le U^*G(W)U,
 \qquad\text{so}\qquad
 \tr G(U^*WU)\le\tr\bigl(U^*G(W)U\bigr)\le\tr G(W),
\]
where the last step uses $UU^*\le I$ and $G(W)\ge0$.  If $W$ is only positive semidefinite, apply this to $W+\varepsilon I$ and let $\varepsilon\downarrow0$.  The eigenvalues of $U^*WU+\varepsilon I$ and of $W+\varepsilon I$ converge, and $G$ is continuous from $[0,\infty)$ to $[0,\infty]$, so both sides converge in $[0,\infty]$.

\emph{The singular term.}  $\tr\bigl(U^*\Sigma_s(\R)U\bigr)\le\tr\Sigma_s(\R)$, again because $UU^*\le I$.

Integrating the density term and adding the singular term gives \eqref{eq:entropy-compression-monotone}.
\end{proof}

\begin{lemma}[Finite-dimensional variational formula]\label{lem:matrix-entropy-lsc}
Let $K\subset\R$ be a compact set containing $[-2,2]$, and let $\Sigma$ be a normalized $p\times p$ matrix measure supported in $K$.  Then
\begin{equation}\label{eq:entropy-variational}
 \Ent(\SCm\mid\Sigma)
 =
 \sup_{\substack{F\in C(K;M_p^{\rm sa})\\F(x)<I\ \forall x}}
 \left\{
 \int_K\tr\!\bigl(F(x)\,d\Sigma(x)\bigr)
 +
 \int_{-2}^{2}\tr\log(I-F(x))\,d\SCm(x)
 \right\}.
\end{equation}
Consequently $\Sigma\mapsto\Ent(\SCm\mid\Sigma)$ is lower semicontinuous for weak convergence of normalized matrix measures supported in a common compact set.
\end{lemma}

For a test function $F$ write $V(F)$ for the expression in braces in \eqref{eq:entropy-variational}.  The proof shows $V(F)\le\Ent$ for every $F$ (Steps 1--2), constructs Borel $F$ with $V(F)$ close to $\Ent$ (Step 3), and replaces them by continuous ones (Step 4).

\begin{proof}
\emph{Step 1: pointwise duality.}  For a positive semidefinite matrix $X$, with $\tr G(X)=+\infty$ when $X$ is singular,
\begin{equation}\label{eq:trG-duality}
 \tr G(X)=\sup_{Y=Y^*<I}\bigl\{\tr(YX)+\tr\log(I-Y)\bigr\}.
\end{equation}
First let $X>0$.  For fixed $Y<I$ put $Z:=X^{1/2}(I-Y)X^{1/2}>0$.  Then $\tr(YX)=\tr X-\tr Z$ and $\tr\log(I-Y)=\tr\log Z-\tr\log X$, so
\[
 \tr(YX)+\tr\log(I-Y)
 =\tr G(X)-\bigl[\tr Z-p-\tr\log Z\bigr]
 \le\tr G(X),
\]
because $z-1-\log z\ge0$ for every eigenvalue $z$ of $Z$.  Equality holds when $Z=I$, that is, for $Y=I-X^{-1}$, which is admissible.  Now let $X$ be singular and let $\Pi$ be the projection onto $\ker X$.  For $Y=-c\,\Pi$ we get $\tr(YX)=0$ and $\tr\log(I-Y)=\operatorname{rank}\Pi\cdot\log(1+c)\to\infty$ as $c\to\infty$.  So both sides of \eqref{eq:trG-duality} are $+\infty$.

\emph{Step 2: $V(F)\le\Ent(\SCm\mid\Sigma)$.}  Write $d\Sigma=W\,d\SCm+d\Sigma_{\rm sing}$, where $\Sigma_{\rm sing}$ is the $\SCm$-singular part on $[-2,2]$ together with all mass outside $[-2,2]$.  By \eqref{eq:matrix-G-entropy}, $\Ent(\SCm\mid\Sigma)=\int\tr G(W)\,d\SCm+\tr\Sigma_{\rm sing}(\R)$.  For continuous $F<I$,
\[
 V(F)=\int_{-2}^2\bigl[\tr(FW)+\tr\log(I-F)\bigr]d\SCm+\int_K\tr(F\,d\Sigma_{\rm sing}).
\]
The first integrand is at most $\tr G(W)$ by Step 1, with $Y=F(x)$.  The second integral is at most $\tr\Sigma_{\rm sing}(\R)$, since $F\le I$ and $\Sigma_{\rm sing}\ge0$.

\emph{Step 3: Borel test functions that nearly attain $\Ent$.}  Fix $\delta\in(0,\frac12)$ and a parameter $\kappa>0$ to be chosen.  The measure $\Sigma_{\rm sing}$ is carried by a Borel set $S\subseteq K$ with $\SCm(S)=0$.  By regularity there are a compact set $S_0\subseteq S$ and an open set $U\supseteq S$ with
\[
 \tr\Sigma_{\rm sing}(K\setminus S_0)<\delta^2,\qquad \SCm(U)<\kappa .
\]
By Urysohn's lemma choose a continuous $\chi:K\to[0,1]$ with $\chi=1$ on $S_0$ and $\chi=0$ off $U$.  For $t\ge0$ put
\[
 h_\delta(t):=1-\bigl(\min\{t,\delta^{-1}-\delta\}+\delta\bigr)^{-1},
 \qquad\text{so that}\qquad
 1-\delta^{-1}\le h_\delta\le1-\delta,
\]
and define
\[
 Y_\delta(x):=h_\delta\bigl(W(x)\bigr),
 \qquad
 F^\circ:=\chi\,(1-\delta)I+(1-\chi)\,Y_\delta .
\]
Both $Y_\delta$ and $F^\circ$ are Borel, $-(\delta^{-1}-1)I\le F^\circ\le(1-\delta)I$, and $\delta I\le I-F^\circ\le\delta^{-1}I$.

\emph{The singular part.}  $F^\circ=(1-\delta)I$ on $S_0$, and $F^\circ\ge-\delta^{-1}I$ everywhere.  Hence
\[
 \int\tr(F^\circ\,d\Sigma_{\rm sing})\ge(1-\delta)\tr\Sigma_{\rm sing}(S_0)-\delta^{-1}\tr\Sigma_{\rm sing}(K\setminus S_0)
 \ge(1-\delta)\tr\Sigma_{\rm sing}(\R)-2\delta .
\]

\emph{The absolutely continuous part.}  Put $\varphi_\delta:=\tr(Y_\delta W)+\tr\log(I-Y_\delta)$.  Since $I-F^\circ=\chi\delta I+(1-\chi)(I-Y_\delta)$ and $\log$ is operator concave,
\[
 \tr(F^\circ W)+\tr\log(I-F^\circ)
 \ge(1-\chi)\varphi_\delta+\chi\bigl[(1-\delta)\tr W+p\log\delta\bigr].
\]
In terms of the eigenvalues $\lambda_i$ of $W$, $\varphi_\delta=\sum_i\psi_\delta(\lambda_i)$, where $\psi_\delta(t):=t\,h_\delta(t)+\log(1-h_\delta(t))$, that is,
\[
 \psi_\delta(t)=
 \begin{cases}
 t-t(t+\delta)^{-1}-\log(t+\delta), & 0\le t\le\delta^{-1}-\delta,\\[2pt]
 (1-\delta)t+\log\delta, & t>\delta^{-1}-\delta.
 \end{cases}
\]
In both cases $\psi_\delta(t)\le t+|\log\delta|$, so $\varphi_\delta\le\tr W+p|\log\delta|$.  The right-hand side above is therefore at least $\varphi_\delta-\chi\bigl[\delta\tr W+2p|\log\delta|\bigr]$.  Since $\chi$ vanishes off $U$ and $\int\tr W\,d\SCm\le p$,
\[
 \int\bigl[\tr(F^\circ W)+\tr\log(I-F^\circ)\bigr]d\SCm\ge\int\varphi_\delta\,d\SCm-\delta p-2p|\log\delta|\,\kappa .
\]
Choose $\kappa=\delta/(2p|\log\delta|)$.  Then
\begin{equation}\label{eq:Fcirc-bound}
 V(F^\circ)\ge\int\varphi_\delta\,d\SCm+(1-\delta)\tr\Sigma_{\rm sing}(\R)-(p+3)\delta .
\end{equation}

\emph{The limit $\delta\downarrow0$.}  Fix $t\ge0$.  For small $\delta$ we have $t\le\delta^{-1}-\delta$, so $\psi_\delta(t)=t-t(t+\delta)^{-1}-\log(t+\delta)\to G(t)$, with $G(0)=+\infty$.  Hence $\varphi_\delta\to\tr G(W)$ pointwise (with the value $+\infty$ where $W$ is singular).  Moreover $\psi_\delta\ge-\frac12$.  On the first branch, $-\log(t+\delta)\ge1-t-\delta$ gives $\psi_\delta(t)\ge1-\delta-t(t+\delta)^{-1}\ge-\delta$.  On the second, $(1-\delta)t\ge(1-\delta)(\delta^{-1}-\delta)\ge\delta^{-1}-\frac32$ and $\log\delta\ge1-\delta^{-1}$.  So $\varphi_\delta+\frac p2\ge0$, and Fatou's lemma gives $\liminf_{\delta\downarrow0}\int\varphi_\delta\,d\SCm\ge\int\tr G(W)\,d\SCm$.  With \eqref{eq:Fcirc-bound} and \eqref{eq:matrix-G-entropy}, this gives $\liminf_{\delta\downarrow0}V(F^\circ)\ge\Ent(\SCm\mid\Sigma)$, also when $\Ent=+\infty$.

\emph{Step 4: continuous test functions.}  Fix $\delta$ and the Borel function $F^\circ$ of Step 3.  We find continuous $F<I$ with $V(F)$ arbitrarily close to $V(F^\circ)$.  The measures $\SCm$ and $\tr\Sigma$ are finite and regular, so by Lusin's theorem, for every $\eta>0$, there is a compact $L\subseteq K$ with
\[
 (\SCm+\tr\Sigma)(K\setminus L)<\eta
\]
and $F^\circ|_L$ continuous.  Extend $F^\circ|_L$ to a continuous function $\widetilde F$ on $K$ with values in the Hermitian matrices, by Tietze's theorem applied to the real coordinates.  Then $\widetilde F$ is bounded by a constant $C_{\delta,p}$.  Put
\[
 F:=(1-\delta)I-\bigl((1-\delta)I-\widetilde F\bigr)_+ .
\]
This $F$ is continuous, satisfies $F\le(1-\delta)I<I$, is bounded below by $-C_{\delta,p}I$, and equals $F^\circ$ on $L$.  The integrands of $V(F)$ and $V(F^\circ)$ agree on $L$.  Off $L$, both $F$ and $F^\circ$ lie between $-C_{\delta,p}I$ and $(1-\delta)I$, so $|\tr(F\,d\Sigma)|\le C_{\delta,p}\,d(\tr\Sigma)$ and $|\tr\log(I-F)|\le p\log\bigl((1+C_{\delta,p})/\delta\bigr)$, and likewise for $F^\circ$.  Hence $|V(F)-V(F^\circ)|\le C'_{\delta,p}\,\eta$.  Letting $\eta\to0$, then $\delta\to0$, proves \eqref{eq:entropy-variational}.

\emph{Step 5: lower semicontinuity.}  For fixed continuous $F<I$, the map $\Sigma\mapsto\int\tr(F\,d\Sigma)$ is weakly continuous, and the other term of $V(F)$ does not depend on $\Sigma$.  A supremum of continuous functions is lower semicontinuous.
\end{proof}

\begin{theorem}[Compression representation]\label{thm:compression-representation}
Assume $\mu$ satisfies the hypotheses of \Cref{def:reg-entropy}.  Then
\begin{equation}\label{eq:Entc-Ent}
 \Entc(\SCm\mid\mu)=\Ent(\SCm\mid\mu).
\end{equation}
Thus the compression entropy is an intrinsic extension of the $\detII$ formula to arbitrary normalized POVMs.
\end{theorem}

\begin{proof}
For a finite-rank projection $Q$, the matrix measure $Q\mu Q|_{Q\Hh}$ has density $QWQ$ and singular part $Q\mu_{\rm sing}Q$, because the Lebesgue decomposition is linear.  By \eqref{eq:matrix-G-entropy},
\begin{equation}\label{eq:compressed-entropy-formula}
 \Ent(\SCm\mid Q\mu Q)=\int\tr G(QWQ)\,d\SCm+\tr\bigl(Q\mu_{\rm sing}(\R)Q\bigr).
\end{equation}

\emph{Step 1: $\Entc\le\Ent$.}  Fix $x$ with $W(x)>0$.  Jensen's operator inequality for the unital positive map $X\mapsto QXQ|_{Q\Hh}$ gives $\tr G(QWQ)\le\Tr(QG(W)Q)\le\Tr G(W)$.  If $W(x)$ is not invertible, apply this to $W+\varepsilon I$.  Since $G(t+\varepsilon)\le G(t)+\varepsilon$ for $t\ge0$, we get $\tr G(Q(W+\varepsilon)Q)\le\Tr G(W)+\varepsilon\operatorname{rank}Q$, and letting $\varepsilon\downarrow0$ gives the same bound.  Also $\tr(Q\mu_{\rm sing}(\R)Q)\le\Tr\mu_{\rm sing}(\R)$.  By \eqref{eq:compressed-entropy-formula}, $\Ent(\SCm\mid Q\mu Q)\le\Ent(\SCm\mid\mu)$ for every $Q$.

\emph{Step 2: $\Entc\ge\Ent$.}  Choose finite-rank projections $Q_k\uparrow I$ strongly, and put
\[
 g_k(x):=\tr G\bigl(Q_kW(x)Q_k\bigr),\qquad X_k(x):=Q_kW(x)Q_k+(I-Q_k).
\]
Since $G(1)=0$, $g_k=\Tr G(X_k)=-\log\detII X_k$ by \Cref{lem:det2}.  For a.e.\ $x$, $X_k(x)-I=Q_k(W(x)-I)Q_k\to W(x)-I$ in $\Stwo$.  The regularized determinant is continuous on $I+\Stwo$, so $g_k(x)\to-\log\detII W(x)=\Tr G(W(x))$ in $[0,\infty]$.  Fatou's lemma gives
\[
 \int\Tr G(W)\,d\SCm\le\liminf_{k\to\infty}\int g_k\,d\SCm .
\]
Moreover $\tr(Q_k\mu_{\rm sing}(\R)Q_k)\uparrow\Tr\mu_{\rm sing}(\R)$.  Adding the two and using \eqref{eq:compressed-entropy-formula},
\[
 \Ent(\SCm\mid\mu)\le\liminf_{k\to\infty}\Ent(\SCm\mid Q_k\mu Q_k)\le\Entc(\SCm\mid\mu).
\]
\end{proof}

\begin{corollary}[Weak lower semicontinuity]\label{cor:Entc-lsc}
Let $\mu_m,\mu$ be normalized POVMs on the same Hilbert space, all supported in a fixed compact set, and assume
\[
 \int f\,d\mu_m\longrightarrow\int f\,d\mu
\]
in the weak operator topology for every $f\in C(K)$.  Then
\begin{equation}\label{eq:Entc-lsc}
 \Entc(\SCm\mid\mu)\le\liminf_{m\to\infty}\Entc(\SCm\mid\mu_m).
\end{equation}
\end{corollary}

\begin{proof}
Enlarging $K$, we may assume $[-2,2]\subseteq K$.  Fix a finite-rank $Q$.  The matrix measures $Q\mu_mQ|_{Q\Hh}$ converge weakly to $Q\mu Q|_{Q\Hh}$.  By \Cref{lem:matrix-entropy-lsc} and \Cref{def:compression-entropy},
\[
 \Ent(\SCm\mid Q\mu Q)
 \le\liminf_m\Ent(\SCm\mid Q\mu_mQ)
 \le\liminf_m\Entc(\SCm\mid\mu_m).
\]
Take the supremum over $Q$.
\end{proof}

\begin{remark}[Why the regularization is necessary]\label{rem:necessary}
\Cref{ex:not-trace-class} below exhibits a block Jacobi operator with $J-J_0\in\Stwo$, finite coefficient energy, and $W(x)-\id\in\Stwo\setminus\Sone$ for a.e.\ $x$, so that $\detF W(x)$ is undefined.  A sum rule written with the Fredholm determinant would therefore not apply to all Hilbert--Schmidt perturbations of $J_0$.  \Cref{def:reg-entropy} gives the $\detII$ formula on the whole Hilbert--Schmidt class, and \Cref{def:compression-entropy,thm:compression-representation} extend it to POVMs that have no operator-valued density.
\end{remark}

\section{A native finite-fibre Killip--Simon calculus}\label{sec:native-transfer}

This section proves the finite-dimensional block Killip--Simon theorem without using the matrix sum rule of \cite{DamanikKillipSimon2010,GamboaNagelRouault2019}.  The scheme is the step-by-step method of Killip and Simon \cite{KillipSimon2003}, applied to the sum rules of Case \cite{Case1975} (see also \cite[Chapter~3]{Simon2011}): coefficient stripping relates consecutive tails, the Taylor coefficients of the transfer factor in the Joukowski variable give the coefficient terms, its zeros and poles give the eigenvalue terms, and the semicircle weight combines the zeroth and second coefficients into the $P_2$ sum rule.  \Cref{sec:native-transfer-sub,sec:native-jensen} write this scheme for determinants of matrix Weyl functions.  The boundary limit is closed in \Cref{sec:native-boundary-sub} by an explicit computation of semicircle averages over Joukowski ellipses (\Cref{lem:native-ellipse-average}), which we have not found in the literature.  The result is the finite-fibre input for \Cref{sec:operator-KS}.

Let $J$ be a bounded block Jacobi operator on $\ell^2(\N_0;\Hh)$ as in \eqref{eq:Jacobi} with each $A_n$ boundedly invertible and each $B_n$ self-adjoint.  Define the gauge-invariant coefficient energy by
\begin{equation}\label{eq:operator-energy-general}
 \Energy(J)=\sum_{n\ge0}\tfrac12\Tr(B_n^2)
 +\sum_{n\ge1}\Tr G(A_nA_n^*)\ \in[0,\infty],
\end{equation}
where the trace is the extended positive trace.  By \Cref{rem:gauge} this is invariant under the unitary Jacobi gauge.  We will usually work in the type-$1$ gauge $A_n=A_n^*>0$, in which
\begin{equation}\label{eq:operator-energy}
 \Energy(J)=\sum_{n\ge0}\tfrac12\Tr(B_n^2)+\sum_{n\ge1}\Tr G(A_n^2).
\end{equation}
When $B_n\in\Stwo$, $\Tr(B_n^2)=\norm{B_n}_2^2$; otherwise this term is $+\infty$.

For every bounded self-adjoint $J$ define the nonnegative bound-state functional intrinsically by
\begin{equation}\label{eq:B-functional}
 \mathcal B(J):=\Tr\Phiout(J)\in[0,\infty],
\end{equation}
where $\Phiout$ is the continuous function \eqref{eq:outlier-cost}, extended by $0$ on $[-2,2]$.  If $J-J_0$ is compact, \eqref{eq:B-functional} is the sum of $\Phiout(E_j)$ over the eigenvalues outside $[-2,2]$, counted with Hilbert-space multiplicity.

\begin{lemma}[Finite energy needs no a priori ellipticity]\label{lem:energy-HS}
Assume only that every $A_n=A_n^*>0$ is boundedly invertible.  Then
\begin{equation}\label{eq:energy-HS-equivalence}
 \Energy(J)<\infty
 \quad\Longleftrightarrow\quad
 \sum_{n\ge1}\norm{A_n-\id}_2^2+\sum_{n\ge0}\norm{B_n}_2^2<\infty
 \quad\Longleftrightarrow\quad
 J-J_0\in\Stwo.
\end{equation}
Moreover, whenever these equivalent conditions hold, there exist constants
$0<a_-<a_+<\infty$ such that
\begin{equation}\label{eq:automatic-ellipticity}
 a_-\,\id\le A_n\le a_+\,\id\qquad\text{for every }n.
\end{equation}
Thus uniform ellipticity is a consequence, not a hypothesis, in the finite-energy class.
\end{lemma}

\begin{proof}
\emph{Energy controls the Hilbert--Schmidt norm.}  For $a>0$,
\[
 G(a^2)=a^2-1-2\log a=(a-1)^2+2(a-1-\log a)\ge(a-1)^2 .
\]
By functional calculus $G(A_n^2)\ge(A_n-\id)^2$.  So $\Energy(J)<\infty$ gives $\sum_n\norm{A_n-\id}_2^2<\infty$, and $\sum_n\norm{B_n}_2^2<\infty$ holds by definition of $\Energy$.

\emph{The converse, and ellipticity.}  Assume $\sum_n\norm{A_n-\id}_2^2+\sum_n\norm{B_n}_2^2<\infty$.  Then $\norm{A_n-\id}\le\norm{A_n-\id}_2\to0$, so $\frac12\id\le A_n\le\frac32\id$ for all large $n$.  Each of the finitely many remaining $A_n$ is bounded and boundedly invertible.  This gives constants $a_\pm$ as in \eqref{eq:automatic-ellipticity}.  Now $A_n^2-\id=(A_n-\id)(A_n+\id)$, so $\norm{A_n^2-\id}_2\le(a_++1)\norm{A_n-\id}_2$.  \Cref{lem:Gbounds}, applied on $[a_-^2,a_+^2]$, gives $\Tr G(A_n^2)\le C\norm{A_n-\id}_2^2$, which is summable.

\emph{The operator norm.}  $J-J_0$ is block tridiagonal with diagonal blocks $B_n$ and off-diagonal blocks $A_n-\id$, each of which appears twice.  Hence
\[
 \norm{J-J_0}_2^2
 =
 \sum_{n\ge0}\norm{B_n}_2^2
 +2\sum_{n\ge1}\norm{A_n-\id}_2^2 .
\]
\end{proof}

Although this section works at $\dim\Hh=p<\infty$, the functionals above and \Cref{lem:energy-HS} are stated, and proved, for arbitrary separable $\Hh$; they are used in that generality from \Cref{sec:operator-KS} onward.

Let
\begin{equation}\label{eq:m0-def}
 m_0(z)=\frac{-z+\sqrt{z^2-4}}{2}
\end{equation}
be the free Weyl function, with the branch chosen so that $m_0(z)\sim-z^{-1}$ at infinity.

\begin{proposition}[Exact Weyl coefficient stripping]\label{prop:Weyl-stripping}
In the type-$1$ gauge, the Weyl functions of consecutive tails obey
\begin{equation}\label{eq:Weyl-stripping}
 M_n(z)
 =
 -\Bigl[
 zI-B_n+A_{n+1}M_{n+1}(z)A_{n+1}
 \Bigr]^{-1},\qquad z\in\C\setminus\R.
\end{equation}
\end{proposition}

\begin{proof}
Write $\ell^2(\N_0;\Hh)=\Hh\oplus\ell^2(\N_0;\Hh)$, separating the zeroth block of $J^{\langle n\rangle}$ from the rest.  In this decomposition
\[
 J^{\langle n\rangle}-z
 =
 \begin{bmatrix}
 B_n-zI&A_{n+1}V_0^*\\
 V_0A_{n+1}&J^{\langle n+1\rangle}-z
 \end{bmatrix},
\]
where $V_0$ embeds $\Hh$ as the zeroth block of the tail.  For $z\notin\R$ both $J^{\langle n\rangle}-z$ and $J^{\langle n+1\rangle}-z$ are invertible.  The $(0,0)$ block of the inverse is therefore the inverse of the Schur complement
\[
 B_n-zI-A_{n+1}V_0^*(J^{\langle n+1\rangle}-z)^{-1}V_0A_{n+1}
 =B_n-zI-A_{n+1}M_{n+1}(z)A_{n+1}.
\]
Since the $(0,0)$ block of $(J^{\langle n\rangle}-z)^{-1}$ is $M_n(z)$, this is \eqref{eq:Weyl-stripping}.
\end{proof}

\subsection{Weyl transfer factors and the Joukowski variable}\label{sec:native-transfer-sub}

For $n\ge0$, let $J^{\langle n\rangle}$ be the Jacobi tail beginning with
\[
 B_n,A_{n+1},B_{n+1},A_{n+2},\ldots
\]
and let
\begin{equation}\label{eq:native-tail-Weyl}
 M_n(z)=V_0^*(J^{\langle n\rangle}-z)^{-1}V_0
 =\int_\R(x-z)^{-1}\,d\mu_n(x).
\end{equation}
Introduce
\begin{equation}\label{eq:native-joukowski}
 E(\zeta)=\zeta+\zeta^{-1},
 \qquad 0<|\zeta|<1.
\end{equation}
With the branch convention \eqref{eq:m0-def},
\[
 m_0(E(\zeta))=-\zeta.
\]
Define the normalized transfer factor
\begin{equation}\label{eq:native-Rn}
 R_n(\zeta):=m_0(E(\zeta))^{-1}M_n(E(\zeta))
 =-\zeta^{-1}M_n(E(\zeta)).
\end{equation}

\begin{proposition}[Transfer equation and second-order expansion]\label{prop:native-transfer}
On each of the upper and lower half-disks $R_n$ is analytic and invertible.  It extends through every real $\zeta\in(-1,1)\setminus\{0\}$ for which $E(\zeta)$ lies in the resolvent set of $J^{\langle n\rangle}$.  In the type-$1$ gauge,
\begin{equation}\label{eq:native-transfer}
 R_n(\zeta)^{-1}
 =
 I-\zeta B_n
 +\zeta^2\bigl[I-A_{n+1}R_{n+1}(\zeta)A_{n+1}\bigr].
\end{equation}
Moreover $R_n$ extends analytically to $\zeta=0$, with $R_n(0)=I$, and
\begin{equation}\label{eq:native-R-expansion}
 R_n(\zeta)
 =
 I+\zeta B_n
 +\zeta^2\bigl(B_n^2+A_{n+1}^2-I\bigr)
 +O(\zeta^3)
\end{equation}
in operator norm.
\end{proposition}

\begin{proof}
\emph{Invertibility.}  For $\Im\zeta\ne0$ we have $\Im E(\zeta)=\Im\zeta\,(1-|\zeta|^{-2})\ne0$, so $R_n$ is analytic there.  Moreover
\[
 \Im M_n(z)=\Im z\;V_0^*(J^{\langle n\rangle}-\bar z)^{-1}(J^{\langle n\rangle}-z)^{-1}V_0
\]
is positive definite or negative definite according to the sign of $\Im z$.  So $M_n(z)$ is invertible for $z\notin\R$, and $R_n(\zeta)$ is invertible for $\Im\zeta\ne0$.  At real $\zeta$, $E(\zeta)$ is real, and $R_n$ extends analytically wherever $E(\zeta)$ is in the resolvent set.

\emph{Behaviour at $\zeta=0$.}  For $|z|>\norm{J^{\langle n\rangle}}$ the Neumann series gives
\[
 -zM_n(z)=V_0^*\bigl(I-J^{\langle n\rangle}/z\bigr)^{-1}V_0=\sum_{k\ge0}z^{-k}\,V_0^*(J^{\langle n\rangle})^kV_0 .
\]
Since $\zeta\,E(\zeta)=1+\zeta^2$, we have $R_n(\zeta)=-\zeta^{-1}M_n(E(\zeta))=(1+\zeta^2)^{-1}\bigl[-E(\zeta)M_n(E(\zeta))\bigr]$.  As $\zeta\to0$, $E(\zeta)\to\infty$, so $R_n$ is analytic at $0$ and $R_n(0)=V_0^*V_0=I$.

\emph{The transfer equation.}  By \Cref{prop:Weyl-stripping},
$M_n(z)^{-1}=-\bigl[zI-B_n+A_{n+1}M_{n+1}(z)A_{n+1}\bigr]$.  Substitute $z=E(\zeta)=\zeta+\zeta^{-1}$ and $M_k(E(\zeta))=-\zeta R_k(\zeta)$:
\[
 -\zeta^{-1}R_n(\zeta)^{-1}=-\bigl[(\zeta+\zeta^{-1})I-B_n-\zeta A_{n+1}R_{n+1}(\zeta)A_{n+1}\bigr].
\]
Multiplying by $-\zeta$ gives \eqref{eq:native-transfer}.

\emph{The expansion.}  Write $R_n(\zeta)=I+\zeta X+\zeta^2Y+O(\zeta^3)$.  Then
\[
 R_n(\zeta)^{-1}=I-\zeta X+\zeta^2(X^2-Y)+O(\zeta^3).
\]
The right-hand side of \eqref{eq:native-transfer} is $I-\zeta B_n+\zeta^2(I-A_{n+1}^2)+O(\zeta^3)$, because $R_{n+1}(0)=I$.  Comparing coefficients gives $X=B_n$ and $X^2-Y=I-A_{n+1}^2$, that is, $Y=B_n^2+A_{n+1}^2-I$.
\end{proof}

\begin{proposition}[Exact density congruence]\label{prop:native-density-congruence}
Let $W_n$ and $W_{n+1}$ be the densities of the absolutely continuous parts of $\mu_n,\mu_{n+1}$ relative to $\SCm$.  Then for a.e. $x=2\cos\theta\in(-2,2)$,
\begin{equation}\label{eq:native-density-congruence}
 W_n(x)
 =
 C_n(e^{i\theta})^*
 W_{n+1}(x)
 C_n(e^{i\theta}),
 \qquad
 C_n(\zeta):=A_{n+1}R_n(\zeta).
\end{equation}
\end{proposition}

\begin{proof}
We use boundary values from the lower half-plane.  For $\theta\in(0,\pi)$ and $0<r<1$, $\Im E(re^{i\theta})=(r-r^{-1})\sin\theta<0$, and $E(re^{i\theta})\to x=2\cos\theta$ as $r\uparrow1$.  Hence, where the boundary values exist,
\[
 M_k(x-i0)=-e^{i\theta}R_k(e^{i\theta}),\qquad k=n,n+1 .
\]
The matrix Herglotz functions $M_n$ and $M_{n+1}$ have nontangential boundary values a.e.  At those points $\Im M_k(x-i0)=-\pi\wsc(x)W_k(x)$.

Take imaginary parts in $-M_n^{-1}=xI-B_n+A_{n+1}M_{n+1}A_{n+1}$ at $x-i0$.  For invertible $M$,
\[
 \Im(-M^{-1})=\frac{M^{-*}-M^{-1}}{2i}=M^{-*}(\Im M)M^{-1},
\]
so
\[
 M_n^{-*}\,(\Im M_n)\,M_n^{-1}=A_{n+1}\,(\Im M_{n+1})\,A_{n+1}.
\]
Insert $M_n^{-1}=-e^{-i\theta}R_n(e^{i\theta})^{-1}$ and the formula for $\Im M_k$.  The factors $|e^{-i\theta}|^2=1$ and $-\pi\wsc(x)$ cancel, and
\[
 R_n(e^{i\theta})^{-*}\,W_n(x)\,R_n(e^{i\theta})^{-1}=A_{n+1}W_{n+1}(x)A_{n+1}.
\]
This is \eqref{eq:native-density-congruence}.
\end{proof}

\subsection{The divisor and the semicircle-weighted Jensen formula}\label{sec:native-jensen}

Assume for the rest of this subsection that $\dim\Hh=p<\infty$ and put
\begin{equation}\label{eq:native-gn}
 g_n(\zeta)=\det R_n(\zeta),
 \qquad g_n(0)=1.
\end{equation}

\begin{lemma}[Divisor formula for consecutive tails]\label{lem:native-divisor}
Assume $\mathcal B(J^{\langle n\rangle})<\infty$.  Then $g_n$ is meromorphic on $\mathbb D$, with possible zeros and poles only on $(-1,1)\setminus\{0\}$ and with accumulation possible only at $\pm1$.  If $E\in\R\setminus[-2,2]$ is an isolated eigenvalue and $\zeta_E\in(-1,1)\setminus\{0\}$ is determined by
\[
 E=\zeta_E+\zeta_E^{-1},
\]
then
\begin{equation}\label{eq:native-divisor-order}
 \operatorname{ord}_{\zeta_E}g_n
 =
 m_{n+1}(E)-m_n(E),
\end{equation}
where $m_k(E)$ is the multiplicity of $E$ for $J^{\langle k\rangle}$.
\end{lemma}

\begin{proof}
\emph{Step 1: the spectrum outside $[-2,2]$.}  For $\delta>0$, $\Phiout\ge c_\delta>0$ on $\{|x|\ge2+\delta\}$.  Since $\Tr\Phiout(J^{\langle n\rangle})<\infty$, the spectral projection of $J^{\langle n\rangle}$ for this set has finite rank.  So the spectrum outside $[-2,2]$ consists of eigenvalues of finite multiplicity, accumulating only at $\pm2$.  Since $p<\infty$, $J^{\langle n\rangle}-\bigl(B_n\oplus J^{\langle n+1\rangle}\bigr)$ has finite rank.  By Weyl's theorem $J^{\langle n+1\rangle}$ has the same essential spectrum, and the same description applies to it.

\emph{Step 2: where the divisor can be.}  Off the real axis $M_n$ is analytic and invertible (proof of \Cref{prop:native-transfer}), so $\det M_n$ has no zeros or poles there.  At real points outside $[-2,2]$ that are not eigenvalues of $J^{\langle n\rangle}$ or $J^{\langle n+1\rangle}$, both $M_n$ and $M_n^{-1}=-[zI-B_n+A_{n+1}M_{n+1}A_{n+1}]$ are analytic, so $\det M_n$ is analytic and nonzero.  Since $g_n(\zeta)=(-\zeta)^{-p}\det M_n(E(\zeta))$ and $E$ maps $(-1,1)\setminus\{0\}$ onto $\R\setminus[-2,2]$, the divisor of $g_n$ lies on $(-1,1)\setminus\{0\}$ and accumulates only at $\pm1$.

\emph{Step 3: a trace formula.}  Write $\mathcal R_k(z)=(J^{\langle k\rangle}-z)^{-1}$.  We show
\begin{equation}\label{eq:native-logdet-resolvent}
 \frac{d}{dz}\log\det M_n(z)
 =
 \Tr\bigl[\mathcal R_n(z)-\bigl(0\oplus\mathcal R_{n+1}(z)\bigr)\bigr],
\end{equation}
where $0\oplus\mathcal R_{n+1}$ refers to the decomposition of the proof of \Cref{prop:Weyl-stripping}.  The operator on the right has finite rank, as we now see.  Put $b=A_{n+1}V_0^*$ and $S=M_n^{-1}$.  By the block inverse formula,
\[
 \mathcal R_n=\begin{bmatrix}M_n&-M_nb\,\mathcal R_{n+1}\\-\mathcal R_{n+1}b^*M_n&\mathcal R_{n+1}+\mathcal R_{n+1}b^*M_nb\,\mathcal R_{n+1}\end{bmatrix}.
\]
So the right-hand side of \eqref{eq:native-logdet-resolvent} is
\begin{align*}
 \tr M_n+\Tr\bigl(\mathcal R_{n+1}b^*M_nb\,\mathcal R_{n+1}\bigr)
 &=\tr M_n+\tr\bigl(M_nA_{n+1}V_0^*\mathcal R_{n+1}^2V_0A_{n+1}\bigr)\\
 &=\tr M_n+\tr\bigl(M_nA_{n+1}M_{n+1}'A_{n+1}\bigr),
\end{align*}
using cyclicity and $M_{n+1}'=V_0^*\mathcal R_{n+1}^2V_0$.  On the other hand, $S=B_n-zI-A_{n+1}M_{n+1}A_{n+1}$ gives $S'=-I-A_{n+1}M_{n+1}'A_{n+1}$, and
\[
 \frac{d}{dz}\log\det M_n=-\frac{d}{dz}\log\det S=-\tr(S^{-1}S')=\tr M_n+\tr\bigl(M_nA_{n+1}M_{n+1}'A_{n+1}\bigr).
\]
This proves \eqref{eq:native-logdet-resolvent}.

\emph{Step 4: residues.}  Let $E\in\R\setminus[-2,2]$ be an eigenvalue of $J^{\langle n\rangle}$ or $J^{\langle n+1\rangle}$, and let $\gamma$ be a small positively oriented circle around $E$ enclosing no other point of either spectrum.  The left-hand side of \eqref{eq:native-logdet-resolvent} integrates to $2\pi i\operatorname{ord}_E\det M_n$.  Since $\operatorname*{Res}_{z=E}(T-z)^{-1}=-P_E(T)$ for self-adjoint $T$, the right-hand side integrates to $2\pi i\bigl(m_{n+1}(E)-m_n(E)\bigr)$.  Thus $\operatorname{ord}_E\det M_n=m_{n+1}(E)-m_n(E)$.  Finally, $E'(\zeta_E)=1-\zeta_E^{-2}\ne0$, so $E$ is locally biholomorphic at $\zeta_E$, and $(-\zeta)^{-p}$ has neither zero nor pole at $\zeta_E\ne0$.  Hence $g_n$ has the same order at $\zeta_E$, which is \eqref{eq:native-divisor-order}.
\end{proof}

For $0<|a|<1$ define
\begin{equation}\label{eq:native-Psi}
 \Psi(a)
 =
 \frac12(a^{-2}-a^2)+2\log|a|.
\end{equation}

\begin{lemma}[Blaschke weight]\label{lem:native-Psi}
If $E=a+a^{-1}$, $0<|a|<1$, then
\[
 \Psi(a)=\Phiout(E).
\]
Moreover $\Psi\ge0$ and, for fixed $a$, $r\mapsto\Psi(a/r)$ increases to $\Psi(a)$ as $r\uparrow1$ through $r>|a|$.
\end{lemma}

\begin{proof}
Put $\gamma=a^{-1}$ in \eqref{eq:outlier-beta}:
\[
 \Phiout(E)=\frac12(\gamma^2-\gamma^{-2})-2\log|\gamma|=\frac12(a^{-2}-a^2)+2\log|a|=\Psi(a).
\]
$\Psi$ is even.  For $t\in(0,1)$,
\[
 \Psi'(t)=-t^{-3}-t+2t^{-1}=-t^{-3}(1-t^2)^2\le0,
\]
so $\Psi$ decreases on $(0,1)$ to $\Psi(1)=0$.  Hence $\Psi\ge0$.  As $r\uparrow1$, $|a/r|$ decreases to $|a|$, so $\Psi(a/r)$ increases to $\Psi(a)$.
\end{proof}

\begin{lemma}[Semicircle-weighted Jensen formula]\label{lem:native-weighted-jensen}
Let $g$ be meromorphic in a neighborhood of $\overline{\mathbb D}$, real-symmetric, with $g(0)=1$ and no zeros or poles on $\partial\mathbb D$, and assume every zero $\alpha_j$ and pole $\beta_k$ in $\mathbb D$ is real and nonzero.  Then
\begin{equation}\label{eq:native-weighted-jensen}
\begin{aligned}
 &-2\int_{-2}^{2}
 \log\bigl|g(e^{i\theta(x)})\bigr|\,d\SCm(x)
 +\sum_k\Psi(\beta_k)-\sum_j\Psi(\alpha_j)
 \\
 &\qquad=
 [\zeta^2]\log g(\zeta),
\end{aligned}
\end{equation}
where $x=2\cos\theta(x)$ and zeros and poles are counted with multiplicity.
\end{lemma}

\begin{proof}
\emph{Step 1: the weight.}  Under $x=2\cos\theta$,
\[
 d\SCm(x)=\frac2\pi\sin^2\theta\,d\theta=\frac1\pi(1-\cos2\theta)\,d\theta,\qquad\theta\in(0,\pi).
\]
If $u(\theta)=\sum_ka_k\cos k\theta$ is even, then $\int_{-2}^2u\,d\SCm=a_0-\frac12a_2$: the weight sees only the Fourier modes $0$ and $2$.

\emph{Step 2: the zero-free case.}  Suppose $h$ is analytic and zero-free near $\overline{\mathbb D}$ and real-symmetric.  Then $\log h(\zeta)=\sum_{k\ge0}c_k\zeta^k$ with real $c_k$, and $\log|h(e^{i\theta})|=\sum_kc_k\cos k\theta$.  By Step 1,
\begin{equation}\label{eq:jensen-zero-free}
 -2\int_{-2}^2\log|h(e^{i\theta(x)})|\,d\SCm(x)=c_2-2c_0 .
\end{equation}

\emph{Step 3: one Blaschke factor.}  For real $a\in(-1,1)\setminus\{0\}$ let
\[
 B_a(\zeta)=\operatorname{sgn}(a)\frac{a-\zeta}{1-a\zeta}.
\]
Then $|B_a|=1$ on $\partial\mathbb D$.  Expanding $\log B_a=\log|a|+\log(1-\zeta/a)-\log(1-a\zeta)$ gives
\[
 [\zeta^0]\log B_a=\log|a|,\qquad [\zeta^2]\log B_a=\frac12(a^2-a^{-2}).
\]

\emph{Step 4: the general case.}  Put $h=g\prod_kB_{\beta_k}\big/\prod_jB_{\alpha_j}$.  Then $h$ is zero-free near $\overline{\mathbb D}$, real-symmetric, and $|h|=|g|$ on $\partial\mathbb D$.  By Step 3 and $g(0)=1$,
\[
 c_0=\sum_k\log|\beta_k|-\sum_j\log|\alpha_j|,
 \qquad
 c_2=[\zeta^2]\log g+\sum_k\tfrac12(\beta_k^2-\beta_k^{-2})-\sum_j\tfrac12(\alpha_j^2-\alpha_j^{-2}).
\]
Insert these into \eqref{eq:jensen-zero-free}.  Each pole contributes $\frac12(\beta^2-\beta^{-2})-2\log|\beta|=-\Psi(\beta)$, and each zero contributes $+\Psi(\alpha)$.  Since $|h|=|g|$ on the circle, this gives
\[
 -2\int\log|g|\,d\SCm=[\zeta^2]\log g-\sum_k\Psi(\beta_k)+\sum_j\Psi(\alpha_j),
\]
which is \eqref{eq:native-weighted-jensen}.
\end{proof}

\begin{theorem}[Exact one-step identity at radius $r$]\label{thm:native-radius}
Assume $\dim\Hh=p<\infty$ and $\mathcal B(J^{\langle n\rangle})<\infty$.  For all but countably many $r\in(0,1)$,
\begin{equation}\label{eq:native-radius}
\begin{aligned}
 &-2\int_{-2}^{2}
 \log\bigl|g_n(re^{i\theta(x)})\bigr|\,d\SCm(x)
 \\
 &\quad
 +\sum_{|\beta_k|<r}\Psi(\beta_k/r)
 -\sum_{|\alpha_j|<r}\Psi(\alpha_j/r)
 \\
 &=
 r^2\left[
 \frac12\tr(B_n^2)+\tr(A_{n+1}^2-I)
 \right].
\end{aligned}
\end{equation}
\end{theorem}

\begin{proof}
By \Cref{lem:native-divisor} the zeros and poles of $g_n$ are real and accumulate only at $\pm1$.  So only finitely many lie in $|\zeta|\le r$ for each $r<1$, and all but countably many $r$ have none on $|\zeta|=r$.  Fix such an $r$ and put $g^{(r)}(\zeta)=g_n(r\zeta)$.  This function is meromorphic on $|\zeta|<1/r$, real-symmetric because $R_n(\bar\zeta)=R_n(\zeta)^*$, and $g^{(r)}(0)=1$.  Its zeros and poles in $\mathbb D$ are $\alpha_j/r$ and $\beta_k/r$.  \Cref{lem:native-weighted-jensen} applies, and $[\zeta^2]\log g^{(r)}=r^2[\zeta^2]\log g_n$.

It remains to compute $[\zeta^2]\log g_n$.  By \eqref{eq:native-R-expansion},
\[
 \log R_n(\zeta)
 =\zeta B_n+\zeta^2\Bigl(B_n^2+A_{n+1}^2-I-\frac12B_n^2\Bigr)+O(\zeta^3)
 =\zeta B_n+\zeta^2\Bigl(\frac12B_n^2+A_{n+1}^2-I\Bigr)+O(\zeta^3).
\]
Since $\log\det R_n=\tr\log R_n$ near $\zeta=0$,
\[
 [\zeta^2]\log g_n=\frac12\tr(B_n^2)+\tr(A_{n+1}^2-I).
\]
\end{proof}

\subsection{The boundary limit by explicit semicircle averages}\label{sec:native-boundary-sub}

The passage $r\uparrow1$ is the only genuinely analytic step.  We close it by an explicit calculation.  The determinant $\det[-zM_n(z)]$ has a logarithm with bounded phase and compactly supported Cauchy density; the semicircle average of the Cauchy kernel over the Joukowski ellipses $E(re^{i\theta})$ can then be evaluated exactly.

\begin{lemma}[Argument bound]\label{lem:native-argument-bound}
Let $M=X+iY$ on $\C^p$, with $X=X^*$ and $Y=Y^*>0$.  Then $M$ is invertible and
\[
 \det M=\det Y\prod_{j=1}^p(\lambda_j+i),
\]
where $\lambda_1,\ldots,\lambda_p$ are the eigenvalues of $H=Y^{-1/2}XY^{-1/2}$.  The quantity
\[
 \sum_{j=1}^p\Im\Log(\lambda_j+i)
\]
is a continuous single-valued branch of $\arg\det M$ and belongs to $(0,p\pi)$.
\end{lemma}
\begin{proof}
Since $M=Y^{1/2}(H+iI)Y^{1/2}$, the determinant factorization is immediate.  Each $\lambda_j$ is real and $\Im\Log(\lambda_j+i)\in(0,\pi)$.  Their sum is symmetric in the eigenvalues and hence continuous in $M$; exponentiating gives the phase of $\det M$.
\end{proof}

\begin{lemma}[Normalized Weyl determinant]\label{lem:native-normalized-weyl-det}
Assume $\dim\Hh=p<\infty$.  Define
\begin{equation}\label{eq:native-Dn}
 D_n(z):=\det[-zM_n(z)],\qquad z\in\C\setminus\R.
\end{equation}
Then:
\begin{enumerate}[label=\textup{(\roman*)}]
\item $D_n$ is analytic and zero-free on $\C_\pm$, $D_n(\bar z)=\overline{D_n(z)}$, and $D_n(z)\to1$ as $|z|\to\infty$ nontangentially;
\item the branch $\widetilde F_n=\log D_n$ on $\C_+$ normalized by $\widetilde F_n(iy)\to0$ satisfies $|\Im\widetilde F_n|<p\pi$ and
\begin{equation}\label{eq:native-phase-rep}
 \widetilde F_n(z)=\int_\R\frac{\xi_n(t)}{t-z}\,dt,
 \qquad \xi_n\in L^\infty(\R),\quad |\xi_n|\le p,
\end{equation}
where $\xi_n$ is real and supported in the convex hull of $\sigma(J^{\langle n\rangle})\cup\{0\}$;
\item on the disk,
\begin{equation}\label{eq:native-g-D}
 g_n(\zeta)=(1+\zeta^2)^{-p}D_n(E(\zeta)).
\end{equation}
\end{enumerate}
\end{lemma}
\begin{proof}
\emph{Step 1: basic properties.}  We have $-zM_n(z)=V_0^*(I-J^{\langle n\rangle}/z)^{-1}V_0$.  This is analytic on $\C\setminus\sigma(J^{\langle n\rangle})$ and tends to $I$ uniformly as $|z|\to\infty$.  So $D_n$ is analytic on $\C\setminus\sigma(J^{\langle n\rangle})$ and $D_n(z)\to1$ uniformly as $|z|\to\infty$.  For $z\in\C_+$, $\Im M_n(z)>0$ (proof of \Cref{prop:native-transfer}), so $M_n(z)$ is invertible by \Cref{lem:native-argument-bound} and $D_n(z)\ne0$.  The symmetry follows from $M_n(\bar z)=M_n(z)^*$.

\emph{Step 2: the normalized logarithm and its phase.}  On $\C_+$ consider
\[
 F(z):=p\Log(-z)+\log|\det M_n(z)|+i\arg\det M_n(z),
\]
with the continuous branch of $\arg\det M_n$ from \Cref{lem:native-argument-bound}.  This is a continuous logarithm of $D_n$, hence analytic.  As $y\to\infty$, $M_n(iy)=iy^{-1}I+O(y^{-2})$, so $\log|\det M_n(iy)|=-p\log y+o(1)$ and $\arg\det M_n(iy)\to p\pi/2$; also $p\Log(-iy)=p\log y-ip\pi/2$.  Hence $F(iy)\to0$, and $F=\widetilde F_n$.  Since $\operatorname{Arg}(-z)\in(-\pi,0)$ on $\C_+$ and $\arg\det M_n\in(0,p\pi)$,
\[
 |\Im\widetilde F_n|<p\pi .
\]

\emph{Step 3: the phase vanishes outside $[t_-,t_+]$.}  Put $t_+:=\max\bigl(\sup\sigma(J^{\langle n\rangle}),0\bigr)$ and $t_-:=\min\bigl(\inf\sigma(J^{\langle n\rangle}),0\bigr)$.  For real $t>t_+$, the operator $I-J^{\langle n\rangle}/t$ is positive definite, so $-tM_n(t)>0$ and $D_n(t)>0$.  The same holds for $t<t_-$.  Consider the slit plane $\Omega_+=\C\setminus(-\infty,t_+]$.  It is simply connected, and $D_n$ is analytic and zero-free there.  Let $L$ be the logarithm of $D_n$ on $\Omega_+$ that is real at one point of $(t_+,\infty)$.  By real symmetry, $\overline{L(\bar z)}$ is also such a logarithm, so it equals $L$, and $L$ is real on all of $(t_+,\infty)$.  Since $D_n\to1$ at infinity, $L$ tends to an integer multiple of $2\pi i$ at infinity, and this multiple is $0$ because $L$ is real on $(t_+,\infty)$.  On $\C_+$, $L$ and $\widetilde F_n$ are logarithms of the same function and both tend to $0$ along $iy$, so they coincide.  Hence $\Im\widetilde F_n(t+i0)=\Im L(t)=0$ for $t>t_+$.  The slit plane $\C\setminus[t_-,\infty)$ gives the same conclusion for $t<t_-$.

\emph{Step 4: the Cauchy representation.}  Define $\xi_n(t):=\pi^{-1}\Im\widetilde F_n(t+i0)$.  The function $\Im\widetilde F_n$ is bounded and harmonic on $\C_+$, so it is the Poisson integral of its boundary values \cite{DurenHp}, which exist a.e.  By Steps 2 and 3, $|\xi_n|\le p$ and $\xi_n$ vanishes outside $[t_-,t_+]$.  Let $C(z)=\int\xi_n(t)(t-z)^{-1}\,dt$.  Then
\[
 \Im C(x+iy)=\int\xi_n(t)\frac{y}{(t-x)^2+y^2}\,dt=\Im\widetilde F_n(x+iy),
\]
so $\widetilde F_n-C$ is analytic with zero imaginary part, hence a real constant.  Both $\widetilde F_n(iy)$ and $C(iy)$ tend to $0$ (the latter because $|C(iy)|\le y^{-1}\norm{\xi_n}_1$), so the constant is $0$.  This is \eqref{eq:native-phase-rep}.  Since $\xi_n$ is real, the same formula defines the reflected function $\overline{\widetilde F_n(\bar z)}$ on $\C_-$, and $\Re\widetilde F_n=\log|D_n|$ on $\C_+\cup\C_-$.

\emph{Step 5: relation with $g_n$.}  We have
\[
 g_n(\zeta)=(-\zeta)^{-p}\det M_n(E(\zeta)),\qquad
 D_n(E(\zeta))=(-E(\zeta))^p\det M_n(E(\zeta)),
\]
and $\zeta E(\zeta)=1+\zeta^2$.  This gives \eqref{eq:native-g-D}.
\end{proof}

For real $t$ let $s=s(t)$ be the Joukowski preimage $t=s+s^{-1}$ chosen with $|s|\le1$; on the band $|s|=1$.

\begin{lemma}[Semicircle averages of the Cauchy kernel]\label{lem:native-ellipse-average}
For $0<r<1$ define
\[
 \Phi_r(t)
 :=\int_{-2}^2\Re\frac{1}{t-E(re^{i\theta(x)})}\,d\SCm(x).
\]
Then
\begin{equation}\label{eq:native-Phi-r}
 \Phi_r(t)=
 \begin{cases}
 \displaystyle \frac{r^2t}{2},& |s(t)|\ge r,\\[1.2ex]
 \displaystyle s-\frac{s^3(1-r^2)^2}{2r^2(1-s^2)},& |s(t)|<r.
 \end{cases}
\end{equation}
If
\[
 \Phi_1(t)=
 \begin{cases}t/2,& |t|\le2,\\ s(t),& |t|>2,
 \end{cases}
\]
then for every $R<\infty$,
\begin{equation}\label{eq:native-Phi-uniform}
 \sup_{|t|\le R}|\Phi_r(t)-\Phi_1(t)|\le C_R(1-r^2)\longrightarrow0.
\end{equation}
Moreover $\Phi_1(t)=-\Re m_0(t-i0)$ and
\[
 \int_{-2}^2\Re\frac{1}{t-(x-i\varepsilon)}\,d\SCm(x)
 =-\Re m_0(t-i\varepsilon)\longrightarrow\Phi_1(t)
\]
uniformly on compact sets.
\end{lemma}
\begin{proof}
\emph{Step 1: reduction to Fourier coefficients.}  Put $w=re^{i\theta}$ and $k(\theta)=(t-E(re^{i\theta}))^{-1}$.  For real $t$, $k(-\theta)=\overline{k(\theta)}$, so $\Re k$ is even in $\theta$.  By Step 1 of the proof of \Cref{lem:native-weighted-jensen},
\[
 \Phi_r(t)=\Re\bigl[c_0-\tfrac12(c_2+c_{-2})\bigr],
\]
where $c_m$ are the Fourier coefficients of $k$, that is, $k(\theta)=\sum_mc_me^{im\theta}$.

\emph{Step 2: partial fractions.}  Write $t=E(s)$.  From $E(s)-E(w)=(s-w)(sw-1)/(sw)$,
\begin{equation}\label{eq:native-partial-fraction}
 \frac1{t-E(w)}
 =\frac{s^2}{s^2-1}\cdot\frac1{s-w}
 +\frac1{s^2-1}\cdot\frac1{w-1/s}.
\end{equation}
In both cases below $|sw|<1$, so the second fraction expands in nonnegative powers of $w$:
\[
 \frac1{w-1/s}=-\frac{s}{1-sw}=-s\sum_{j\ge0}s^jw^j .
\]
It contributes $-s/(s^2-1)$ to $c_0$, $-s^3r^2/(s^2-1)$ to $c_2$, and nothing to $c_{-2}$.

\emph{Step 3: the case $|s|\ge r$.}  Then $|w|<|s|$ or $|w|=r=|s|$ with $s$ real; in the first case $\frac1{s-w}=\sum_{j\ge0}w^js^{-j-1}$, and the second case follows by continuity in $r$.  The first fraction contributes $s/(s^2-1)$ to $c_0$, $r^2/(s(s^2-1))$ to $c_2$, and nothing to $c_{-2}$.  Adding Step 2,
\[
 c_0=0,\qquad c_2=\frac{r^2(1-s^4)}{s(s^2-1)}=-\frac{r^2(1+s^2)}{s},\qquad c_{-2}=0 .
\]
So $\Phi_r(t)=-\frac12\Re c_2=\frac{r^2}2\Re\bigl(s+s^{-1}\bigr)=\frac{r^2t}2$.

\emph{Step 4: the case $|s|<r$.}  Now $s$ is real and $|s|<|w|$, so $\frac1{s-w}=-\sum_{j\ge0}s^jw^{-j-1}$, which has only negative frequencies.  The first fraction contributes $-s^3r^{-2}/(s^2-1)$ to $c_{-2}$ and nothing to $c_0$ or $c_2$.  Adding Step 2,
\[
 c_0=\frac{s}{1-s^2},\qquad
 c_2=\frac{s^3r^2}{1-s^2},\qquad
 c_{-2}=\frac{s^3}{r^2(1-s^2)} .
\]
Hence, with $\frac12(r^2+r^{-2})=1+\frac{(1-r^2)^2}{2r^2}$,
\[
 \Phi_r(t)=\frac{s-\frac12s^3(r^2+r^{-2})}{1-s^2}
 =\frac{s-s^3}{1-s^2}-\frac{s^3(1-r^2)^2}{2r^2(1-s^2)}
 =s-\frac{s^3(1-r^2)^2}{2r^2(1-s^2)} .
\]
At $|s|=r$ both formulas give $\frac12(1+r^2)s$, so they agree.

\emph{Step 5: the uniform estimate.}  Let $r^2\ge\frac12$.  We bound $|\Phi_r-\Phi_1|$ in three regions.
\begin{itemize}[leftmargin=1.5em]
\item On the band $|t|\le2$: $|\frac{r^2t}2-\frac t2|=\frac{(1-r^2)|t|}2\le1-r^2$.
\item On the collar $r\le|s|<1$ ($s$ real): $\frac{r^2t}2-s=s\bigl[\frac{r^2}2(1+s^{-2})-1\bigr]$.  As $s^2$ runs from $r^2$ to $1$, the bracket runs monotonically from $-\frac{1-r^2}2$ to $r^2-1$.  So the difference is at most $1-r^2$.
\item On $|s|<r$: since $1-s^2>1-r^2$, the correction is at most $\frac{(1-r^2)^2}{2r^2(1-r^2)}=\frac{1-r^2}{2r^2}\le1-r^2$.
\end{itemize}
So \eqref{eq:native-Phi-uniform} holds with $C_R=1$ once $r^2\ge\frac12$.

\emph{Step 6: vertical averages.}  The free Weyl function is the Cauchy transform of the semicircle law, $m_0(z)=\int_{-2}^2(x-z)^{-1}\,d\SCm(x)$.  Hence
\[
 \int_{-2}^2\frac{d\SCm(x)}{t-(x-i\varepsilon)}=-m_0(t+i\varepsilon),
\]
whose real part is $-\Re m_0(t-i\varepsilon)$ by real symmetry.  The closed form \eqref{eq:m0-def} shows that $m_0$ extends continuously to the closed lower half-plane, so the convergence is uniform on compact sets.  The limit is $-\Re m_0(t-i0)$.  On the band, $m_0(t-i0)=-e^{i\theta}$ with $t=2\cos\theta$, so $-\Re m_0=\cos\theta=t/2$.  Off the band, $m_0(t)=-s(t)$ is real.  In both cases the limit is $\Phi_1(t)$.
\end{proof}

\begin{theorem}[Automatic boundary limit for the Weyl determinant]\label{thm:native-boundary}
Assume $\dim\Hh=p<\infty$.  For every $n\ge0$,
\begin{equation}\label{eq:native-boundary}
 \lim_{r\uparrow1}\int_{-2}^2\log|g_n(re^{i\theta(x)})|\,d\SCm(x)
 =\int_{-2}^2\log|g_n^*(x)|\,d\SCm(x).
\end{equation}
Moreover $\log|g_n^*|\in L^2(d\SCm)$.
\end{theorem}
\begin{proof}
We compare two ways of approaching the band: along the curves $r\mapsto E(re^{i\theta})$ and vertically from below.  \Cref{lem:native-ellipse-average} computes both limits explicitly, and they agree.  Let $K=[t_-,t_+]$ be the support interval of $\xi_n$ from \Cref{lem:native-normalized-weyl-det}, and write $x=2\cos\theta$ with $\theta\in(0,\pi)$.

\emph{Step 1: splitting.}  For $\theta\in(0,\pi)$ the point $E(re^{i\theta})$ lies in $\C_-$, where $\log|D_n|=\Re\widetilde F_n$.  So \eqref{eq:native-g-D} gives
\begin{equation}\label{eq:native-boundary-split}
 \int\log|g_n(re^{i\theta})|\,d\SCm
 =-p\int\log|1+r^2e^{2i\theta}|\,d\SCm
 +\int\Re\widetilde F_n(E(re^{i\theta}))\,d\SCm.
\end{equation}

\emph{Step 2: the elementary factor.}  $\log|1+r^2e^{2i\theta}|=\sum_{k\ge1}(-1)^{k+1}k^{-1}r^{2k}\cos2k\theta$.  The weight keeps only the term $k=1$ (Step 1 of the proof of \Cref{lem:native-weighted-jensen}), so
\[
 \int\log|1+r^2e^{2i\theta}|\,d\SCm=-\frac{r^2}{2}\qquad(0<r\le1).
\]
At $r=1$ the integrand is $\log(2|\cos\theta|)$.  Its Fourier series converges in $L^2$, so the same computation gives the same value.

\emph{Step 3: the radial limit of the Cauchy term.}  Insert \eqref{eq:native-phase-rep}.  For $r<1$ we may interchange the integrals: $|t-E(re^{i\theta})|\ge|\Im E(re^{i\theta})|=(r^{-1}-r)\sin\theta$, so the double integral of $|\xi_n(t)|\,|t-E(re^{i\theta})|^{-1}$ against $dt\,d\SCm$ is at most $p|K|\,(r^{-1}-r)^{-1}\int\sin^{-1}\theta\,\frac2\pi\sin^2\theta\,d\theta<\infty$.  Hence
\[
 \int\Re\widetilde F_n(E(re^{i\theta}))\,d\SCm=\int_K\xi_n(t)\,\Phi_r(t)\,dt
 \xrightarrow[r\uparrow1]{}\int_K\xi_n(t)\,\Phi_1(t)\,dt,
\]
by \eqref{eq:native-Phi-uniform} and $\xi_n\in L^1(K)$.  With Step 2,
\begin{equation}\label{eq:native-radial-limit}
 \lim_{r\uparrow1}\int\log|g_n(re^{i\theta})|\,d\SCm=\frac p2+\int_K\xi_n\Phi_1\,dt .
\end{equation}

\emph{Step 4: the vertical limit of the Cauchy term.}  The same interchange, with the last part of \Cref{lem:native-ellipse-average}, gives
\[
 \int_{-2}^2\Re\widetilde F_n(x-i\varepsilon)\,d\SCm(x)
 =\int_K\xi_n(t)\bigl[-\Re m_0(t-i\varepsilon)\bigr]dt
 \xrightarrow[\varepsilon\downarrow0]{}\int_K\xi_n\Phi_1\,dt .
\]

\emph{Step 5: boundary values.}  By \eqref{eq:native-phase-rep}, $\Re\widetilde F_n(x-i\varepsilon)=-(\xi_n*q_\varepsilon)(x)$ with $q_\varepsilon(u)=u/(u^2+\varepsilon^2)$.  The Fourier transform of $q_\varepsilon$ is $-i\pi\operatorname{sgn}(\omega)e^{-\varepsilon|\omega|}$, which is bounded by $\pi$.  By Plancherel,
\begin{equation}\label{eq:native-plancherel}
 \sup_{\varepsilon>0}\norm{\Re\widetilde F_n(\cdot-i\varepsilon)}_{L^2(\R)}\le\pi\norm{\xi_n}_{L^2}<\infty .
\end{equation}
The matrix Herglotz function $M_n$ has finite nontangential boundary values for a.e.\ $x$, so $D_n(x-i0)$ exists a.e.  By Fatou's lemma and \eqref{eq:native-plancherel}, $\liminf_{\varepsilon\downarrow0}|\Re\widetilde F_n(x-i\varepsilon)|<\infty$ for a.e.\ $x$.  Since $\Re\widetilde F_n=\log|D_n|$, this excludes $D_n(x-i0)=0$, except on a null set.  So, for a.e.\ $x$,
\[
 \Re\widetilde F_n(x-i\varepsilon)\to\log|D_n(x-i0)|,
 \qquad
 \norm{\log|D_n(\cdot-i0)|}_{L^2(\R)}\le\pi\norm{\xi_n}_{L^2}.
\]
Since $d\SCm\le\pi^{-1}dx$, the family $\{\Re\widetilde F_n(\cdot-i\varepsilon)\}$ is bounded in $L^2(d\SCm)$, hence uniformly integrable for the probability measure $\SCm$.  Vitali's theorem and Step 4 give
\begin{equation}\label{eq:native-vertical-limit}
 \int_{-2}^2\log|D_n(x-i0)|\,d\SCm(x)=\int_K\xi_n\Phi_1\,dt .
\end{equation}

\emph{Step 6: assembly.}  For fixed $\theta\in(0,\pi)$ the curve $r\mapsto E(re^{i\theta})$ approaches $x$ from below, and
\[
 \frac{|\Re E(re^{i\theta})-x|}{|\Im E(re^{i\theta})|}=\frac{(1-r)|\cot\theta|}{1+r}\to0,
\]
so the approach is nontangential.  Therefore $g_n^*(x):=\lim_{r\uparrow1}g_n(re^{i\theta})$ exists for a.e.\ $x$, and \eqref{eq:native-g-D} gives
\[
 \log|g_n^*(x)|=-p\log(2|\cos\theta|)+\log|D_n(x-i0)| .
\]
Integrate against $\SCm$, using Step 2 at $r=1$ and \eqref{eq:native-vertical-limit}:
\[
 \int\log|g_n^*|\,d\SCm=\frac p2+\int_K\xi_n\Phi_1\,dt .
\]
By \eqref{eq:native-radial-limit} this is the radial limit, which proves \eqref{eq:native-boundary}.  Both terms of $\log|g_n^*|$ lie in $L^2(d\SCm)$, the first because $\log^2|\cos\theta|$ is integrable and the second by Step 5.
\end{proof}

\begin{remark}[Why the semicircle weight is structurally singled out]
Under $x=2\cos\theta$ the Killip--Simon weight retains only Fourier modes $0$ and $\pm2$; in the language of \cite{KillipSimon2003} these are Case's sum rules of order $0$ and $2$, and the weight is their positive combination.  The same fact turns the ellipse average in \Cref{lem:native-ellipse-average} into a rational function whose convergence is uniform at the band edges.
\end{remark}

\begin{remark}[Why we do not run Jensen directly with $\det_2$]
At infinite multiplicity the phase bound $|\xi_n|\le p$ degenerates and the ordinary determinant ceases to exist.  Moreover $\det_2$ carries a multiplicative anomaly under products of $I+\Stwo$ factors, $\detII((I+K)(I+L))=\detII(I+K)\detII(I+L)e^{-\Tr(KL)}$.  A step-by-step identity built directly on $\detII R_n$ would have to absorb this anomaly, and it would need an operator Jost function whose zeros reproduce the bound-state trace.  The local function theory is therefore carried out at finite fibre dimension and transported to arbitrary separable fibres by spectral-channel recovery, which uses no determinants.
\end{remark}

\subsection{Exact one-step identity and the finite-fibre theorem}

\begin{lemma}[Monotone recovery of the divisor]\label{lem:native-divisor-limit}
Assume $\mathcal B(J^{\langle n\rangle})<\infty$.  Then $\mathcal B(J^{\langle n+1\rangle})\le\mathcal B(J^{\langle n\rangle})$ and, in the notation of \Cref{thm:native-radius},
\begin{equation}\label{eq:native-divisor-limit}
\begin{aligned}
 &\lim_{r\uparrow1}
 \left[
 \sum_{|\beta_k|<r}\Psi(\beta_k/r)
 -
 \sum_{|\alpha_j|<r}\Psi(\alpha_j/r)
 \right]
 \\
 &\qquad=
 \mathcal B(J^{\langle n\rangle})
 -
 \mathcal B(J^{\langle n+1\rangle}).
\end{aligned}
\end{equation}
\end{lemma}

\begin{proof}
\emph{Stripping does not increase $\mathcal B$.}  $J^{\langle n+1\rangle}$ is unitarily equivalent to the compression of $J^{\langle n\rangle}$ to the orthogonal complement of its zeroth block, a subspace of codimension $p$.  By the min--max principle, the $k$th eigenvalue above $2$ can only decrease under this compression, and the $k$th eigenvalue below $-2$ can only increase.  Since $\Phiout$ is increasing in $|E|$ for $|E|\ge2$ and vanishes on $[-2,2]$, $\mathcal B(J^{\langle n+1\rangle})\le\mathcal B(J^{\langle n\rangle})$.

\emph{The two divisor sums.}  By \eqref{eq:native-divisor-order}, $g_n$ has a pole at $\zeta_E$ of order $(m_n(E)-m_{n+1}(E))^+$ and a zero of order $(m_{n+1}(E)-m_n(E))^+$.  By \Cref{lem:native-Psi}, each term $\Psi(\beta_k/r)$ or $\Psi(\alpha_j/r)$ increases to $\Psi(\beta_k)$ or $\Psi(\alpha_j)$ as $r\uparrow1$, and the index sets grow with $r$.  By monotone convergence and $\Psi(\zeta_E)=\Phiout(E)$,
\begin{align*}
 \lim_{r\uparrow1}\sum_{|\beta_k|<r}\Psi(\beta_k/r)&=\sum_E\bigl(m_n(E)-m_{n+1}(E)\bigr)^+\Phiout(E)\le\mathcal B(J^{\langle n\rangle}),\\
 \lim_{r\uparrow1}\sum_{|\alpha_j|<r}\Psi(\alpha_j/r)&=\sum_E\bigl(m_{n+1}(E)-m_n(E)\bigr)^+\Phiout(E)\le\mathcal B(J^{\langle n+1\rangle}).
\end{align*}
Both limits are finite.  Their difference is $\sum_E\bigl(m_n(E)-m_{n+1}(E)\bigr)\Phiout(E)=\mathcal B(J^{\langle n\rangle})-\mathcal B(J^{\langle n+1\rangle})$.
\end{proof}

For a finite-fibre tail put
\[
 \Xi_n
 =
 \Ent(\SCm\mid\mu_n)+\mathcal B(J^{\langle n\rangle}).
\]

\begin{theorem}[Exact one-step $P_2$ identity]\label{thm:native-one-step}
Assume $\dim\Hh=p<\infty$ and $\Xi_n<\infty$.  Then $\Xi_{n+1}<\infty$ and
\begin{equation}\label{eq:native-one-step}
 \boxed{\;
 \Xi_n-\Xi_{n+1}
 =
 \frac12\tr(B_n^2)+\tr G(A_{n+1}^2).
 \;}
\end{equation}
\end{theorem}

\begin{proof}
The proof combines the radius identity with two facts: the boundary limit (\Cref{thm:native-boundary}) and the density congruence (\Cref{prop:native-density-congruence}).

\emph{Step 1: the Jensen side.}  Since $\Xi_n<\infty$, $\mathcal B(J^{\langle n\rangle})<\infty$ and \Cref{thm:native-radius} applies.  Let $r\uparrow1$ through admissible radii.  The right-hand side of \eqref{eq:native-radius} tends to $\frac12\tr(B_n^2)+\tr(A_{n+1}^2-I)$.  The divisor terms converge by \Cref{lem:native-divisor-limit}, and the integral converges by \Cref{thm:native-boundary}.  Hence
\begin{equation}\label{eq:native-boundary-jensen-limit}
 -2\int\log|g_n^*|\,d\SCm
 =
 \frac12\tr(B_n^2)+\tr(A_{n+1}^2-I)
 -\mathcal B(J^{\langle n\rangle})
 +\mathcal B(J^{\langle n+1\rangle}).
\end{equation}

\emph{Step 2: the entropy side.}  Taking determinants in \eqref{eq:native-density-congruence},
\[
 \log\det W_n=2\log|g_n^*|+2\log\det A_{n+1}+\log\det W_{n+1}
 \qquad\text{a.e.}
\]
Recall $\Ent(\SCm\mid\mu_k)=-\int\log\det W_k\,d\SCm$, which is well defined in $[0,\infty]$ because $\log\det W_k\le\tr(W_k-I)$ and $\int\tr W_k\,d\SCm\le p$.  By \Cref{thm:native-boundary}, $\log|g_n^*|\in L^1(d\SCm)$.  Integrating therefore gives
\begin{equation}\label{eq:native-entropy-strip}
 \Ent(\SCm\mid\mu_n)-\Ent(\SCm\mid\mu_{n+1})
 =
 -2\int\log|g_n^*|\,d\SCm
 -2\log\det A_{n+1},
\end{equation}
in the sense that the two entropies are finite or infinite together and, when finite, satisfy \eqref{eq:native-entropy-strip}.

\emph{Step 3: conclusion.}  Here $\Ent(\SCm\mid\mu_n)<\infty$, so $\Ent(\SCm\mid\mu_{n+1})<\infty$.  With $\mathcal B(J^{\langle n+1\rangle})\le\mathcal B(J^{\langle n\rangle})$ (\Cref{lem:native-divisor-limit}) this gives $\Xi_{n+1}<\infty$.  Substitute \eqref{eq:native-boundary-jensen-limit} into \eqref{eq:native-entropy-strip} and use
\[
 \tr(A_{n+1}^2-I)-2\log\det A_{n+1}=\tr G(A_{n+1}^2).
\]
This is \eqref{eq:native-one-step}.
\end{proof}

\begin{corollary}[Finite-range finite-fibre sum rule]\label{cor:native-finite-range}
Assume $\dim\Hh=p<\infty$ and that for some $N$,
\[
 B_n=0\quad(n\ge N),
 \qquad
 A_n=I\quad(n\ge N+1).
\]
Then
\begin{equation}\label{eq:native-finite-range}
 \Ent(\SCm\mid\mu)+\mathcal B(J)
 =
 \frac12\sum_{n\ge0}\tr(B_n^2)
 +\sum_{n\ge1}\tr G(A_n^2).
\end{equation}
\end{corollary}

\begin{proof}
We check that $\Xi_n<\infty$ for every $n$, and then add up \Cref{thm:native-one-step}.

For $n\ge N$ the tail $J^{\langle n\rangle}$ is free, so $\Xi_n=0$.  For every $n$, $J^{\langle n\rangle}-J_0$ has finite rank, because $p<\infty$ and only finitely many coefficients differ from the free ones.  So $J^{\langle n\rangle}$ has finitely many eigenvalues outside $[-2,2]$, and $\mathcal B(J^{\langle n\rangle})<\infty$.  The relation \eqref{eq:native-entropy-strip} was derived from \Cref{prop:native-density-congruence,thm:native-boundary} alone, so it holds for every $n$.  Applying it for $n=N-1,N-2,\ldots,0$, starting from $\Ent(\SCm\mid\mu_N)=0$, shows that every $\Ent(\SCm\mid\mu_n)$ is finite.  Hence $\Xi_n<\infty$ for all $n$.  Summing \eqref{eq:native-one-step} over $0\le n<N$,
\[
 \Xi_0=\Xi_0-\Xi_N=\sum_{n=0}^{N-1}\Bigl[\frac12\tr(B_n^2)+\tr G(A_{n+1}^2)\Bigr],
\]
which is \eqref{eq:native-finite-range}.
\end{proof}

\begin{proposition}[Spatial truncation lower semicontinuity]\label{prop:native-spatial-lsc}
Let $\dim\Hh=p<\infty$ and assume $\Energy(J)<\infty$.  Let $J^{[N]}$ agree with $J$ through $B_{N-1}$ and $A_N$, and be free afterwards.  Then
\[
 \norm{J^{[N]}-J}_2\longrightarrow0,
 \qquad
 \Energy(J^{[N]})\longrightarrow\Energy(J),
\]
and, for their spectral measures $\mu^{[N]}$,
\begin{equation}\label{eq:native-spatial-lsc}
 \Ent(\SCm\mid\mu)+\mathcal B(J)
 \le
 \liminf_{N\to\infty}
 \bigl[
 \Ent(\SCm\mid\mu^{[N]})+\mathcal B(J^{[N]})
 \bigr].
\end{equation}
\end{proposition}

\begin{proof}
\emph{Coefficients.}  By \Cref{lem:energy-HS}, $\sum_n\norm{B_n}_2^2+\sum_n\norm{A_n-I}_2^2<\infty$.  Since $J^{[N]}-J$ involves only the coefficients beyond $B_{N-1}$ and $A_N$,
\[
 \norm{J^{[N]}-J}_2^2=\sum_{n\ge N}\norm{B_n}_2^2+2\sum_{n>N}\norm{A_n-I}_2^2\longrightarrow0 .
\]
$\Energy(J^{[N]})$ is a partial sum of the series for $\Energy(J)$, so it converges to $\Energy(J)$.

\emph{Entropy.}  $J^{[N]}\to J$ in norm, and all these operators have norm at most some $R$.  So $f(J^{[N]})\to f(J)$ in norm for every continuous $f$ on $[-R,R]$, and $\mu^{[N]}\to\mu$ weakly.  \Cref{lem:matrix-entropy-lsc}, with $K=[-R,R]\cup[-2,2]$, gives $\Ent(\SCm\mid\mu)\le\liminf_N\Ent(\SCm\mid\mu^{[N]})$.

\emph{Outlier cost.}  Fix a finite-rank orthogonal projection $Q$ on $\ell^2(\N_0;\C^p)$.  Since $\Phiout(J^{[N]})\to\Phiout(J)$ in norm and $\Phiout\ge0$,
\[
 \Tr\bigl(Q\,\Phiout(J)\,Q\bigr)=\lim_{N\to\infty}\Tr\bigl(Q\,\Phiout(J^{[N]})\,Q\bigr)
 \le\liminf_{N\to\infty}\Tr\,\Phiout(J^{[N]}).
\]
The supremum over $Q$ gives $\mathcal B(J)\le\liminf_N\mathcal B(J^{[N]})$.  Adding the two inequalities gives \eqref{eq:native-spatial-lsc}.
\end{proof}

\begin{theorem}[Finite-fibre Killip--Simon theorem]\label{thm:matrix-KS}
Let $\dim\Hh=p<\infty$ and let $J$ be any bounded block Jacobi operator with boundedly invertible off-diagonal blocks.  In any unitary gauge,
\begin{equation}\label{eq:matrix-KS}
 \boxed{\;
 \Ent(\SCm\mid\mu)+\mathcal B(J)
 =
 \frac12\sum_{n\ge0}\tr(B_n^2)
 +\sum_{n\ge1}\tr G(A_nA_n^*)
 \;}
\end{equation}
in $[0,\infty]$.  No matrix Killip--Simon theorem is used in the proof.
\end{theorem}

\begin{proof}
\emph{Gauge.}  A gauge transformation with $U_0=I$ changes neither $\mu$ nor $\mathcal B(J)$, nor the right-hand side of \eqref{eq:matrix-KS} (\Cref{rem:gauge}).  So we may work in the type-$1$ gauge, where the right-hand side is $\Energy(J)$ of \eqref{eq:operator-energy}.  Write $\Xi_0=\Ent(\SCm\mid\mu)+\mathcal B(J)$ and, for $N\ge1$,
\[
 \Energy_N(J)=\sum_{n=0}^{N-1}\Bigl[\frac12\tr(B_n^2)+\tr G(A_{n+1}^2)\Bigr].
\]

\emph{Step 1: if $\Xi_0<\infty$, then $\Energy(J)\le\Xi_0$.}  By \Cref{thm:native-one-step} and induction, $\Xi_n<\infty$ for all $n$, and
\[
 \Xi_0=\Energy_N(J)+\Xi_N\ge\Energy_N(J)\qquad\text{for every }N .
\]
Letting $N\to\infty$ gives $\Energy(J)\le\Xi_0$.

\emph{Step 2: if $\Energy(J)<\infty$, then $\Xi_0\le\Energy(J)$.}  The truncations $J^{[N]}$ of \Cref{prop:native-spatial-lsc} have finite range, so \Cref{cor:native-finite-range} gives $\Ent(\SCm\mid\mu^{[N]})+\mathcal B(J^{[N]})=\Energy(J^{[N]})$.  By \Cref{prop:native-spatial-lsc},
\[
 \Xi_0\le\liminf_{N\to\infty}\Energy(J^{[N]})=\Energy(J).
\]

\emph{Step 3: conclusion.}  If both sides are finite, Steps 1 and 2 give equality.  If $\Xi_0=\infty$, Step 2 shows $\Energy(J)=\infty$.  If $\Energy(J)=\infty$, Step 1 shows $\Xi_0=\infty$.
\end{proof}

\begin{remark}[Relation with the classical matrix theorem]\label{rem:native-vs-DKS}
The statement \eqref{eq:matrix-KS} is the free one-band matrix Killip--Simon sum rule of \cite{DamanikKillipSimon2010}; see also \cite{GamboaNagelRouault2019} for a probabilistic proof.  Here it is proved within the paper, so the infinite-dimensional argument does not depend on those results.  The step-by-step structure of the proof is that of \cite{KillipSimon2003}; what differs is the determinant formulation for matrix Weyl functions and the boundary computation of \Cref{sec:native-boundary-sub}.
\end{remark}

\subsection{Gauge covariance: the calculus without the type-1 reduction}\label{sec:native-gauge}

The transfer calculus was written in the type-$1$ gauge for notational economy, and the proof of \Cref{thm:matrix-KS} began by reducing to it.  Neither step is necessary: every ingredient of this section is gauge covariant, and the calculus runs verbatim for arbitrary boundedly invertible off-diagonal blocks.  We record the covariant forms because they make the gauge invariance of \Cref{thm:matrix-KS} part of the proof.

\begin{proposition}[The calculus in an arbitrary gauge]\label{prop:native-gauge}
Let the off-diagonal blocks $A_n$ be boundedly invertible but otherwise arbitrary, and keep $R_n=-\zeta^{-1}M_n\circ E$ and $g_n=\det R_n$.  Then:
\begin{enumerate}[label=\textup{(\roman*)}]
\item the transfer equation and expansion read
\[
 R_n(\zeta)^{-1}
 =I-\zeta B_n+\zeta^2\bigl[I-A_{n+1}R_{n+1}(\zeta)A_{n+1}^*\bigr],
\]
\[
 R_n(\zeta)=I+\zeta B_n+\zeta^2\bigl(B_n^2+A_{n+1}A_{n+1}^*-I\bigr)+O(\zeta^3);
\]
\item the density congruence becomes $W_n=C_n^*W_{n+1}C_n$ with $C_n=A_{n+1}^*R_n$, so that
\[
 \det W_n=|g_n|^2\,\det\bigl(A_{n+1}A_{n+1}^*\bigr)\,\det W_{n+1}
 \qquad\text{a.e.\ on the band;}
\]
\item the second Taylor coefficient is
$[\zeta^2]\log g_n=\tfrac12\tr(B_n^2)+\tr\bigl(A_{n+1}A_{n+1}^*-I\bigr)$;
\item \Cref{lem:native-divisor,lem:native-argument-bound,lem:native-normalized-weyl-det,lem:native-ellipse-average,thm:native-boundary} hold verbatim: their statements and proofs use only that $M_n$ is the matrix Herglotz function of a self-adjoint block Jacobi tail, never the gauge of the blocks.
\end{enumerate}
Consequently \Cref{thm:native-radius}, the one-step identity, and \Cref{thm:matrix-KS} hold in every gauge with the substitutions $A_{n+1}^2\rightsquigarrow A_{n+1}A_{n+1}^*$ and $2\log\det A_{n+1}\rightsquigarrow\log\det(A_{n+1}A_{n+1}^*)$, the assembly identity being
\[
 \tr\bigl(A_{n+1}A_{n+1}^*-I\bigr)-\log\det\bigl(A_{n+1}A_{n+1}^*\bigr)
 =\tr G\bigl(A_{n+1}A_{n+1}^*\bigr).
\]
\end{proposition}

\begin{proof}
(i) In a general gauge the coupling between the zeroth block and the tail is $b=A_{n+1}V_0^*$ and $b^*=V_0A_{n+1}^*$.  The Schur complement in the proof of \Cref{prop:Weyl-stripping} becomes $B_n-zI-A_{n+1}M_{n+1}(z)A_{n+1}^*$, so
\[
 M_n(z)=-\bigl[zI-B_n+A_{n+1}M_{n+1}(z)A_{n+1}^*\bigr]^{-1}.
\]
The rest of the proof of \Cref{prop:native-transfer} is unchanged, with $A_{n+1}^2$ replaced by $A_{n+1}A_{n+1}^*$.

(ii) The proof of \Cref{prop:native-density-congruence} gives $R_n^{-*}W_nR_n^{-1}=A_{n+1}W_{n+1}A_{n+1}^*$, that is, $W_n=C_n^*W_{n+1}C_n$ with $C_n=A_{n+1}^*R_n$.  Take determinants and use $|\det A_{n+1}|^2=\det(A_{n+1}A_{n+1}^*)$.

(iii) follows from (i) as in the proof of \Cref{thm:native-radius}.

(iv) In the proof of \Cref{lem:native-divisor} the coefficients enter only through $b$ and $b^*$, and the trace computation is the same.  The other results listed use only that $M_n$ is the Weyl function of a bounded self-adjoint block Jacobi tail.

The final identity is $\tr G(X)=\tr(X-I)-\log\det X$ with $X=A_{n+1}A_{n+1}^*$.
\end{proof}

The only gauge-sensitive statement in the theory is the equivalence between finiteness of the sum rule and membership of $J-J_0$ in $\Stwo$.  It is treated in \Cref{sec:gauge-HS}.

\begin{remark}
Under a gauge transformation normalized by $U_0=I$ the spectral measure $\mu$ at the zeroth block is unchanged; for general $U_0$ it is conjugated to $U_0^*\mu U_0$, which alters neither $\Entc(\SCm\mid\mu)$ nor $\mathcal B(J)$.  Thus both sides of \eqref{eq:matrix-KS} are gauge invariant term by term, and \Cref{prop:native-gauge} shows the proof is as well.  The type-$1$ gauge plays no logical role anywhere in \Cref{sec:native-transfer}; it is a normal form, available by the polar recursion of \Cref{rem:gauge}.
\end{remark}

\section{Operator Killip--Simon theory}\label{sec:operator-KS}

Throughout this section $J$ is a bounded block Jacobi operator on $\ell^2(\N_0;\Hh)$ with $\Hh$ separable, each $A_n$ boundedly invertible and each $B_n$ self-adjoint.  We use the gauge-invariant functionals $\Energy(J)$ and $\mathcal B(J)$ of \eqref{eq:operator-energy-general} and \eqref{eq:B-functional}, together with the automatic-ellipticity \Cref{lem:energy-HS}; all three were introduced at the start of \Cref{sec:native-transfer} and apply verbatim to arbitrary separable fibres.

\subsection{Gauge and the Hilbert--Schmidt class}\label{sec:gauge-HS}

Both sides of the sum rule are gauge invariant.  The condition $J-J_0\in\Stwo$ is not, so the Hilbert--Schmidt characterization has to be stated on the gauge orbit of $J_0$.

\begin{example}[The Hilbert--Schmidt class is not gauge invariant]\label{ex:gauge-HS}
Take $A_n=U_n$ unitary and $B_n=0$.  Then $A_nA_n^*=I$ and $\Energy(J)=0$.  With $\widetilde U_0=I$ and $\widetilde U_n=U_n^*\widetilde U_{n-1}$, the block-diagonal unitary $\operatorname{diag}(\widetilde U_0,\widetilde U_1,\dots)$ conjugates $J$ to $J_0$, so the spectral measure at the zeroth block is $\SCm\cdot I$ and both sides of the sum rule vanish.  But if $U_n\equiv U\ne I$, then
\[
 \norm{J-J_0}_2^2=2\sum_{n\ge1}\norm{U-I}_2^2=\infty .
\]
This happens in every fibre dimension, already for $\Hh=\C$ and $a_n\equiv-1$; the usual scalar convention $a_n>0$ is the type-$1$ gauge.  Finiteness of the sum rule therefore detects the distance to the \emph{gauge orbit} of $J_0$, not the distance to $J_0$.
\end{example}

\begin{corollary}[Gauge-invariant Hilbert--Schmidt equivalence]\label{cor:gauge-HS}
For a bounded block Jacobi operator with boundedly invertible off-diagonal blocks, the following are equivalent:
\begin{enumerate}[label=\textup{(\alph*)}]
\item $\Energy(J)<\infty$;
\item $\sum_{n\ge0}\norm{B_n}_2^2+\sum_{n\ge1}\bigl\||A_n|-I\bigr\|_2^2<\infty$;
\item the type-$1$ representative $J^{(1)}$ satisfies $J^{(1)}-J_0\in\Stwo$;
\item $\mathcal U^*J\,\mathcal U-J_0\in\Stwo$ for some block-diagonal unitary $\mathcal U$.
\end{enumerate}
Moreover the singular values of every $A_n$ then lie in a fixed compact subinterval of $(0,\infty)$.
\end{corollary}

\begin{proof}
We use two facts about an invertible operator $A$ with polar decomposition $A=V|A|$, $V$ unitary.  First, $|A^*|=V|A|V^*$, so $\bigl\||A^*|-I\bigr\|_2=\bigl\||A|-I\bigr\|_2$.  Second, $AA^*$ and $A^*A$ are unitarily equivalent, so $\Tr G(AA^*)=\Tr G(A^*A)$.

(a)$\Rightarrow$(b).  The inequality $u-1\ge\log u$ with $u=\sqrt t$ gives $G(t)\ge(\sqrt t-1)^2$ for $t>0$.  Hence $\Tr G(A_nA_n^*)\ge\bigl\||A_n^*|-I\bigr\|_2^2=\bigl\||A_n|-I\bigr\|_2^2$.  Also $\sum_n\Tr(B_n^2)\le2\Energy(J)$.

(b)$\Rightarrow$(a).  As in the proof of \Cref{lem:energy-HS}, square-summability puts the spectra of all $|A_n|$ in a fixed compact interval $[a_-,a_+]\subset(0,\infty)$.  On that interval $G(s^2)\le C(s-1)^2$ by \Cref{lem:Gbounds}, so $\Tr G(A_nA_n^*)=\Tr G(|A_n|^2)\le C\bigl\||A_n|-I\bigr\|_2^2$.  Summing gives (a).

(b)$\Leftrightarrow$(c).  The type-$1$ representative is built by the polar recursion: $U_0=I$, and $U_{n-1}^*A_n=P_nV_n$ with $P_n>0$ and $V_n$ unitary, $U_n:=V_n^*$.  Then $\widetilde A_n=U_{n-1}^*A_nU_n=P_n$, and $\widetilde A_n^{\,2}=U_n^*A_n^*A_nU_n$.  Hence $\widetilde A_n=U_n^*|A_n|U_n$, so $\norm{\widetilde A_n-I}_2=\bigl\||A_n|-I\bigr\|_2$, while $\norm{\widetilde B_n}_2=\norm{B_n}_2$.  By \Cref{lem:energy-HS}, (c) is equivalent to (b).

(c)$\Rightarrow$(d) is clear.

(d)$\Rightarrow$(b).  Let $\widetilde A_n=U_{n-1}^*A_nU_n$ and $\widetilde B_n=U_n^*B_nU_n$ be the coefficients of $\mathcal U^*J\,\mathcal U$.  By hypothesis $\sum_n\norm{\widetilde B_n}_2^2+2\sum_n\norm{\widetilde A_n-I}_2^2<\infty$, so in particular $\sup_n\norm{\widetilde A_n-I}<\infty$.  \Cref{lem:absval} gives $\bigl\||\widetilde A_n|-I\bigr\|_2\le C\norm{\widetilde A_n-I}_2$ with $C$ independent of $n$.  Since $|\widetilde A_n|=U_n^*|A_n|U_n$ and $\norm{\widetilde B_n}_2=\norm{B_n}_2$, this is (b).

The final assertion was shown in the proof of (b)$\Rightarrow$(a).
\end{proof}

\subsection{Finite-channel perturbations}

\begin{definition}
$J$ is a \emph{finite-channel perturbation} if there is a finite-rank orthogonal projection $P$ on $\Hh$ reducing every $A_n$ and $B_n$ with $A_n|_{P^\perp\Hh}=\id$ and $B_n|_{P^\perp\Hh}=0$.
\end{definition}

Then $J=J_P\oplus J_0^{(P^\perp)}$ with $J_P$ a finite block Jacobi matrix on $\ell^2(\N_0;P\Hh)$.

\begin{theorem}[Finite-channel operator sum rule]\label{thm:finite-channel}
Let $J$ be a finite-channel perturbation with normalized operator spectral measure $\mu$ at the zeroth block, so
$\mu=\Sigma_P\oplus(\SCm\cdot I_{P^\perp})$.  Then
\begin{equation}\label{eq:finite-channel-KS}
 \Entc(\SCm\mid\mu)+\mathcal B(J)=\Energy(J).
\end{equation}
Moreover $\Entc(\SCm\mid\mu)=\Ent(\SCm\mid\mu)=\Ent(\SCm\mid\Sigma_P)$.
\end{theorem}

\begin{proof}
All three functionals split over the decomposition $J=J_P\oplus J_0^{(P^\perp)}$, and the free summand contributes zero to each.

\emph{Entropy.}  On $(-2,2)$ the measure $\mu$ has density $W=W_P\oplus I_{P^\perp}$, where $W_P$ is the density of $\Sigma_P$.  So $W-I=(W_P-I_P)\oplus0$ has finite rank, and \Cref{def:reg-entropy} applies.  By \Cref{thm:compression-representation}, additivity (\Cref{thm:reg-entropy}(iv)) and \Cref{thm:reg-entropy}(iii),
\[
 \Entc(\SCm\mid\mu)=\Ent(\SCm\mid\mu)=\Ent(\SCm\mid\Sigma_P)+\Ent(\SCm\mid\SCm\cdot I_{P^\perp})=\Ent(\SCm\mid\Sigma_P).
\]

\emph{Eigenvalues and energy.}  $\mathcal B(J)=\mathcal B(J_P)+\mathcal B(J_0)=\mathcal B(J_P)$ and $\Energy(J)=\Energy(J_P)$.

\emph{Conclusion.}  \Cref{thm:matrix-KS}, applied to $J_P$ on the finite-dimensional fibre $P\Hh$, gives $\Ent(\SCm\mid\Sigma_P)+\mathcal B(J_P)=\Energy(J_P)$.
\end{proof}

\subsection{Compression stability and the one-sided operator sum rule}

Let $(P_m)_{m\ge1}$ be finite-rank orthogonal projections on $\Hh$ with $P_m\uparrow\id$ strongly, and define
\begin{equation}\label{eq:compression}
 A_n^{(m)}=P_mA_nP_m\big|_{P_m\Hh},
 \qquad
 B_n^{(m)}=P_mB_nP_m\big|_{P_m\Hh}.
\end{equation}
If $\Energy(J)<\infty$, \Cref{lem:energy-HS} gives
$a_-I\le A_n\le a_+I$ uniformly, hence
$a_-I_{P_m\Hh}\le A_n^{(m)}\le a_+I_{P_m\Hh}$.
Let $J^{(m)}$ be the resulting finite-channel block Jacobi operator on
$\ell^2(\N_0;P_m\Hh)$ and $\Sigma_m$ its matrix spectral measure at the zeroth block.

\begin{theorem}[Coefficient-side compression stability]\label{thm:coeff-stability}
Assume $\Energy(J)<\infty$.  Then for every sequence $P_m\uparrow I$,
\begin{equation}\label{eq:coeff-limit}
 \lim_{m\to\infty}\Energy(J^{(m)})=\Energy(J).
\end{equation}
\end{theorem}

\begin{proof}
We show that each term of $\Energy(J^{(m)})$ converges to the corresponding term of $\Energy(J)$, and that the terms are dominated by a summable sequence.

\emph{A fact about $\Stwo$.}  If $T\in\Stwo$ and $P_m\uparrow I$ strongly, then $\norm{P_mTP_m-T}_2\to0$.  Indeed $\norm{(I-P_m)T}_2^2=\sum_j\norm{(I-P_m)Te_j}^2\to0$ by dominated convergence over an orthonormal basis, and likewise for $T(I-P_m)$.  Also $\norm{P_mTP_m}_2\le\norm{T}_2$.

\emph{Diagonal terms.}  $\tr\bigl((B_n^{(m)})^2\bigr)=\norm{P_mB_nP_m}_2^2$, which converges to $\norm{B_n}_2^2$ and is at most $\norm{B_n}_2^2$.

\emph{Off-diagonal terms.}  Write $A_n=I+K_n$ with $K_n\in\Stwo$.  Extended by the identity on $P_m^\perp\Hh$, the operator $(A_n^{(m)})^2$ becomes
\[
 X_{n,m}:=I+P_m\bigl(2K_n+K_nP_mK_n\bigr)P_m .
\]
By the fact above, $X_{n,m}-I\to2K_n+K_n^2=A_n^2-I$ in $\Stwo$ as $m\to\infty$.  Since $\tr G\bigl((A_n^{(m)})^2\bigr)=\Tr G(X_{n,m})=-\log\detII X_{n,m}$ (\Cref{lem:det2}) and $\detII$ is continuous on $I+\Stwo$, with $\detII(A_n^2)\ne0$, we get $\tr G\bigl((A_n^{(m)})^2\bigr)\to\Tr G(A_n^2)$.  For domination, $a_-I\le A_n^{(m)}\le a_+I$, so \Cref{lem:Gbounds} on $[a_-^2,a_+^2]$ gives
\[
 \tr G\bigl((A_n^{(m)})^2\bigr)\le C\norm{(A_n^{(m)})^2-I}_2^2\le C(a_++1)^2\norm{P_mK_nP_m}_2^2\le C(a_++1)^2\norm{K_n}_2^2 .
\]

\emph{Conclusion.}  The dominating sequence $\norm{B_n}_2^2+C(a_++1)^2\norm{A_n-I}_2^2$ is summable by \Cref{lem:energy-HS}.  Dominated convergence for series gives \eqref{eq:coeff-limit}.
\end{proof}

Extend the compressed coefficients back to $\Hh$ by
\begin{equation}\label{eq:extended-compression}
 \widetilde A_n^{(m)}
 =
 P_mA_nP_m+(I-P_m),
 \qquad
 \widetilde B_n^{(m)}
 =
 P_mB_nP_m,
\end{equation}
and let $\widetilde J_m$ be the corresponding Jacobi operator on
$\ell^2(\N_0;\Hh)$.  Then
\[
 \widetilde J_m
 =
 J^{(m)}\oplus J_0^{(P_m^\perp)}.
\]

\begin{proposition}[Full-space Schatten approximation]\label{prop:full-space-compression}
If $\Energy(J)<\infty$, then
\begin{equation}\label{eq:full-space-S2}
 \|\widetilde J_m-J\|_2\longrightarrow0.
\end{equation}
In particular $\widetilde J_m\to J$ in operator norm.
\end{proposition}

\begin{proof}
From \eqref{eq:extended-compression},
\[
 \widetilde A_n^{(m)}-A_n=P_m(A_n-I)P_m-(A_n-I),
 \qquad
 \widetilde B_n^{(m)}-B_n=P_mB_nP_m-B_n .
\]
By the block identity in the proof of \Cref{lem:energy-HS},
\[
 \|\widetilde J_m-J\|_2^2
 =\sum_{n\ge0}\|P_mB_nP_m-B_n\|_2^2
 +2\sum_{n\ge1}\|P_m(A_n-I)P_m-(A_n-I)\|_2^2 .
\]
Each term tends to $0$ by the fact proved in \Cref{thm:coeff-stability}, and it is at most $4\norm{B_n}_2^2$, respectively $4\norm{A_n-I}_2^2$, which are summable.  Dominated convergence gives \eqref{eq:full-space-S2}.
\end{proof}

Let $\widetilde\mu_m$ be the spectral POVM of $\widetilde J_m$ at the zeroth block.  By the direct-sum decomposition,
\begin{equation}\label{eq:extended-measure}
 \widetilde\mu_m
 =
 \Sigma_m\oplus(\SCm\cdot I_{P_m^\perp}).
\end{equation}
Since the free summand has zero entropy,
\begin{equation}\label{eq:extended-entropy}
 \Entc(\SCm\mid\widetilde\mu_m)
 =
 \Ent(\SCm\mid\Sigma_m).
\end{equation}

\begin{proposition}[Spectral lower semicontinuity under Jacobi compression]\label{prop:spectral-lsc}
If $\Energy(J)<\infty$ and $\mu$ is the spectral POVM of $J$, then
\begin{align}
 \Entc(\SCm\mid\mu)
 &\le
 \liminf_{m\to\infty}\Ent(\SCm\mid\Sigma_m),
 \label{eq:entropy-compression-lsc}\\
 \mathcal B(J)
 &\le
 \liminf_{m\to\infty}\mathcal B(J^{(m)}).
 \label{eq:B-compression-lsc}
\end{align}
\end{proposition}

\begin{proof}
\emph{Entropy.}  By \Cref{prop:full-space-compression}, $\widetilde J_m\to J$ in norm, and these operators are uniformly bounded.  So $f(\widetilde J_m)\to f(J)$ in norm for every continuous $f$ on a common compact interval, and
\[
 \int f\,d\widetilde\mu_m=V_0^*f(\widetilde J_m)V_0\longrightarrow V_0^*f(J)V_0=\int f\,d\mu .
\]
\Cref{cor:Entc-lsc} and \eqref{eq:extended-entropy} give \eqref{eq:entropy-compression-lsc}.

\emph{Outlier cost.}  $\Phiout$ is continuous and nonnegative, so $\Phiout(\widetilde J_m)\to\Phiout(J)$ in norm.  For each finite-rank projection $Q$,
\[
 \Tr(Q\Phiout(J)Q)
 =\lim_m\Tr(Q\Phiout(\widetilde J_m)Q)
 \le\liminf_m\Tr\Phiout(\widetilde J_m).
\]
The supremum over $Q$ gives $\mathcal B(J)\le\liminf_m\mathcal B(\widetilde J_m)$.  Finally $\mathcal B(\widetilde J_m)=\mathcal B(J^{(m)})$, because the free summand of $\widetilde J_m$ has no spectrum outside $[-2,2]$.
\end{proof}

\begin{theorem}[One-sided operator Killip--Simon inequality]\label{thm:one-sided-KS}
Let $J$ be a bounded block Jacobi operator in the type-$1$ gauge with every $A_n>0$ boundedly invertible and $\Energy(J)<\infty$; equivalently, $J-J_0\in\Stwo$.  Then
\begin{equation}\label{eq:one-sided-KS}
 \boxed{\;
 \Entc(\SCm\mid\mu)+\mathcal B(J)\le\Energy(J).
 \;}
\end{equation}
No commutativity or finite-channel hypothesis is required.
\end{theorem}

\begin{proof}
Each fibre $P_m\Hh$ is finite dimensional, so \Cref{thm:matrix-KS} gives
\[
 \Ent(\SCm\mid\Sigma_m)+\mathcal B(J^{(m)})=\Energy(J^{(m)}).
\]
By \Cref{prop:spectral-lsc} and \Cref{thm:coeff-stability},
\[
 \Entc(\SCm\mid\mu)+\mathcal B(J)
 \le\liminf_{m\to\infty}\bigl[\Ent(\SCm\mid\Sigma_m)+\mathcal B(J^{(m)})\bigr]
 =\lim_{m\to\infty}\Energy(J^{(m)})=\Energy(J).
\]
\end{proof}

\begin{corollary}[Operator Lieb--Thirring bound]\label{cor:operator-LT}
Under the hypotheses of \Cref{thm:one-sided-KS},
\begin{equation}\label{eq:B-energy}
 \mathcal B(J)\le\Energy(J).
\end{equation}
Moreover the spectrum outside $[-2,2]$ consists of eigenvalues $E_j$ of finite multiplicity accumulating only at the band edges, and
\begin{equation}\label{eq:LT-32}
 \sum_j\dist(E_j,[-2,2])^{3/2}
 \le\frac34\,\mathcal B(J)
 \le\frac34\,\Energy(J).
\end{equation}
Thus $J-J_0\in\Stwo$ implies $\mathcal B(J)<\infty$.
\end{corollary}

\begin{proof}
The first inequality follows from \eqref{eq:one-sided-KS}, since $\Entc\ge0$.  By \Cref{lem:energy-HS}, $J-J_0$ is compact, so Weyl's theorem gives the structure of the spectrum outside $[-2,2]$.

It remains to show $\Phiout(E)\ge\frac43(|E|-2)^{3/2}$ for $|E|\ge2$.  Write $|E|=2\cosh t$ with $t\ge0$.  Then $E^2-4=4\sinh^2t$ and $|E|-2=4\sinh^2(t/2)$, so by \eqref{eq:outlier-closed}
\[
 \Phiout(E)=\sinh(2t)-2t,
 \qquad
 (|E|-2)^{3/2}=8\sinh^3(t/2).
\]
With $u=t/2$, we must show that
\[
 h(u)=\sinh(4u)-4u-\frac{32}{3}\sinh^3u
\]
is nonnegative.  We have $h(0)=0$ and
\[
 h'(u)=4\cosh 4u-4-32\sinh^2u\cosh u=32\sinh^2u\,\cosh u\,(\cosh u-1)\ge0,
\]
using $\cosh4u-1=2\sinh^22u=8\sinh^2u\cosh^2u$.  Summing over the eigenvalues, with multiplicity, and using \eqref{eq:B-energy} proves \eqref{eq:LT-32}.
\end{proof}

\subsection{Spectral-channel recovery and the reverse inequality}\label{sec:recovery}

The reverse inequality is not obtained by reversing the coefficient-compression argument.  Instead we compress the spectral measure and complete the discarded channels by the free semicircle law.  This produces a recovery sequence whose spectral cost is bounded above by that of $J$ while its finite-level Jacobi energies are lower semicontinuous.

For a finite-rank orthogonal projection $Q$ on $\Hh$, set
\begin{equation}\label{eq:spectral-channel-compression}
 \Sigma_Q(\Delta)=Q\mu(\Delta)Q|_{Q\Hh},
\end{equation}
and let $J_Q$ be the finite-block Jacobi operator associated with $\Sigma_Q$.

\begin{lemma}[Compressed spectral channels are reducing]\label{lem:spectral-channel-reducing}
Let
\[
 \mathcal K_Q=\overline{\operatorname{span}}\{J^kV_0h:k\ge0,\ h\in Q\Hh\}.
\]
Then $\Sigma_Q$ is strictly quasi-definite, $\mathcal K_Q$ reduces $J$, and
\begin{equation}\label{eq:JQ-restriction}
 J_Q\simeq J|_{\mathcal K_Q}.
\end{equation}
Consequently
\begin{equation}\label{eq:compressed-spectral-cost}
 \Ent(\SCm\mid\Sigma_Q)\le\Entc(\SCm\mid\mu),
 \qquad
 \mathcal B(J_Q)\le\mathcal B(J).
\end{equation}
\end{lemma}

\begin{proof}
\emph{Step 1: strict quasi-definiteness of $\mu$.}  By \Cref{thm:favard}, the polynomials $p_n(x)=\sum_{k\le n}x^kC_{n,k}$ generated by the coefficients of $J$ are orthonormal for $\mu$.  Comparing the coefficients of $x^{n+1}$ in \eqref{eq:right-rec} gives $C_{n,n}=C_{n+1,n+1}A_{n+1}^*$, so every $C_{n,n}$ is boundedly invertible.  The block upper triangular operator $T_N=[C_{n,k}]_{k,n=0}^N$ on $\Hh^{N+1}$ is then boundedly invertible.  Orthonormality reads $T_N^*H_N(\mu)T_N=I$, so
\[
 H_N(\mu)=T_N^{-*}T_N^{-1}\ge\norm{T_N}^{-2}I .
\]

\emph{Step 2: $\Sigma_Q$ is strictly quasi-definite.}  The Hankel operator of $\Sigma_Q$ is the compression of $H_N(\mu)$ to $(Q\Hh)^{N+1}$, so it inherits the lower bound $\norm{T_N}^{-2}$.  In particular the finite block Jacobi matrix $J_Q$ of $\Sigma_Q$ exists, by \Cref{thm:favard}.

\emph{Step 3: $\mathcal K_Q$ reduces $J$.}  $\mathcal K_Q$ is invariant under $J$ by definition.  Since $J$ is bounded and self-adjoint, $\mathcal K_Q^\perp$ is invariant as well.

\emph{Step 4: the unitary equivalence.}  Let $V_0^{(Q)}$ embed $Q\Hh$ as the zeroth block of $\ell^2(\N_0;Q\Hh)$.  For scalar polynomials $p,q$ and $h,h'\in Q\Hh$,
\[
 \ip{p(J_Q)V_0^{(Q)}h}{q(J_Q)V_0^{(Q)}h'}
 =\Bigl\langle\int\overline{q}p\,d\Sigma_Q\,h,h'\Bigr\rangle
 =\ip{p(J)V_0h}{q(J)V_0h'} .
\]
The first equality holds because $\Sigma_Q$ is the spectral measure of $J_Q$ at $V_0^{(Q)}$, and the second because $\Sigma_Q=Q\mu Q$ and $\mu$ is the spectral measure of $J$ at $V_0$.  Hence the map
\[
 \mathcal U_Q:\ p(J_Q)V_0^{(Q)}h\longmapsto p(J)V_0h
\]
is well defined and isometric on finite sums.  Its domain is dense in $\ell^2(\N_0;Q\Hh)$, by \eqref{eq:favard-key} applied to $J_Q$, and its range is dense in $\mathcal K_Q$.  So $\mathcal U_Q$ extends to a unitary onto $\mathcal K_Q$.  It satisfies $\mathcal U_QJ_Q=J\,\mathcal U_Q$ on polynomial vectors, hence everywhere.  This proves \eqref{eq:JQ-restriction}.

\emph{Step 5: the two inequalities.}  The entropy inequality is the definition of $\Entc$.  Since $\mathcal K_Q$ reduces $J$, $\Phiout(J)=\Phiout(J|_{\mathcal K_Q})\oplus\Phiout(J|_{\mathcal K_Q^\perp})$, with both summands positive.  So $\mathcal B(J_Q)=\Tr\Phiout(J|_{\mathcal K_Q})\le\Tr\Phiout(J)=\mathcal B(J)$.
\end{proof}

Define the \emph{free completion} of \eqref{eq:spectral-channel-compression} by
\begin{equation}\label{eq:free-completed-measure}
 \widehat\mu_Q
 =\Sigma_Q\oplus\bigl(\SCm\cdot I_{Q^\perp\Hh}\bigr)
\end{equation}
with respect to $\Hh=Q\Hh\oplus Q^\perp\Hh$.  Let $\widehat J_Q$ be its block Jacobi operator in the canonical moment gauge.  Because the measure in \eqref{eq:free-completed-measure} is an orthogonal direct sum, its monic polynomials, squared norms, and Jacobi coefficients are direct sums as well; hence
\begin{equation}\label{eq:free-completed-energy}
 \widehat J_Q\simeq J_Q\oplus J_0^{(Q^\perp)},
 \qquad
 \Energy(\widehat J_Q)=\Energy(J_Q).
\end{equation}
Here \eqref{eq:free-completed-energy} uses the gauge-invariant definition \eqref{eq:operator-energy-general}; in the type-$1$ gauge it reduces to \eqref{eq:operator-energy}.

\begin{proposition}[Strong recovery from free-completed spectral channels]\label{prop:spectral-channel-recovery}
Let $Q_m\uparrow I$ be any increasing sequence of finite-rank projections and put
$\widehat\mu_m=\widehat\mu_{Q_m}$.  Let
$(A_n^\circ,B_n^\circ)$ be the canonical moment-gauge Jacobi coefficients of $\mu$ and
$(\widehat A_n^{(m)},\widehat B_n^{(m)})$ those of $\widehat\mu_m$.  For every fixed $n$,
\begin{align}
 \widehat B_n^{(m)}&\longrightarrow B_n^\circ \quad\text{strongly},\label{eq:B-strong-recovery}\\
 \widehat A_n^{(m)}\widehat A_n^{(m)*}
 &\longrightarrow A_n^\circ A_n^{\circ *} \quad\text{strongly}.\label{eq:Aastar-strong-recovery}
\end{align}
For fixed $n$ both families are uniformly bounded in $m$, and the positive operators
$\widehat A_n^{(m)}\widehat A_n^{(m)*}$ are bounded above and below by positive constants depending on $n$ but not on $m$.  Consequently
\begin{align}
 \Tr\bigl((B_n^\circ)^2\bigr)
 &\le\liminf_{m\to\infty}\Tr\bigl((\widehat B_n^{(m)})^2\bigr),\label{eq:B-trace-lsc-recovery}\\
 \Tr G(A_n^\circ A_n^{\circ *})
 &\le\liminf_{m\to\infty}\Tr G(\widehat A_n^{(m)}\widehat A_n^{(m)*}).\label{eq:A-trace-lsc-recovery}
\end{align}
\end{proposition}

\begin{proof}
The Jacobi coefficients are explicit functions of finitely many moments, built from Schur complements (\Cref{thm:monic-construction}).  We show that each ingredient converges strongly, and that the inverses involved are uniformly bounded.  Fix $n$ throughout.  All the measures are supported in a fixed compact interval containing $\supp\mu\cup[-2,2]$, so their moments of each fixed order are uniformly bounded.

\emph{Step 1: moments.}  Let $s_k=\int x^k\,d\SCm(x)$.  The moments of $\widehat\mu_m$ are
\begin{equation}\label{eq:free-completed-moments}
 \widehat\mu_{m,k}=Q_m\mu_kQ_m+s_k(I-Q_m).
\end{equation}
Since $Q_m\to I$ strongly,
\begin{equation}\label{eq:moment-strong-recovery}
 \widehat\mu_{m,k}\longrightarrow\mu_k
 \qquad\text{strongly, for every fixed }k .
\end{equation}
The moments are self-adjoint, so the adjoints converge strongly as well.

\emph{Step 2: Hankel operators.}  Fix $N$.  Let $\mathcal Q_m=I_{\C^{N+1}}\otimes Q_m$ on $\Hh^{N+1}$, and let $H_N^{\rm sc}$ be the scalar semicircle Hankel matrix tensored with $I_{\Hh}$.  By \eqref{eq:free-completed-moments},
\begin{equation}\label{eq:Hankel-free-completion}
 H_N(\widehat\mu_m)
 =\mathcal Q_mH_N(\mu)\mathcal Q_m
 +(I-\mathcal Q_m)H_N^{\rm sc}(I-\mathcal Q_m).
\end{equation}
By Step 1 of the proof of \Cref{lem:spectral-channel-reducing}, $H_N(\mu)\ge a_NI$ for some $a_N>0$.  The scalar semicircle Hankel matrix is positive definite, so $H_N^{\rm sc}\ge b_NI$ for some $b_N>0$.  For $v\in\Hh^{N+1}$, \eqref{eq:Hankel-free-completion} gives
\[
 \ip{H_N(\widehat\mu_m)v}{v}\ge a_N\norm{\mathcal Q_mv}^2+b_N\norm{(I-\mathcal Q_m)v}^2\ge\kappa_N\norm v^2,
 \qquad\kappa_N:=\min(a_N,b_N).
\]
So
\begin{equation}\label{eq:Hankel-uniform-lower}
 H_N(\widehat\mu_m)\ge\kappa_NI,\qquad \norm{H_N(\widehat\mu_m)^{-1}}\le\kappa_N^{-1},
\end{equation}
uniformly in $m$.  By \eqref{eq:moment-strong-recovery}, $H_N(\widehat\mu_m)\to H_N(\mu)$ strongly.  The identity
\[
 H_N(\widehat\mu_m)^{-1}-H_N(\mu)^{-1}
 =H_N(\widehat\mu_m)^{-1}
 \bigl[H_N(\mu)-H_N(\widehat\mu_m)\bigr]H_N(\mu)^{-1}
\]
and the uniform bound \eqref{eq:Hankel-uniform-lower} show that the inverses converge strongly too.

\emph{Step 3: monic polynomials and squared norms.}  Let $\nu_n$ and $\widehat\nu_n^{(m)}$ be the moment columns of \Cref{sec:hankel} for $\mu$ and $\widehat\mu_m$, and put
\[
 \gamma_n=H_{n-1}(\mu)^{-1}\nu_n,\qquad
 \gamma_n^{(m)}=H_{n-1}(\widehat\mu_m)^{-1}\widehat\nu_n^{(m)} .
\]
These are the coefficient columns of the monic polynomials $P_n^\circ$ and $\widehat P_n^{(m)}$, by \eqref{eq:monic-formula}.  A product of uniformly bounded, strongly convergent sequences converges strongly, so $\gamma_n^{(m)}\to\gamma_n$ strongly.  Their adjoints $\widehat\nu_n^{(m)*}H_{n-1}(\widehat\mu_m)^{-1}$ also converge strongly, since $\widehat\nu_n^{(m)*}$ is a row of self-adjoint moments.  By \eqref{eq:Gamma-schur},
\begin{equation}\label{eq:Gamma-strong-recovery}
 \widehat\Gamma_n^{(m)}=\widehat\mu_{m,2n}-\widehat\nu_n^{(m)*}\gamma_n^{(m)}
 \longrightarrow\mu_{2n}-\nu_n^*\gamma_n=\Gamma_n^\circ
 \qquad\text{strongly}.
\end{equation}

\emph{Step 4: uniform bounds on $\widehat\Gamma_n^{(m)}$.}  Write $H_n(\widehat\mu_m)=\bigl[\begin{smallmatrix}A&B\\B^*&C\end{smallmatrix}\bigr]$ with $A=H_{n-1}(\widehat\mu_m)$, so $\widehat\Gamma_n^{(m)}=C-B^*A^{-1}B$.  For $y\in\Hh$ put $v=(-A^{-1}By,\,y)$.  Then
\[
 \ip{\widehat\Gamma_n^{(m)}y}{y}=\ip{H_n(\widehat\mu_m)v}{v}\ge\kappa_n\norm v^2\ge\kappa_n\norm y^2 .
\]
Also $0<\widehat\Gamma_n^{(m)}\le\widehat\mu_{m,2n}$, which is uniformly bounded.  So, for fixed $n$, the spectra of all $\widehat\Gamma_n^{(m)}$ lie in one compact subset of $(0,\infty)$.  For uniformly bounded self-adjoint operators with spectra in a fixed compact set $S$, strong convergence $T_m\to T$ implies $f(T_m)\to f(T)$ strongly for every continuous $f$ on $S$: this holds for polynomials, and polynomials are uniformly dense.  Hence $(\widehat\Gamma_n^{(m)})^{\pm1/2}\to(\Gamma_n^\circ)^{\pm1/2}$ strongly.

\emph{Step 5: the Jacobi coefficients.}  Put
\[
 \Theta_n^\circ=\IPP{P_n^\circ}{xP_n^\circ}_R,
 \qquad
 \widehat\Theta_n^{(m)}=\IPP{\widehat P_n^{(m)}}{x\widehat P_n^{(m)}}_{R,\widehat\mu_m}.
\]
Each is a finite sum of products of the form $\gamma^*\,(\text{moment})\,\gamma'$, with polynomial coefficients $\gamma,\gamma'$ and moments of order at most $2n+1$.  The strong convergence of the coefficients and of their adjoints (Step 3), together with Step 1, gives $\widehat\Theta_n^{(m)}\to\Theta_n^\circ$ strongly.  In the canonical gauge \eqref{eq:orthonormal},
\[
 B_n^\circ=(\Gamma_n^\circ)^{-1/2}\Theta_n^\circ(\Gamma_n^\circ)^{-1/2},
 \qquad
 A_n^\circ A_n^{\circ *}=(\Gamma_{n-1}^\circ)^{-1/2}\Gamma_n^\circ(\Gamma_{n-1}^\circ)^{-1/2},
\]
and similarly for the hatted coefficients.  Step 4 now gives \eqref{eq:B-strong-recovery} and \eqref{eq:Aastar-strong-recovery}, together with the asserted uniform bounds.

\emph{Step 6: lower semicontinuity of the traces.}  By Step 5, $(\widehat B_n^{(m)})^2\to(B_n^\circ)^2$ strongly.  The operators $\widehat A_n^{(m)}\widehat A_n^{(m)*}$ have spectra in a fixed compact subset of $(0,\infty)$, so Step 4's remark gives $G(\widehat A_n^{(m)}\widehat A_n^{(m)*})\to G(A_n^\circ A_n^{\circ *})$ strongly.  Finally, if positive operators $T_m$ converge weakly to $T$, then $\Tr T\le\liminf_m\Tr T_m$: apply Fatou's lemma to $\sum_j\ip{T_me_j}{e_j}$ for an orthonormal basis $(e_j)$.  This gives \eqref{eq:B-trace-lsc-recovery} and \eqref{eq:A-trace-lsc-recovery}.
\end{proof}

\begin{theorem}[Reverse operator Killip--Simon inequality]\label{thm:reverse-KS}
Let $J$ be a bounded block Jacobi operator with each $A_n$ boundedly invertible, and let $\mu$ be its normalized spectral POVM at the zeroth block.  Then, in $[0,\infty]$,
\begin{equation}\label{eq:reverse-KS}
 \Energy(J)\le\Entc(\SCm\mid\mu)+\mathcal B(J).
\end{equation}
No Hilbert--Schmidt hypothesis is assumed.
\end{theorem}

\begin{proof}
If the right-hand side of \eqref{eq:reverse-KS} is infinite there is nothing to prove.  So assume
\[
 C:=\Entc(\SCm\mid\mu)+\mathcal B(J)<\infty .
\]

\emph{Step 1: reduction to the canonical gauge.}  Let $(p_n)$ be the orthonormal polynomials generated by $J$, which are orthonormal for $\mu$ (\Cref{thm:favard}), and let $(p_n^\circ)$ be those of the canonical gauge \eqref{eq:orthonormal}.  Both $p_n$ and $p_n^\circ$ are orthogonal to all polynomials of lower degree, so $p_n=P_nL_n$ and $p_n^\circ=P_n\Gamma_n^{-1/2}$ for some invertible $L_n$.  From $\IPP{p_n}{p_n}_R=I$ we get $L_n^*\Gamma_nL_n=I$, so $U_n:=\Gamma_n^{1/2}L_n$ is unitary and $p_n=p_n^\circ U_n$, with $U_0=I$.  By \Cref{rem:gauge}, $J$ and the canonical Jacobi operator $J^\circ$ of $\mu$ differ by this gauge, and $\Energy(J)=\Energy(J^\circ)$.  We therefore work with the canonical coefficients $(A_n^\circ,B_n^\circ)$.

\emph{Step 2: a uniform bound for the free completions.}  Let $Q$ be a finite-rank projection.  By \Cref{lem:spectral-channel-reducing},
\[
 \Ent(\SCm\mid\Sigma_Q)+\mathcal B(J_Q)\le C .
\]
The fibre of $J_Q$ is finite dimensional, so \Cref{thm:matrix-KS} and \eqref{eq:free-completed-energy} give
\begin{equation}\label{eq:Q-energy-bound}
 \Energy(\widehat J_Q)
 =\Energy(J_Q)
 =\Ent(\SCm\mid\Sigma_Q)+\mathcal B(J_Q)
 \le C.
\end{equation}

\emph{Step 3: passage to the limit.}  Choose $Q_m\uparrow I$ and, for $N\ge1$, let
\[
 \Energy_N(J)
 =\frac12\sum_{n=0}^{N}\Tr(B_n^2)
 +\sum_{n=1}^{N}\Tr G(A_nA_n^*)
\]
be the partial energy.  It is a finite sum, so \Cref{prop:spectral-channel-recovery} applies term by term:
\[
 \Energy_N(J^\circ)
 \le\liminf_{m\to\infty}\Energy_N(\widehat J_{Q_m})
 \le\liminf_{m\to\infty}\Energy(\widehat J_{Q_m})
 \le C .
\]
As $N\to\infty$, $\Energy_N(J^\circ)\uparrow\Energy(J^\circ)=\Energy(J)$.  Hence $\Energy(J)\le C$, which is \eqref{eq:reverse-KS}.
\end{proof}

\begin{theorem}[Gauge-invariant operator Killip--Simon sum rule]\label{thm:operator-KS}
Let $J$ be a bounded block Jacobi operator on $\ell^2(\N_0;\Hh)$, where $\Hh$ is separable, with every off-diagonal block boundedly invertible and no gauge assumption, and let $\mu$ be the normalized spectral POVM at the zeroth block.  Then
\begin{equation}\label{eq:operator-KS}
 \boxed{\;
 \Entc(\SCm\mid\mu)+\mathcal B(J)
 =\Energy(J)
 =\frac12\sum_{n\ge0}\Tr(B_n^2)+\sum_{n\ge1}\Tr G(A_nA_n^*)
 \;}
\end{equation}
with both sides valued in $[0,\infty]$.  Moreover the following are equivalent:
\begin{equation}\label{eq:operator-KS-equivalence}
\begin{aligned}
 &\textup{(i)}\ \ \Entc(\SCm\mid\mu)+\mathcal B(J)<\infty;
 \qquad
 \textup{(ii)}\ \ \Energy(J)<\infty;\\
 &\textup{(iii)}\ \ \mathcal U^*J\,\mathcal U-J_0\in\Stwo
 \ \text{ for some block-diagonal unitary }
 \mathcal U=\operatorname{diag}(I,U_1,U_2,\dots).
\end{aligned}
\end{equation}
If $J$ is in the type-$1$ gauge, \textup{(iii)} holds with $\mathcal U=I$, i.e.\ it reduces to $J-J_0\in\Stwo$.  If $\mu$ satisfies \Cref{def:reg-entropy}, which by \Cref{prop:auto-HS-density} is automatic when $\Energy(J)<\infty$, then
\begin{equation}\label{eq:operator-KS-det2}
 \int_{-2}^{2}[-\log\detII W(x)]\,d\SCm(x)
 +\Tr\mu_{\rm sing}(\R)+\mathcal B(J)
 =\Energy(J).
\end{equation}
\end{theorem}

\begin{proof}
\emph{Step 0: gauge reduction.}  By the polar recursion of \Cref{cor:gauge-HS} there is a block-diagonal unitary $\mathcal U=\operatorname{diag}(U_0,U_1,\dots)$ with $U_0=I$ such that $\widetilde J:=\mathcal U^*J\mathcal U$ is in the type-$1$ gauge.  Since $U_0=I$, the zeroth-block POVM is unchanged, $\widetilde\mu=\mu$, so the compression entropy is unchanged; $\mathcal B(\widetilde J)=\Tr\Phiout(\mathcal U^*J\mathcal U)=\mathcal B(J)$ by unitary invariance of the trace; and termwise
\[
 \widetilde B_n^{\,2}=U_n^*B_n^2U_n,
 \qquad
 \widetilde A_n\widetilde A_n^{\,*}=U_{n-1}^*A_nA_n^*U_{n-1},
\]
so $\Tr(\widetilde B_n^2)=\Tr(B_n^2)$ and $\Tr G(\widetilde A_n\widetilde A_n^{\,*})=\Tr G(A_nA_n^*)$, whence $\Energy(\widetilde J)=\Energy(J)$.  Every term in \eqref{eq:operator-KS} is therefore invariant, and we may assume $J$ is in type $1$.

\emph{Step 1: the identity in type $1$.}  \Cref{thm:reverse-KS} gives
$\Energy(J)\le\Entc+\mathcal B$ without any finiteness assumption.  If $\Energy(J)<\infty$, \Cref{thm:one-sided-KS} gives the opposite inequality and hence equality.  If $\Energy(J)=\infty$, \Cref{thm:reverse-KS} rules out a finite spectral side, so both sides of \eqref{eq:operator-KS} are infinite.  This proves the extended-valued identity, and (i)$\Leftrightarrow$(ii).

\emph{Step 2: the Hilbert--Schmidt clause.}  (ii)$\Leftrightarrow$(iii) is \Cref{cor:gauge-HS}; in type $1$ the representative constructed there is $J$ itself, giving the final assertion via \Cref{lem:energy-HS}.  By \Cref{ex:gauge-HS} the condition $J-J_0\in\Stwo$ with $J_0$ held fixed is not equivalent to \textup{(i)} in an arbitrary gauge, which is why \textup{(iii)} is stated on the gauge orbit.

Finally \Cref{thm:compression-representation,thm:reg-entropy} identify $\Entc$ with the represented $\detII$ expression whenever the latter is available.
\end{proof}

\begin{corollary}[Spectral compression stability]\label{cor:spectral-compression-stability}
Assume $\Energy(J)<\infty$ and let $P_m\uparrow I$ be \emph{any} increasing sequence of finite-rank channel projections.  For the coefficient compressions $J^{(m)}$ and their spectral measures $\Sigma_m$ from \eqref{eq:compression},
\begin{equation}\label{eq:spectral-compression-stability}
 \lim_{m\to\infty}
 \Bigl[\Ent(\SCm\mid\Sigma_m)+\mathcal B(J^{(m)})\Bigr]
 =\Entc(\SCm\mid\mu)+\mathcal B(J).
\end{equation}
\end{corollary}

\begin{proof}
The finite-fibre theorem \Cref{thm:matrix-KS} and \Cref{thm:coeff-stability} give
\[
 \Ent(\SCm\mid\Sigma_m)+\mathcal B(J^{(m)})
 =\Energy(J^{(m)})\longrightarrow\Energy(J).
\]
Now apply \Cref{thm:operator-KS}.
\end{proof}

\subsection{Automatic Hilbert--Schmidt density and the density form}

The represented identity should not require an a priori density assumption.  In the finite-energy class the density is forced by the compression entropy itself.

\begin{proposition}[Automatic Hilbert--Schmidt density]\label{prop:auto-HS-density}
Let $J$ be a bounded block Jacobi operator with every $A_n$ boundedly invertible and $\Energy(J)<\infty$, and let $\mu$ be its normalized spectral POVM at the zeroth block.  Then:
\begin{enumerate}[label=\textup{(\roman*)}]
\item $\Tr\mu_{\rm sing}(\R)\le\Energy(J)$;
\item for a.e. $x\in(-2,2)$ there is a bounded self-adjoint $W(x)$ with
\[
 W(x)-I\in\Stwo,
 \qquad
 \varepsilon(x)I\le W(x)\le\Lambda(x)I
\]
for some $0<\varepsilon(x)\le\Lambda(x)<\infty$, such that $x\mapsto\norm{W(x)-I}_2$ is measurable and $d\mu_{\rm ac}=W\,d\SCm$ in the weak sense.
\end{enumerate}
Consequently $\mu$ satisfies \Cref{def:reg-entropy}, and the $\det_2$ form of the operator sum rule holds without an additional hypothesis on $\mu$.
\end{proposition}

\begin{proof}
Put $C=\Energy(J)$.  By \Cref{thm:operator-KS}, $\Entc(\SCm\mid\mu)\le C$.  We use this bound on the finite compressions of $\mu$ and pass to the limit.

\emph{Step 1: the singular part.}  For $h,k\in\Hh$ let $\sigma_{h,k}$ be the part of the complex measure $\ip{\mu(\cdot)h}{k}$ that is singular with respect to Lebesgue measure on $(-2,2)$, together with its restriction to $\R\setminus(-2,2)$.  The Lebesgue decomposition is linear, so $(h,k)\mapsto\sigma_{h,k}$ is sesquilinear, with $0\le\sigma_{h,h}(\R)\le\norm h^2$.  This defines a positive operator-valued measure $\mu_{\rm sing}\le\mu$, and $\mu_{\rm ac}:=\mu-\mu_{\rm sing}$.

\emph{Step 2: the compressions.}  Fix an orthonormal basis $(e_j)$ of $\Hh$, let $Q_k$ be the projection onto $\operatorname{span}\{e_1,\ldots,e_k\}$, and put $\Sigma_k=Q_k\mu Q_k|_{Q_k\Hh}$.  By linearity of the Lebesgue decomposition, $\Sigma_k$ has singular part $Q_k\mu_{\rm sing}Q_k$ and a density $W^{(k)}$ relative to $\SCm$.  By \eqref{eq:matrix-G-entropy} and \Cref{def:compression-entropy},
\begin{equation}\label{eq:auto-density-bound}
 \int_{-2}^2\tr G(W^{(k)}(x))\,d\SCm(x)
 +\tr\bigl(Q_k\mu_{\rm sing}(\R)Q_k\bigr)
 =\Ent(\SCm\mid\Sigma_k)\le C .
\end{equation}

\emph{Step 3: proof of (i).}  Since $\mu_{\rm sing}(\R)\ge0$, $\tr(Q_k\mu_{\rm sing}(\R)Q_k)\uparrow\Tr\mu_{\rm sing}(\R)$.  By \eqref{eq:auto-density-bound} the limit is at most $C$.

\emph{Step 4: a pointwise bound.}  For a.e.\ $x$ and every $k$, $W^{(k)}(x)$ is the compression of $W^{(k+1)}(x)$ to $Q_k\Hh$.  As in the proof of \Cref{lem:entropy-compression}, Jensen's operator inequality gives
\[
 g_k(x):=\tr G\bigl(W^{(k)}(x)\bigr)\le g_{k+1}(x).
\]
So $g_k$ increases to a limit $g_\infty$, and $\int g_\infty\,d\SCm\le C$ by monotone convergence and \eqref{eq:auto-density-bound}.  In particular $M(x):=g_\infty(x)<\infty$ for a.e.\ $x$.

\emph{Step 5: uniform bounds at a fixed $x$.}  Fix $x$ with $M=M(x)<\infty$.  Every eigenvalue $\lambda$ of every $W^{(k)}(x)$ satisfies $G(\lambda)\le g_k(x)\le M$.  Since $G(t)\to\infty$ as $t\downarrow0$ and as $t\to\infty$, the set $\{G\le M\}$ is a compact interval $[\varepsilon_M,\Lambda_M]\subset(0,\infty)$.  Hence
\[
 \varepsilon_MI_k\le W^{(k)}(x)\le\Lambda_MI_k\qquad\text{for all }k .
\]
On $[\varepsilon_M,\Lambda_M]$, $G(t)\ge c_M(t-1)^2$ by \Cref{lem:Gbounds}.  Therefore
\[
 \norm{W^{(k)}(x)-I_k}_2^2=\sum_\lambda(\lambda-1)^2\le c_M^{-1}\sum_\lambda G(\lambda)\le c_M^{-1}M\qquad\text{for all }k .
\]

\emph{Step 6: the limit operator.}  The matrices $W^{(k)}(x)$ are consistent: each is the upper-left corner of the next.  So the entries $w_{ij}(x):=\ip{W^{(k)}(x)e_j}{e_i}$, for any $k\ge\max(i,j)$, are well defined, and
\[
 \sum_{i,j}|w_{ij}(x)-\delta_{ij}|^2=\sup_k\norm{W^{(k)}(x)-I_k}_2^2\le c_M^{-1}M .
\]
Hence $(w_{ij}-\delta_{ij})$ is the matrix of a Hilbert--Schmidt operator $D(x)$, and we set $W(x):=I+D(x)$.  For $h$ in the span of the $e_j$, $\ip{W(x)h}{h}=\ip{W^{(k)}(x)h}{h}$ for large $k$, so $\varepsilon_MI\le W(x)\le\Lambda_MI$ by density.  The map $x\mapsto\norm{W(x)-I}_2=\sup_k\norm{W^{(k)}(x)-I_k}_2$ is measurable.

\emph{Step 7: $W$ is the density of $\mu_{\rm ac}$.}  Fix a Borel set $\Delta\subseteq(-2,2)$.  For $h$ in the span of the $e_j$, Step 2 gives
\[
 \ip{\mu_{\rm ac}(\Delta)h}{h}=\int_\Delta\ip{W(x)h}{h}\,d\SCm(x).
\]
For general $h$, choose $h_i\to h$ in the span.  Then $\ip{W(x)h_i}{h_i}\to\ip{W(x)h}{h}$ for every $x$, and Fatou's lemma gives $\int_\Delta\ip{Wh}{h}\,d\SCm\le\ip{\mu_{\rm ac}(\Delta)h}{h}\le\norm h^2$.  So $q(h):=\int_\Delta\ip{W(x)h}{h}\,d\SCm(x)$ is a bounded positive quadratic form, hence continuous.  It agrees with $\ip{\mu_{\rm ac}(\Delta)h}{h}$ on a dense subspace, so the two are equal.  By polarization, $d\mu_{\rm ac}=W\,d\SCm$ weakly.  This proves (ii).

Now \Cref{def:reg-entropy} applies, and \Cref{thm:compression-representation,thm:reg-entropy} give the $\detII$ formula.
\end{proof}

\begin{remark}
The pointwise argument uses more than the quadratic behavior of $G$ near $1$.  A bound on $\Tr G(W)$ first confines the spectrum of every finite compression of $W$ to a compact subinterval of $(0,\infty)$; only then does $G$ become uniformly equivalent to $(W-I)^2$.  This is the spectral-side analogue of the automatic ellipticity obtained from finite coefficient energy.
\end{remark}

\subsection{The Killip--Simon characterization}\label{sec:KS-char}

\Cref{thm:operator-KS} is a sum rule.  We now put it in the equivalence form in which the scalar and matrix theorems are usually quoted \cite{KillipSimon2003}, \cite[Theorem~4.6.1]{Simon2011}.  In that form the changes forced by infinite multiplicity are visible in the statement.

\begin{theorem}[Killip--Simon theorem at infinite spectral multiplicity]\label{thm:KS-char}
Let $J$ be a bounded block Jacobi operator on $\ell^2(\N_0;\Hh)$, with $\Hh$ separable, Jacobi parameters $\{A_n\}_{n\ge1}$ boundedly invertible and $\{B_n\}_{n\ge0}$ self-adjoint, in any gauge, and let $\mu$ be its normalized spectral POVM at the zeroth block.  Then
\begin{equation}\label{eq:KS-char-LHS}
 \sum_{n\ge1}\Tr\bigl((|A_n|-\id)^2\bigr)+\sum_{n\ge0}\Tr\bigl(B_n^2\bigr)<\infty
\end{equation}
if and only if
\begin{enumerate}[label=\emph{(\alph*)}]
\item $\sigma_{\mathrm{ess}}(J)=[-2,2]$;
\item the eigenvalues $\{E_j\}_j$ of $J$ outside $\sigma_{\mathrm{ess}}(J)$, counted with multiplicity, obey
\begin{equation}\label{eq:KS-char-b}
 \sum_j\bigl(|E_j|-2\bigr)^{3/2}<\infty;
\end{equation}
\item the part of $\mu$ that is absolutely continuous with respect to Lebesgue measure on $(-2,2)$ has the form $W\,d\SCm$, where $W(x)-\id\in\Stwo$ for a.e.\ $x$, the function $x\mapsto\norm{W(x)-\id}_2$ is measurable, and
\begin{equation}\label{eq:KS-char-c}
 \int_{[-2,2]}(4-x^2)^{1/2}\,\log\detII\bigl(W(x)\bigr)\,dx>-\infty;
\end{equation}
\item the remaining part $\mu_{\mathrm{sing}}=\mu-W\,d\SCm$ of $\mu$ is trace class,
\begin{equation}\label{eq:KS-char-d}
 \Tr\,\mu_{\mathrm{sing}}(\R)<\infty .
\end{equation}
\end{enumerate}
In \emph{(c)} the existence of the relative density $W$ is part of the condition.
\end{theorem}

\begin{proof}
By \Cref{cor:gauge-HS}, \eqref{eq:KS-char-LHS} is equivalent to $\Energy(J)<\infty$.  We prove that $\Energy(J)<\infty$ if and only if \emph{(a)--(d)} hold.  Recall that $d\SCm=\frac1{2\pi}(4-x^2)^{1/2}dx$ on $[-2,2]$, so \eqref{eq:KS-char-c} says that $\int[-\log\detII W]\,d\SCm<\infty$.

\emph{Finite energy implies (a)--(d).}  Assume $\Energy(J)<\infty$.  By \Cref{thm:operator-KS},
\[
 \Entc(\SCm\mid\mu)+\mathcal B(J)=\Energy(J)<\infty .
\]
\begin{itemize}[leftmargin=1.5em]
\item \emph{(c) and (d).}  By \Cref{prop:auto-HS-density}, $\mu$ satisfies \Cref{def:reg-entropy}, and $\Entc=\Ent$ by \Cref{thm:compression-representation}.  The two terms of \eqref{eq:reg-entropy} are nonnegative and add up to a finite number, so both are finite.  By \Cref{thm:reg-entropy}(i) this is \emph{(c)} and \emph{(d)}.
\item \emph{(a).}  By \Cref{cor:gauge-HS}, $\mathcal U^*J\,\mathcal U-J_0$ is compact for some unitary $\mathcal U$.  Weyl's theorem gives $\sigma_{\rm ess}(J)=\sigma_{\rm ess}(J_0)=[-2,2]$.
\item \emph{(b).}  By (a), the spectrum outside $[-2,2]$ consists of isolated eigenvalues of finite multiplicity, so $\mathcal B(J)=\sum_j\Phiout(E_j)$.  The inequality $\Phiout(E)\ge\frac43(|E|-2)^{3/2}$ from the proof of \Cref{cor:operator-LT} gives \emph{(b)}.
\end{itemize}

\emph{(a)--(d) imply finite energy.}  Assume \emph{(a)--(d)}.
\begin{itemize}[leftmargin=1.5em]
\item \emph{Entropy.}  By \emph{(c)}, $\mu$ satisfies \Cref{def:reg-entropy}, and by \emph{(c)} and \emph{(d)} both terms of \eqref{eq:reg-entropy} are finite.  So $\Entc(\SCm\mid\mu)=\Ent(\SCm\mid\mu)<\infty$ by \Cref{thm:compression-representation}.
\item \emph{Eigenvalues.}  By \emph{(a)}, $\mathcal B(J)=\sum_j\Phiout(E_j)$.  For $2\le|E|\le\norm J$,
\[
 \Phiout(E)=\int_2^{|E|}\sqrt{t-2}\,\sqrt{t+2}\,dt\le\sqrt{\norm J+2}\int_2^{|E|}\sqrt{t-2}\,dt=\tfrac23\sqrt{\norm J+2}\,\bigl(|E|-2\bigr)^{3/2},
\]
so \emph{(b)} gives $\mathcal B(J)<\infty$.
\end{itemize}
Now \Cref{thm:operator-KS} gives $\Energy(J)=\Entc(\SCm\mid\mu)+\mathcal B(J)<\infty$.
\end{proof}

For $\dim\Hh=p<\infty$ this is the matrix theorem \cite[Theorem~4.6.1]{Simon2011}: conditions \emph{(c)} and \emph{(d)} then reduce to the single quasi-Szeg\H{o} condition on $\det f$.  Two features of \Cref{thm:KS-char} have no counterpart there, and a third remark concerns \emph{(a)}.

\begin{remark}[Only the relative density admits a determinant]\label{rem:relative-only}
The matrix condition is stated for the density $f$ itself: $\int(4-x^2)^{1/2}\log\det f(x)\,dx>-\infty$.  For $\dim\Hh=p<\infty$ this differs from \eqref{eq:KS-char-c} by the finite constant $p\int(4-x^2)^{1/2}\log\wsc(x)\,dx$, so the two are interchangeable.  In infinite dimensions they are not, and indeed $\detII f(x)$ \emph{does not exist}: if $W-\id\in\Stwo$ and $c\ne1$ is a scalar, then $cW-\id=c(W-\id)+(c-1)\id\notin\Stwo$, because $(c-1)\id$ is not compact.  The same computation applies to the density relative to any scalar measure $\rho\,dx$ with $\rho\ne\wsc$.  In the operator setting the density must therefore be taken relative to the semicircle law: no other scalar normalization admits a regularized determinant.
\end{remark}

\begin{remark}[The singular part is an independent condition]\label{rem:d-independent}
Condition \emph{(d)} is invisible in the matrix theorem, where $\Tr\mu_{\mathrm{sing}}(\R)\le\Tr\mu(\R)=p$.  In infinite dimensions it is independent of \emph{(a)--(c)}.  Let $\Hh=\ell^2(\N)$, choose $0<\varepsilon_r<1$ with $\sum_r\varepsilon_r^2<\infty$ and $\sum_r\varepsilon_r=\infty$, and let $J=\bigoplus_rJ^{(r)}$, where $J^{(r)}$ is the scalar Jacobi matrix of the probability measure
\[
 \nu_r=(1-\varepsilon_r)\,\SCm+\varepsilon_r\,\delta_0 .
\]
Every $\nu_r$ is supported in $[-2,2]$, so $\norm{J^{(r)}}\le2$, and $\nu_r\to\SCm$ weakly, so for each fixed $n$ the coefficients satisfy $a_{n,r}\to1$ as $r\to\infty$; hence $J$ is a bounded block Jacobi operator with boundedly invertible off-diagonal blocks.  Its spectrum is $[-2,2]$, so \emph{(a)} holds and \emph{(b)} is vacuous.  The relative density is the constant operator $W=\diag(1-\varepsilon_r)$, with $\Tr G(W)=\sum_rG(1-\varepsilon_r)<\infty$ because $G(1-\varepsilon)\asymp\varepsilon^2$ on compact subsets of $[0,1)$, so \emph{(c)} holds.  But $\Tr\mu_{\rm sing}(\R)=\sum_r\varepsilon_r=\infty$, and by \Cref{thm:KS-char} the coefficients of $J$ are not square summable.

Mass outside the band is not controlled by \emph{(b)} either.  For the perturbation of \Cref{prop:normalization}(i) with $\beta>1$ the eigenvalue is $E=\beta+\beta^{-1}$, with
\[
 \mu(\{E\})=1-\beta^{-2}\asymp(\beta-1),\qquad
 \bigl(|E|-2\bigr)^{3/2}=\Bigl(\frac{(\beta-1)^2}{\beta}\Bigr)^{3/2}\asymp(\beta-1)^{3}
\]
as $\beta\downarrow1$: the mass of a bound state near the band edge is much larger than its cost.  When \eqref{eq:KS-char-LHS} holds, \emph{(d)} follows from $\Tr\mu_{\mathrm{sing}}(\R)\le\Entc(\SCm\mid\mu)\le\Energy(J)$; the point is that it has to be listed on the spectral side.
\end{remark}

\begin{remark}[Condition \emph{(a)} is not redundant]\label{rem:a-independent}
Condition \emph{(a)} does not follow from \emph{(b)--(d)}, in any fibre dimension.  Let $P$ be a rank-one projection on $\Hh$ and take $A_n=\id+P$, $B_n=0$ for all $n$.  Then $J$ is the direct sum of the scalar matrix $2J_0$ on $P\Hh$ and of free channels on $P^\perp\Hh$, so $\sigma(J)=\sigma_{\rm ess}(J)=[-4,4]$ and \emph{(b)} is vacuous.  In the perturbed channel the spectral measure is the semicircle law on $[-4,4]$, whose density relative to $\SCm$ on $(-2,2)$ is
\[
 w(x)=\frac{\sqrt{16-x^2}}{4\sqrt{4-x^2}} .
\]
Thus $W-\id=(w-1)P$ has rank one, $\int G(w)\,d\SCm<\infty$ because $\int w\,d\SCm\le1$ and $w$ is bounded below, and $\Tr\mu_{\rm sing}(\R)<1$: conditions \emph{(c)} and \emph{(d)} hold.  But $\Tr\bigl((A_n-\id)^2\bigr)=1$ for every $n$.
\end{remark}

\subsection{Decoupled channels}\label{sec:abelian}

When the coefficient blocks commute, the operator sum rule is a sum of scalar ones.  We record this case because it produces explicit examples, including one in which the Fredholm determinant of the density does not exist.

\begin{lemma}[Simultaneous diagonalization]\label{lem:simult-diag}
Let $(T_k)_{k\ge1}$ be a countable commuting family of compact self-adjoint operators on a separable Hilbert space $\Hh$.  Then $\Hh$ has an orthonormal basis of common eigenvectors of all $T_k$.
\end{lemma}

\begin{proof}
Discard the $T_k$ that vanish, and set
\[
 T=\sum_k2^{-k}\norm{T_k}^{-2}T_k^2 .
\]
The series converges in norm, so $T$ is positive and compact.  Since
\[
 \ip{Th}{h}=\sum_k2^{-k}\norm{T_k}^{-2}\norm{T_kh}^2,
\]
we have $\ker T=\bigcap_k\ker T_k$.  Every $T_k$ commutes with $T$, so every eigenspace of $T$ is invariant under all $T_k$.

By the spectral theorem for compact operators, $\Hh=\ker T\oplus\bigoplus_{\lambda>0}\ker(T-\lambda)$, and each $\ker(T-\lambda)$ with $\lambda>0$ is finite dimensional.  On such a space the restrictions of the $T_k$ form a commuting family of self-adjoint matrices, which can be diagonalized simultaneously.  On $\ker T$ every $T_k$ vanishes, so any orthonormal basis works.  Putting these bases together gives the required basis of $\Hh$.
\end{proof}

\begin{corollary}[Decoupled channels]\label{cor:abelian-KS}
Let $J$ be in the type-$1$ gauge and suppose that $\{A_n-\id\}_{n\ge1}\cup\{B_n\}_{n\ge0}$ is a commuting family of compact operators.  Then there is an orthonormal basis $(e_r)_{r\in\mathcal I}$ of $\Hh$ with $A_ne_r=a_{n,r}e_r$, $B_ne_r=b_{n,r}e_r$, $a_{n,r}>0$, $b_{n,r}\in\R$, and
\[
 J=\bigoplus_rJ^{(r)},\qquad \mu=\bigoplus_r\nu_r,
\]
where $J^{(r)}$ is the scalar Jacobi matrix with coefficients $(a_{n,r},b_{n,r})$ and $\nu_r$ its spectral measure.  Moreover
\begin{equation}\label{eq:abelian-channel-sum}
 \sum_r\Ent(\SCm\mid\nu_r)+\mathcal B(J)=\Energy(J)
\end{equation}
in $[0,\infty]$, and if $\Energy(J)<\infty$ then $\Entc(\SCm\mid\mu)=\Ent(\SCm\mid\mu)=\sum_r\Ent(\SCm\mid\nu_r)$.
\end{corollary}

\begin{proof}
\Cref{lem:simult-diag}, applied to the family $\{A_n-\id\}\cup\{B_n\}$, gives the basis.  In it every coefficient is diagonal, so $J$ and $\mu$ split as stated, and $a_{n,r}>0$ because $A_n>0$.

For each $r$, \Cref{thm:matrix-KS} with $p=1$ gives
\[
 \Ent(\SCm\mid\nu_r)+\mathcal B(J^{(r)})
 =\sum_{n\ge0}\tfrac12b_{n,r}^2+\sum_{n\ge1}G(a_{n,r}^2).
\]
Sum over $r$.  All terms are nonnegative, $\mathcal B(J)=\sum_r\mathcal B(J^{(r)})$, and the sum of the right-hand sides is $\Energy(J)$.  This gives \eqref{eq:abelian-channel-sum}.

If $\Energy(J)<\infty$, then $\mathcal B(J)<\infty$, and comparing \eqref{eq:abelian-channel-sum} with \eqref{eq:operator-KS} gives $\Entc(\SCm\mid\mu)=\sum_r\Ent(\SCm\mid\nu_r)$.  Finally $\Entc=\Ent$ by \Cref{prop:auto-HS-density,thm:compression-representation}.
\end{proof}

\begin{example}[Hilbert--Schmidt but not trace-class density]\label{ex:not-trace-class}
Let $\Hh=\ell^2(\N)$ and take, in \Cref{cor:abelian-KS}, $a_{n,r}=1$ for all $n,r$ and
\[
 b_{0,r}=\beta_r,\qquad b_{n,r}=0\ (n\ge1),\qquad (\beta_r)\in\ell^2\setminus\ell^1,\ \ \sup_r|\beta_r|<1 .
\]
Then $\Energy(J)=\tfrac12\sum_r\beta_r^2<\infty$ and $J-J_0\in\Stwo$.  By \Cref{prop:normalization}(i), the density of $\nu_r$ relative to $\SCm$ is $w_r(x)=|\beta_r-e^{i\theta}|^{-2}$, with $x=2\cos\theta$.  Hence
\[
 w_r(x)-1=\frac{2\beta_r\cos\theta-\beta_r^2}{|\beta_r-e^{i\theta}|^2}.
\]
The denominator lies between $(1-\sup_r|\beta_r|)^2$ and $4$.  So for every $x\ne0$, where $\cos\theta\ne0$, the sequence $(w_r(x)-1)_r$ is comparable to $(\beta_r)_r$ for large $r$, and lies in $\ell^2\setminus\ell^1$.  Hence $W(x)-\id\in\Stwo\setminus\Sone$ and $\detF W(x)$ is undefined, while $\detII W(x)$ is defined, and \eqref{eq:operator-KS-det2} holds.
\end{example}

\section{Periodic backgrounds: the bulk discriminant transform}\label{sec:periodic-bulk}

We now transport the free operator theorem to a scalar periodic background.  Let $J_{\rm per}$ be a scalar $p$-periodic two-sided Jacobi matrix, $\Delta$ its discriminant, and
\[
 \mathfrak e=\Delta^{-1}([-2,2]).
\]
The periodic magic formula states that every $J^\circ$ in the scalar isospectral torus $\mathcal T_{\mathfrak e}$ satisfies
\begin{equation}\label{eq:periodic-magic}
 \Delta(J^\circ)=S^p+S^{-p}\qquad\text{on }\ell^2(\Z).
\end{equation}
Only this algebraic statement from periodic theory is used in the operator proof below.

\begin{remark}[The half-line boundary defect is not compact]\label{rem:periodic-boundary-defect}
Regard the free scalar Jacobi matrix as $2$-periodic, so $\Delta(x)=x^2-2$.  On the half-line $(J_0^2-2)_{00}=-1$ while $(J_0^2-2)_{nn}=0$ for $n\ge1$.  After grouping sites in pairs the zeroth period block contains
\[
 \begin{pmatrix}-1&0\\0&0\end{pmatrix}\otimes I_\Hh.
\]
For $\dim\Hh=\infty$ this is not compact.  Thus applying the free theorem directly to the full half-line discriminant is invalid.  The obstruction is spectral: a scalar half-line periodic operator may possess a Dirichlet state in a gap, and amplification by $I_\Hh$ makes that state infinitely degenerate.
\end{remark}

\subsection{The bulk transform}
Let
\[
 U_p:\ell^2(\N_0;\Hh)\longrightarrow\ell^2(\N_0;\Hh^p),
 \qquad
 (U_pf)_m=(f_{mp},\ldots,f_{mp+p-1}),
\]
be the period-blocking unitary and put
\[
 \mathbb D_\Delta(J)=U_p\Delta(J)U_p^*.
\]
Let $\mathscr R$ delete the zeroth period block, $(\mathscr Rg)_n=g_{n+1}$.  Define
\begin{equation}\label{eq:bulk-transform}
 \mathbb D_\Delta^\sharp(J)=\mathscr R\mathbb D_\Delta(J)\mathscr R^*.
\end{equation}

\begin{proposition}[Block Jacobi structure]\label{prop:bulk-block-structure}
$\mathbb D_\Delta(J)$ is a bounded self-adjoint block Jacobi operator on $\ell^2(\N_0;\Hh^p)$ with boundedly invertible off-diagonal blocks; the same holds for $\mathbb D_\Delta^\sharp(J)$.
\end{proposition}
\begin{proof}
Write $\Delta(x)=c_px^p+\cdots+c_0$ with $c_p\ne0$.

\emph{Block tridiagonal.}  $J$ is tridiagonal, so $J^k$ has nonzero entries only at distance at most $k$ from the diagonal, and $\Delta(J)$ only at distance at most $p$.  After grouping sites into periods of length $p$, an entry between periods $m$ and $m'$ with $|m-m'|\ge2$ is at distance more than $p$.  So $\mathbb D_\Delta(J)$ is block tridiagonal.  It is bounded and self-adjoint because $\Delta(J)$ is.

\emph{The off-diagonal blocks.}  Let $\mathcal A_{m+1}$ be the block joining period $m$ to period $m+1$.  Its $(i,j)$ entry, $0\le i,j\le p-1$, is the entry of $\Delta(J)$ from site $mp+i$ to site $(m+1)p+j$, at distance $p+j-i$.  If $j>i$ this distance exceeds $p$, so the entry is $0$: $\mathcal A_{m+1}$ is triangular.  If $j=i$ the distance is exactly $p$, so only the term $c_pJ^p$ contributes, through the single monotone path of length $p$:
\[
 (\mathcal A_{m+1})_{ii}
 =c_pA_{mp+i+1}A_{mp+i+2}\cdots A_{mp+i+p}.
\]
Each diagonal entry is boundedly invertible.  A triangular $p\times p$ operator matrix with boundedly invertible diagonal entries is boundedly invertible.

\emph{The bulk transform.}  Deleting the zeroth block of a block Jacobi operator leaves a block Jacobi operator with the remaining blocks.
\end{proof}

\begin{theorem}[Bulk magic formula]\label{thm:bulk-magic}
Let $J^\circ\in\mathcal T_{\mathfrak e}$ and let $J_+^\circ$ be its half-line restriction.  Then
\begin{equation}\label{eq:bulk-magic}
 \mathbb D_\Delta^\sharp(J_+^\circ\otimes I_\Hh)=J_{0,\Hh^p}.
\end{equation}
\end{theorem}
\begin{proof}
Let $J^\circ$ act on $\ell^2(\Z)$ and let $J_+^\circ=PJ^\circ P$, where $P$ is the projection onto $\ell^2(\N_0)$.

\emph{Step 1: no boundary effect at depth $p$.}  For sites $a,b$ and $k\ge0$, the entry $(J^\circ)^k_{ab}$ is a sum over nearest-neighbour paths of length $k$ from $a$ to $b$, and $(J_+^\circ)^k_{ab}$ is the same sum restricted to paths that stay in $\N_0$.  If $a\ge p$ and $k\le p$, every site on such a path is at least $a-k\ge0$.  So $(J_+^\circ)^k_{ab}=(J^\circ)^k_{ab}$ for $a,b\ge p$ and $k\le p$, and therefore
\[
 \Delta(J_+^\circ)_{ab}=\Delta(J^\circ)_{ab}=(S^p+S^{-p})_{ab}\qquad(a,b\ge p),
\]
by the magic formula \eqref{eq:periodic-magic}.

\emph{Step 2: blocking.}  The sites $a\ge p$ are the periods $m\ge1$.  On them, $S^{\pm p}$ moves period $m$ to period $m\mp1$ and acts as the identity inside each period.  So the compression of $\mathbb D_\Delta(J_+^\circ)$ to the periods $m\ge1$ has diagonal blocks $0$ and off-diagonal blocks $I_{\C^p}$.  After relabelling $m\mapsto m-1$, this compression is $\mathbb D_\Delta^\sharp(J_+^\circ)$, and it equals the free block Jacobi operator.  Tensoring with $I_\Hh$ gives \eqref{eq:bulk-magic}.
\end{proof}

\subsection{Bulk functionals and the periodic sum rule}
Write $\{\mathcal A_n^\sharp,\mathcal B_n^\sharp\}$ for the Jacobi coefficients of $\mathbb D_\Delta^\sharp(J)$ and set
\begin{equation}\label{eq:periodic-bulk-energy}
 \Energy_\Delta^\sharp(J)
 :=\Energy(\mathbb D_\Delta^\sharp(J))
 =\frac12\sum_{n\ge0}\Tr((\mathcal B_n^\sharp)^2)
 +\sum_{n\ge1}\Tr G(\mathcal A_n^\sharp(\mathcal A_n^\sharp)^*).
\end{equation}

The spectral side is intrinsic to $J$.  Let $V_p:\Hh^p\to\ell^2(\N_0;\Hh)$ embed the first $p$ sites and define the first-period POVM
\[
 \boldsymbol\mu_J(\Omega)=V_p^*E_J(\Omega)V_p.
\]
Its discriminant push-forward is
\[
 \nu_{\Delta,0}(B)=\boldsymbol\mu_J(\Delta^{-1}(B)),
 \qquad
 M_{\Delta,0}(z)=V_p^*(\Delta(J)-z)^{-1}V_p.
\]

\begin{proposition}[Intrinsic bulk Weyl function]\label{prop:bulk-weyl}
Let $\mathcal B_0^\Delta,\mathcal A_1^\Delta$ be the first diagonal and off-diagonal blocks of $\mathbb D_\Delta(J)$.  Then the Weyl function of the bulk transform is
\begin{equation}\label{eq:bulk-weyl}
 M_\Delta^\sharp(z)
 =(\mathcal A_1^\Delta)^{-1}
 \bigl[-M_{\Delta,0}(z)^{-1}-zI+\mathcal B_0^\Delta\bigr]
 (\mathcal A_1^\Delta)^{-*}.
\end{equation}
Hence its spectral POVM $\nu_\Delta^\sharp$ is determined by the first-period spectral data of $J$, up to conjugation by a unitary on $\Hh^p$.
\end{proposition}
\begin{proof}
\emph{Invertibility.}  For $\Im z>0$ and $v\in\Hh^p$,
\[
 \ip{\Im M_{\Delta,0}(z)v}{v}=\Im z\,\norm{(\Delta(J)-z)^{-1}V_pv}^2\ge\frac{\Im z}{\norm{\Delta(J)-z}^2}\norm v^2 .
\]
If the imaginary part of an operator $M$ is at least $cI$ with $c>0$, then $\norm{Mv}\norm v\ge|\Im\ip{Mv}{v}|\ge c\norm v^2$, and the same holds for $M^*$.  So $M$ is boundedly invertible, with $\norm{M^{-1}}\le c^{-1}$.  For $\Im z<0$ take adjoints.  Thus $M_{\Delta,0}(z)^{-1}$ exists for all $z\notin\R$.

\emph{The formula.}  $M_{\Delta,0}$ is the Weyl function of the block Jacobi operator $\mathbb D_\Delta(J)$ at its zeroth block, and $\mathbb D_\Delta^\sharp(J)$ is its first tail.  The stripping identity in the covariant form of \Cref{prop:native-gauge}(i) gives
\[
 -M_{\Delta,0}(z)^{-1}=zI-\mathcal B_0^\Delta+\mathcal A_1^\Delta M_\Delta^\sharp(z)(\mathcal A_1^\Delta)^* .
\]
Since $\mathcal A_1^\Delta$ is boundedly invertible (\Cref{prop:bulk-block-structure}), solving for $M_\Delta^\sharp$ gives \eqref{eq:bulk-weyl}.

\emph{Dependence on spectral data.}  $M_{\Delta,0}(z)=\int(\Delta(x)-z)^{-1}\,d\boldsymbol\mu_J(x)$ depends only on $\boldsymbol\mu_J$.  So do $\mathcal B_0^\Delta=\int\Delta\,d\boldsymbol\mu_J$ and $\mathcal A_1^\Delta(\mathcal A_1^\Delta)^*=\int\Delta^2\,d\boldsymbol\mu_J-(\mathcal B_0^\Delta)^2$.  By polar decomposition $\mathcal A_1^\Delta=\bigl(\mathcal A_1^\Delta(\mathcal A_1^\Delta)^*\bigr)^{1/2}V$ with $V$ unitary, so \eqref{eq:bulk-weyl} determines $M_\Delta^\sharp$, and hence $\nu_\Delta^\sharp$, up to conjugation by $V$.
\end{proof}

Define
\[
 \Ent_{\Delta,c}^\sharp(J)=\Entc(\SCm\mid\nu_\Delta^\sharp),
 \qquad
 \mathcal B_\Delta^\sharp(J)=\Tr\Phiout(\mathbb D_\Delta^\sharp(J)).
\]

\begin{theorem}[Periodic bulk operator Killip--Simon sum rule]\label{thm:periodic-bulk-KS}
Let $J_{\rm per}$ be a scalar $p$-periodic background and $J$ any bounded block Jacobi operator on $\ell^2(\N_0;\Hh)$ with separable fibre and boundedly invertible off-diagonal blocks.  Then
\begin{equation}\label{eq:periodic-bulk-KS}
 \boxed{\Ent_{\Delta,c}^\sharp(J)+\mathcal B_\Delta^\sharp(J)=\Energy_\Delta^\sharp(J)}
\end{equation}
in $[0,\infty]$.  Moreover the spectral side is finite if and only if
\[
 \mathcal V^*\,\mathbb D_\Delta^\sharp(J)\,\mathcal V-J_{0,\Hh^p}\in\Stwo
 \quad\text{for some block-diagonal unitary }
 \mathcal V=\operatorname{diag}(I,V_1,V_2,\dots)
\]
on $\ell^2(\N_0;\Hh^p)$, equivalently
$\sum_n\Tr\bigl((\mathcal B_n^\sharp)^2\bigr)+\sum_n\bigl\||\mathcal A_n^\sharp|-I\bigr\|_2^2<\infty$.
In particular the spectral side is finite whenever $\mathbb D_\Delta^\sharp(J)-J_{0,\Hh^p}\in\Stwo$.
\end{theorem}
\begin{proof}
By \Cref{prop:bulk-block-structure}, $\mathbb D_\Delta^\sharp(J)$ is a bounded block Jacobi operator on $\ell^2(\N_0;\Hh^p)$, with separable fibre $\Hh^p$ and boundedly invertible off-diagonal blocks.  Apply \Cref{thm:operator-KS} to this operator.  Its coefficient, entropy and outlier functionals are $\Energy_\Delta^\sharp(J)$, $\Ent^\sharp_{\Delta,c}(J)$ and $\mathcal B^\sharp_\Delta(J)$.  This gives \eqref{eq:periodic-bulk-KS}.  The finiteness clause is \eqref{eq:operator-KS-equivalence} together with \Cref{cor:gauge-HS}, and the last assertion is the case $\mathcal V=I$.
\end{proof}

\begin{remark}[The condition $\mathbb D_\Delta^\sharp(J)-J_{0,\Hh^p}\in\Stwo$ is not necessary]\label{rem:periodic-gauge}
The bulk blocks $\mathcal A_n^\sharp$ are triangular, not positive, so $\mathbb D_\Delta^\sharp(J)$ is not in the type-$1$ gauge and \Cref{ex:gauge-HS} passes through the transform.  Let $J^\circ\in\mathcal T_{\mathfrak e}$ and let $J$ be obtained from $J_+^\circ\otimes I_\Hh$ by the site gauge $U_j=(-1)^{\lfloor j/p\rfloor}I_\Hh$, that is, by changing the sign of the off-diagonal coefficient at each period boundary.  After blocking, this gauge is $(-1)^mI_{\Hh^p}$ on the $m$th period, so by \Cref{thm:bulk-magic}
\[
 \mathbb D_\Delta^\sharp(J)=\mathcal W^*J_{0,\Hh^p}\mathcal W,
 \qquad \mathcal W=\operatorname{diag}\bigl((-1)^{m+1}I_{\Hh^p}\bigr)_{m\ge0}.
\]
All three terms of \eqref{eq:periodic-bulk-KS} vanish, but every off-diagonal block of $\mathbb D_\Delta^\sharp(J)$ equals $-I_{\Hh^p}$, so $\mathbb D_\Delta^\sharp(J)-J_{0,\Hh^p}\notin\Stwo$.
\end{remark}

\begin{corollary}[Hilbert--Schmidt perturbations of a periodic bulk]\label{cor:periodic-HS}
If $J-(J_+^\circ\otimes I_\Hh)\in\Stwo$ for some $J^\circ\in\mathcal T_{\mathfrak e}$, then all terms in \eqref{eq:periodic-bulk-KS} are finite.
\end{corollary}
\begin{proof}
Put $J_1=J_+^\circ\otimes I_\Hh$.  For each $k$,
\[
 J^k-J_1^k=\sum_{j=0}^{k-1}J^j(J-J_1)J_1^{k-1-j}\in\Stwo,
\]
so $\Delta(J)-\Delta(J_1)\in\Stwo$.  Blocking is unitary, and deleting the zeroth block is a compression, so $\mathbb D_\Delta^\sharp(J)-\mathbb D_\Delta^\sharp(J_1)\in\Stwo$.  By \Cref{thm:bulk-magic}, $\mathbb D_\Delta^\sharp(J_1)=J_{0,\Hh^p}$.  So $\mathbb D_\Delta^\sharp(J)-J_{0,\Hh^p}\in\Stwo$, and the last assertion of \Cref{thm:periodic-bulk-KS} shows that the spectral side of \eqref{eq:periodic-bulk-KS} is finite.  By the identity \eqref{eq:periodic-bulk-KS}, so is the coefficient side.
\end{proof}

\begin{corollary}[Bulk Lieb--Thirring estimate]\label{cor:periodic-LT}
If $\Energy_\Delta^\sharp(J)<\infty$ and $\{\lambda_j\}$ denotes the exterior spectrum of $\mathbb D_\Delta^\sharp(J)$ with Hilbert-space multiplicity, then
\[
 \sum_j\dist(\lambda_j,[-2,2])^{3/2}
 \le\frac34\mathcal B_\Delta^\sharp(J)
 \le\frac34\Energy_\Delta^\sharp(J).
\]
\end{corollary}
\begin{proof}
Apply \Cref{cor:operator-LT} to $\mathbb D_\Delta^\sharp(J)$.  Its hypothesis is $\Energy(\mathbb D_\Delta^\sharp(J))<\infty$, after a gauge transformation to type $1$, which changes neither side.
\end{proof}

\subsection{Represented finite-gap entropy}
Assume all gaps of $\mathfrak e$ are open, so $\mathfrak e$ has $p$ bands and $\Delta$ maps every band interior diffeomorphically onto $(-2,2)$.  Define
\begin{equation}\label{eq:periodic-pullback}
 d\rho_{\Delta,\rm sc}(x)
 =\frac1p\wsc(\Delta(x))|\Delta'(x)|\mathbf1_{\mathfrak e}(x)\,dx,
 \qquad
 \Delta_*\rho_{\Delta,\rm sc}=\SCm,
\end{equation}
and let $x_1(y),\ldots,x_p(y)$ be the inverse band branches of $\Delta$.  Let $\mathbf W^\sharp_\Delta$ denote the density of the absolutely continuous part of $\nu_\Delta^\sharp$ relative to $\SCm$, understood weakly as in \Cref{sec:povm}.

\begin{proposition}[Branch averaging and the bulk density]\label{prop:periodic-branch-average}
\begin{enumerate}[label=\textup{(\roman*)}]
\item Suppose $d\boldsymbol\mu_{J,\rm ac}=\mathbf W\,d\rho_{\Delta,\rm sc}$ on $\mathfrak e$ with $\mathbf W$ weakly measurable.  Then the absolutely continuous part of $\nu_{\Delta,0}$ is $\overline{\mathbf W}_\Delta\,d\SCm$, where
\[
 \overline{\mathbf W}_\Delta(y)=\frac1p\sum_{\ell=1}^p\mathbf W(x_\ell(y)).
\]
\item For every $z\notin\R$,
\begin{equation}\label{eq:periodic-bulk-density-eps}
 \mathcal A_1^\Delta\,\Im M_\Delta^\sharp(z)\,(\mathcal A_1^\Delta)^*
 =M_{\Delta,0}(z)^{-*}\,\Im M_{\Delta,0}(z)\,M_{\Delta,0}(z)^{-1}-(\Im z)\,I.
\end{equation}
\item Let $\Omega\subseteq(-2,2)$ be the set of $y$ at which $M_{\Delta,0}(y+i\varepsilon)$ converges in operator norm, as $\varepsilon\downarrow0$, to a boundedly invertible operator $M_{\Delta,0}(y+i0)$.  Under the hypothesis of \textup{(i)}, for a.e.\ $y\in\Omega$,
\begin{equation}\label{eq:periodic-bulk-density}
 \mathbf W_\Delta^\sharp(y)
 =(\mathcal A_1^\Delta)^{-1}M_{\Delta,0}(y+i0)^{-*}\,
 \overline{\mathbf W}_\Delta(y)\,
 M_{\Delta,0}(y+i0)^{-1}(\mathcal A_1^\Delta)^{-*}.
\end{equation}
If $\dim\Hh<\infty$, then $\Omega$ has full measure in $(-2,2)$.
\end{enumerate}
\end{proposition}

\begin{proof}
(i) We split $\boldsymbol\mu_J$ into three parts and push each forward by $\Delta$.
\begin{itemize}[leftmargin=1.5em]
\item The part on $\R\setminus\mathfrak e$ is mapped outside $[-2,2]$, since $|\Delta|>2$ there.
\item The singular part on $\mathfrak e$ is carried by a Lebesgue-null set.  $\Delta$ is $C^1$, so it maps null sets to null sets, and the image is singular with respect to $\SCm$.
\item For the absolutely continuous part on $\mathfrak e$, substitute $y=\Delta(x)$ on the $\ell$th band.  There $d\rho_{\Delta,\rm sc}(x)=\frac1p\,d\SCm(y)$, so, for bounded Borel $f$,
\end{itemize}
\[
 \int f(\Delta(x))\,\mathbf W(x)\,d\rho_{\Delta,\rm sc}(x)=\int_{-2}^2f(y)\,\overline{\mathbf W}_\Delta(y)\,d\SCm(y)
\]
weakly.  So the first two parts form the singular part of $\nu_{\Delta,0}$, and the third is its absolutely continuous part.

(ii) Take imaginary parts in the identity of the proof of \Cref{prop:bulk-weyl} and use $\Im(-M^{-1})=M^{-*}(\Im M)M^{-1}$, valid for every boundedly invertible $M$, together with $\Im(zI)=(\Im z)I$ and $\Im\mathcal B_0^\Delta=0$.

(iii) Note that $M_{\Delta,0}(z)=\int(t-z)^{-1}\,d\nu_{\Delta,0}(t)$, since $\nu_{\Delta,0}$ is the spectral measure of $\Delta(J)$ at $V_p$.  On $\Omega$, inversion is norm continuous at $M_{\Delta,0}(y+i0)$, so the right-hand side of \eqref{eq:periodic-bulk-density-eps} at $z=y+i\varepsilon$ converges in norm (its last term is $-\varepsilon I$), and therefore so does $\Im M_\Delta^\sharp(y+i\varepsilon)$.  Fix a countable dense set $\mathcal D\subset\Hh^p$.  For each $h,k\in\mathcal D$ the scalar functions $\pi^{-1}\langle\Im M_{\Delta,0}(y+i\varepsilon)h,k\rangle$ and $\pi^{-1}\langle\Im M_\Delta^\sharp(y+i\varepsilon)h,k\rangle$ are Poisson integrals of complex measures, so for a.e.\ $y$ they converge to the densities, with respect to Lebesgue measure, of the absolutely continuous parts of $\langle\nu_{\Delta,0}(\cdot)h,k\rangle$ and $\langle\nu_\Delta^\sharp(\cdot)h,k\rangle$.  Discarding a countable union of null sets, for a.e.\ $y\in\Omega$ this gives
$\pi^{-1}\Im M_{\Delta,0}(y+i0)=\wsc(y)\,\overline{\mathbf W}_\Delta(y)$ and
$\pi^{-1}\lim_{\varepsilon\downarrow0}\Im M_\Delta^\sharp(y+i\varepsilon)=\wsc(y)\,\mathbf W_\Delta^\sharp(y)$
on $\mathcal D\times\mathcal D$, hence as bounded operators.  Passing to the limit in \eqref{eq:periodic-bulk-density-eps} and cancelling $\pi\wsc(y)>0$ gives \eqref{eq:periodic-bulk-density}.

If $\dim\Hh<\infty$, both $M_{\Delta,0}$ and $-M_{\Delta,0}^{-1}$ are matrix Herglotz functions, so each has finite nontangential boundary values a.e.  Passing to the limit in $M_{\Delta,0}\cdot(-M_{\Delta,0}^{-1})=-I$ shows that the boundary value of $M_{\Delta,0}$ is invertible a.e., i.e.\ $\Omega$ has full measure.
\end{proof}

At infinite multiplicity we do not know whether $\Omega$ has full measure in general; this is why the formula \eqref{eq:periodic-bulk-density} is stated on $\Omega$.  The entropy itself does not need it.

\begin{corollary}[Regularized finite-gap entropy]\label{cor:periodic-det2}
If $\mathbf W_\Delta^\sharp-I_{\Hh^p}\in\Stwo$ a.e., then
\[
 \Ent_{\Delta,c}^\sharp(J)
 =\int_{-2}^2[-\log\detII\mathbf W_\Delta^\sharp(y)]\,d\SCm(y)
 +\Tr\nu_{\Delta,\rm sing}^\sharp(\R).
\]
The density hypothesis is automatic whenever $\Energy_\Delta^\sharp(J)<\infty$.  On the set $\Omega$ of \Cref{prop:periodic-branch-average}, $\mathbf W_\Delta^\sharp$ is given by the branch-averaged formula \eqref{eq:periodic-bulk-density}.
\end{corollary}
\begin{proof}
Apply \Cref{thm:compression-representation,thm:reg-entropy} to the measure $\nu_\Delta^\sharp$.  If $\Energy_\Delta^\sharp(J)<\infty$, \Cref{prop:auto-HS-density}, applied to $\mathbb D_\Delta^\sharp(J)$, gives the density hypothesis.  The last sentence is \Cref{prop:periodic-branch-average}(iii).
\end{proof}

\subsection{Relation to the scalar periodic theorem}
\begin{proposition}[Scalar fibre: agreement with the classical coefficient class]\label{prop:periodic-scalar-bridge}
Let $\Hh=\C$ and suppose all gaps are open.  Then
\[
 \mathbb D_\Delta^\sharp(J)-J_{0,\C^p}\in\Stwo
\]
is equivalent, up to the finite-rank half-line boundary block, to the usual discriminant Hilbert--Schmidt condition $\Delta(J)-S^p-S^{-p}\in\Stwo$.  By the classical normal-bundle description of the periodic isospectral torus \cite{DamanikKillipSimon2010}, this is the usual square-summable distance-to-torus class.
\end{proposition}
\begin{proof}
When $\Hh=\C$, the zeroth period block is a $p\times p$ matrix, so $\mathbb D_\Delta(J)$ and $0\oplus\mathbb D_\Delta^\sharp(J)$ differ by an operator of finite rank.  After blocking, the half-line operator $S^p+S^{-p}$ is the free block Jacobi operator on all periods, so it differs from $0\oplus J_{0,\C^p}$ by an operator of finite rank as well.  This gives the first equivalence.  The second is the scalar result of \cite{DamanikKillipSimon2010}.  We quote it only to compare with the scalar theory; it is not used anywhere in the proofs.
\end{proof}

\begin{remark}[Scope of the periodic theorem]\label{rem:periodic-scope}
The result above is a theorem about the periodic \emph{bulk}.  We prove that an $\Stwo$ perturbation of an amplified scalar periodic background has finite bulk functionals.  We do not prove the converse statement that finite bulk functionals force the original operator coefficients to approach an operator-valued isospectral torus.  In infinite fibre dimension the correct target class is itself nontrivial: the relation $\mathbb D_\Delta^\sharp(J)=J_{0,\Hh^p}$ constrains periodic products and combinations of the operator coefficients but does not force the individual blocks to be scalar-periodic amplifications.  Determining this operator isospectral torus is an open problem.
\end{remark}

\appendix

\section{The function \texorpdfstring{$G$}{G} on Schatten perturbations}\label{app:G}

\begin{lemma}\label{lem:Gbounds}
Let $0<m<M<\infty$ and let $X$ satisfy $m\,\id\le X\le M\,\id$.  Then there are constants $0<c_{m,M}\le C_{m,M}<\infty$ with
\[
 c_{m,M}(X-\id)^2\le G(X)\le C_{m,M}(X-\id)^2
\]
in the quadratic-form order.  Consequently $\Tr G(X)<\infty$ if and only if $X-\id\in\Stwo$, and then
$c_{m,M}\norm{X-\id}_2^2\le\Tr G(X)\le C_{m,M}\norm{X-\id}_2^2$.
\end{lemma}

\begin{proof}
Let $g(t)=t-1-\log t$.  Then $g(1)=g'(1)=0$ and $g''(t)=t^{-2}$.  By Taylor's theorem, for $t\in[m,M]$ there is $\tau$ between $1$ and $t$ with $g(t)=\frac12\tau^{-2}(t-1)^2$, and $\tau\in[\min(m,1),\max(M,1)]$.  So the claim holds with
\[
 c_{m,M}=\tfrac12\max(M,1)^{-2},\qquad C_{m,M}=\tfrac12\min(m,1)^{-2}.
\]
Apply this to the spectrum of $X$ by functional calculus, and take traces.
\end{proof}

\begin{lemma}[Absolute value of a Hilbert--Schmidt perturbation of the identity]\label{lem:absval}
Let $A\in\Lop(\Hh)$ with $A-\id\in\Stwo$, and let $|A|=(A^*A)^{1/2}$.  Then $|A|-\id\in\Stwo$ and
\[
 \bigl\||A|-\id\bigr\|_2\le\bigl(2+\norm{A-\id}\bigr)\,\norm{A-\id}_2 .
\]
\end{lemma}

\begin{proof}
Since $|A|\ge0$, the operator $|A|+\id$ is invertible with $\norm{(|A|+\id)^{-1}}\le1$, and it commutes with $|A|-\id$, so
\[
 |A|-\id=(|A|+\id)^{-1}\bigl(|A|^2-\id\bigr)=(|A|+\id)^{-1}\bigl(A^*A-\id\bigr).
\]
Moreover $A^*A-\id=(A-\id)^*(A-\id)+(A-\id)^*+(A-\id)$, whose Hilbert--Schmidt norm is at most $\norm{A-\id}\,\norm{A-\id}_2+2\norm{A-\id}_2$.
\end{proof}

\section{Indexing dictionary}\label{app:index}

We index polynomials, monic coefficients and diagonal Jacobi coefficients from $0$, and off-diagonal Jacobi coefficients from $1$:
\[
 xP_n=P_{n+1}+P_nU_n+P_{n-1}V_n\ (n\ge0),
 \qquad
 xp_n=p_{n+1}A_{n+1}^*+p_nB_n+p_{n-1}A_n\ (n\ge0),
\]
with $V_0=0$, $A_0=0$, and $J$ acting on $\ell^2(\N_0;\Hh)$ with diagonal $(B_0,B_1,\ldots)$ and superdiagonal $(A_1,A_2,\ldots)$.  Much of the Killip--Simon literature indexes both from $1$ on $\ell^2(\N;\Hh)$; the translation is $B_n^{\text{here}}=B_{n+1}^{\text{there}}$ and $A_n^{\text{here}}=A_n^{\text{there}}$.  With this convention \eqref{eq:scalar-KS} and the internally proved finite-fibre identity \eqref{eq:matrix-KS} use the normalization verified in \Cref{prop:normalization}.

\section*{Declaration on the use of AI}

The author used AI tools only for wording and editing.


\begin{thebibliography}{99}

\bibitem{Akhiezer}
N.~I. Akhiezer,
\emph{The Classical Moment Problem and Some Related Questions in Analysis},
Oliver and Boyd, Edinburgh, 1965.

\bibitem{Berezanskii}
Yu.~M. Berezanski\u\i,
\emph{Expansions in Eigenfunctions of Selfadjoint Operators},
Amer. Math. Soc., Providence, 1968.

\bibitem{Bingham2012}
N.~H. Bingham,
Szeg\H{o}'s theorem and its probabilistic descendants,
\emph{Probab. Surv.} \textbf{9} (2012), 287--324.

\bibitem{Bingham2022}
N.~H. Bingham,
Prediction theory for stationary functional time series,
\emph{Probab. Surv.} \textbf{19} (2022), 160--184.

\bibitem{MissaouiBingham}
N.~H. Bingham and B.~Missaoui,
Aspects of prediction,
\emph{J. Appl. Probab.} \textbf{51A} (2014), 189--201.

\bibitem{BreuerSimonZeitouni2018}
J.~Breuer, B.~Simon, and O.~Zeitouni,
Large deviations and sum rules for spectral theory: a pedagogical approach,
\emph{J. Spectr. Theory} \textbf{8} (2018), 1551--1581.

\bibitem{Case1975}
K.~M. Case,
Orthogonal polynomials. II,
\emph{J. Math. Phys.} \textbf{16} (1975), 1435--1440.

\bibitem{DamanikKillipSimon2010}
D.~Damanik, R.~Killip, and B.~Simon,
Perturbations of orthogonal polynomials with periodic recursion coefficients,
\emph{Ann. of Math.} \textbf{171} (2010), 1931--2010.

\bibitem{DamanikPushnitskiSimon}
D.~Damanik, A.~Pushnitski, and B.~Simon,
The analytic theory of matrix orthogonal polynomials,
\emph{Surv. Approx. Theory} \textbf{4} (2008), 1--85.

\bibitem{DelsarteGeninKamp}
P.~Delsarte, Y.~Genin, and Y.~Kamp,
Orthogonal polynomial matrices on the unit circle,
\emph{IEEE Trans. Circuits Syst.} \textbf{25} (1978), 149--160.

\bibitem{DuranVanAssche}
A.~J. Dur\'an and W.~Van Assche,
Orthogonal matrix polynomials and higher-order recurrence relations,
\emph{Linear Algebra Appl.} \textbf{219} (1995), 261--280.

\bibitem{DurenHp}
P.~L. Duren,
\emph{Theory of $H^p$ Spaces},
Academic Press, New York, 1970.

\bibitem{GamboaNagelRouault2016}
F.~Gamboa, J.~Nagel, and A.~Rouault,
Sum rules via large deviations,
\emph{J. Funct. Anal.} \textbf{270} (2016), 509--559.

\bibitem{GamboaNagelRouault2019}
F.~Gamboa, J.~Nagel, and A.~Rouault,
Sum rules and large deviations for spectral matrix measures,
\emph{Bernoulli} \textbf{25} (2019), 712--741.

\bibitem{GamboaRouault}
F.~Gamboa and A.~Rouault,
Operator-valued spectral measures and large deviations,
\emph{J. Statist. Plann. Inference} \textbf{154} (2014), 72--86.

\bibitem{KillipSimon2003}
R.~Killip and B.~Simon,
Sum rules for Jacobi matrices and their applications to spectral theory,
\emph{Ann. of Math.} \textbf{158} (2003), 253--321.

\bibitem{MandrekarSalehi}
V.~Mandrekar and H.~Salehi,
The square-integrability of operator-valued functions with respect to a non-negative operator-valued measure and the Kolmogorov isomorphism theorem,
\emph{Indiana Univ. Math. J.} \textbf{20} (1970), 545--563.

\bibitem{Miranian2005}
L.~Miranian,
Matrix-valued orthogonal polynomials on the real line: some extensions of the classical theory,
\emph{J. Phys. A: Math. Gen.} \textbf{38} (2005), 5731--5749.

\bibitem{MissaouiBinghamSzego}
B.~Missaoui and N.~H. Bingham,
Szeg\H{o} theorem for operator orthogonal polynomials,
arXiv:2305.19025 (2023).

\bibitem{Simon2011}
B.~Simon,
\emph{Szeg\H{o}'s Theorem and Its Descendants: Spectral Theory for $L^2$ Perturbations of Orthogonal Polynomials},
Princeton University Press, Princeton, 2011.

\bibitem{SimonTraceIdeals}
B.~Simon,
\emph{Trace Ideals and Their Applications}, 2nd ed.,
Amer. Math. Soc., Providence, 2005.

\bibitem{Weron}
A.~Weron,
Prediction theory in Banach spaces,
\emph{Lecture Notes in Math.} \textbf{472} (1975), 207--228.

\end{thebibliography}
\end{document}